\documentclass[12pt,reqno]{amsart}

\usepackage[margin=1in]{geometry}
\usepackage{amsmath,amsthm,amssymb,amscd}
\usepackage{microtype}
\usepackage{hyperref}

\usepackage{tikz}
\usetikzlibrary{angles,calc,arrows.meta,cd}

\newtheorem{thm}{Theorem}
\newtheorem{prop}[thm]{Proposition}
\newtheorem{cor}[thm]{Corollary}
\newtheorem{lem}[thm]{Lemma}
\newtheorem{clm}[thm]{Claim}

\theoremstyle{definition}
\newtheorem{dfn}[thm]{Definition}
\newtheorem{rem}[thm]{Remark}
\newtheorem{ex}[thm]{Example}

\newtheorem*{nota}{Notation}

\theoremstyle{remark}
\newtheorem*{org}{Organization}
\newtheorem*{ack}{Acknowledgments}
\newtheorem*{ai}{AI statement}

\numberwithin{thm}{section}
\numberwithin{equation}{section}

\newcommand{\step}[1]{\medskip\noindent\textit{#1.}}
\newcommand{\R}{\mathbb{R}}

\title[Geodesically complete Busemann spaces]{Geodesically complete Busemann spaces of\\ nonpositive curvature}
\author[T. Fujioka]{Tadashi Fujioka}
\address[T. Fujioka]{Department of Applied Mathematics, Fukuoka University, Fukuoka 814-0180, Japan}
\email{tfujioka210@gmail.com}
\author[S. Gu]{Shijie Gu}
\address[S. Gu]{Department of Mathematics, Northeastern University, Shenyang, Liaoning, China, 110004}
\email{shijiegutop@gmail.com}
\date{\today}

\begin{document}

\begin{abstract}
We develop a structure theory for geodesically complete Busemann spaces of nonpositive curvature, extending the work of Lytchak--Nagano on geodesically complete CAT spaces. We establish a geometric stratification of these spaces and obtain results on dimension and rectifiability. To this end, we prove a bi-Lipschitz splitting theorem applicable to their tangent cones, generalizing a result of Andreev for the nonbranching case.
\end{abstract}

\maketitle
\tableofcontents

\section{Introduction}

A \emph{Busemann space}, or a \emph{BNPC space}, is a metric space of globally nonpositive curvature in the sense of convexity of the distance function (\cite{Busemann1948,Gromov1981}).
More precisely, a complete geodesic space $X$ is BNPC if, for any pair of constant-speed geodesics $\gamma,\eta:[0,1]\to X$, the function
\[
t\longmapsto d(\gamma(t),\eta(t))
\]
is convex on $[0,1]$.
The class of BNPC spaces includes not only the well-known CAT($0$) spaces, but also Banach/Finsler-type spaces that are excluded by the CAT($0$) condition.
For example, every strictly convex Banach space is BNPC, and every complete, simply connected Finsler manifold with a (reversible) Berwald metric of nonpositive flag curvature is BNPC, while they are CAT($0$) only in the Hilbert and Riemannian cases, respectively; see \cite[Examples~2.3 and~2.4]{FG} and the references therein.

The purpose of this paper is to extend the geometric structure theory of Lytchak--Nagano \cite{LN-G} for geodesically complete locally CAT($0$) spaces (originally established for general upper curvature bounds) to the corresponding setting of locally BNPC spaces.
The present work is a continuation of our previous work \cite{FG}, in which we extended the topological part of the Lytchak--Nagano theory \cite{LN-T}, as well as a result of Lytchak--Nagano--Stadler \cite{LNS}.
These topological results suggest the presence of a finer underlying geometric structure, which we investigate here.

However, understanding this structure is more delicate for BNPC spaces, owing to their Banach/Finsler nature.
This is particularly apparent in the geometry of tangent cones.
In the CAT($0$) setting, each tangent cone is the Euclidean cone over its space of directions.
In contrast, tangent cones of BNPC spaces need not be Euclidean cones, so the space of directions alone does not suffice to describe their geometry.

We are thus led to study tangent cones directly, rather than their spaces of directions.
From this point of view, we establish a new splitting theorem applicable to tangent cones, which serves as a counterpart to the spherical join decomposition for spaces of directions in the CAT($0$) setting.
This splitting structure leads to a more conceptual formulation of the strainer theory developed in our previous work \cite{FG}, and in turn allows us to extend the geometric part of the Lytchak--Nagano theory \cite{LN-G} to BNPC spaces.

Our approach to tangent cones is closely related to Andreev's pioneering work on spaces of cone type \cite{Andreev2014,Andreev2017} in the setting of BNPC G-spaces, where geodesics do not branch.
The results obtained here can be viewed as extending his work to spaces allowing branching geodesics.
In this sense, our work essentially brings together the approaches of Lytchak--Nagano and Andreev.
These two extensions are discussed in Sections~\ref{subsec:gnpc-structure} and~\ref{subsec:cone-type}, respectively.

\subsection{Structure of GNPC spaces}\label{subsec:gnpc-structure}

We begin with our extension of Lytchak--Nagano's structure theory \cite{LN-G} (cf.~\cite{Otsu1997,OT}).
Lytchak--Nagano introduced \emph{GCBA spaces}, that is, separable, locally compact, locally geodesically complete, locally CAT spaces.
Following them, we introduced \emph{GNPC spaces} in \cite{FG}, that is,
\begin{gather*}
\text{separable, locally compact,}\\
\text{locally geodesically complete, and locally BNPC spaces.}
\end{gather*}
Clearly, every GCBA space of nonpositive curvature is a GNPC space.

For comparison, we state the main theorems in parallel with those of Lytchak--Nagano \cite{LN-G}.
To visualize the geometric structure described in the following theorems, it is helpful to keep a simplicial complex in mind, although such a complex need not have nonpositive curvature.

Our first result extends \cite[Theorem~1.1]{LN-G} to GNPC spaces.

\begin{thm}\label{thm:dimension}
Let $X$ be a GNPC space.
Then the Hausdorff dimension of $X$ equals its topological dimension.
Moreover, both are equal to the supremum of the dimensions of open subsets of $X$ that are homeomorphic (or bi-Lipschitz homeomorphic) to Euclidean balls.
\end{thm}

For a GNPC space $X$, we refer to the common dimension in Theorem~\ref{thm:dimension} simply as the \emph{dimension} of $X$ and denote it by $\dim X$.
Since every open subset of a GNPC space is again GNPC, we can define the \emph{local dimension} of $X$ at $p\in X$ by
\[
\dim_p X:=\lim_{r\to0}\dim B(p,r).
\]
On the other hand, as we show in Theorem~\ref{thm:tangent-cone}, the tangent cone $T_pX$ is again a GNPC space.
This allows us to define the \emph{infinitesimal dimension} at $p$ as $\dim T_pX$.

Our next result generalizes the first assertion of \cite[Theorem~1.2]{LN-G}.

\begin{thm}\label{thm:local-dimension}
Let $X$ be a GNPC space.
Then the local and infinitesimal dimensions at every point $p\in X$ coincide and are finite.
\end{thm}

Theorem~\ref{thm:local-dimension} allows us to decompose $X$ according to dimension.
For every integer $k\ge0$, we define the \emph{$k$-dimensional part} of $X$ by
\[
X^k:=\{p\in X:\dim T_pX=k\}=\{p\in X:\dim_p X=k\}.
\]
The sets $X^k$ cover $X$, but need not be open or closed.
However, since the local dimension is upper semicontinuous by definition, the union $\bigcup_{\ell\ge k}X^\ell$ is closed in $X$ for every $k$.
Therefore, each $X^k$ is locally closed.

We also set
\[
\mathcal R_k:=\{p\in X:\text{$T_pX$ is a $k$-dimensional strictly convex normed space}\}.
\]
By definition, $\mathcal R_k\subset X^k$.
In analogy with the Euclidean points of Lytchak--Nagano \cite[Section~14.2]{LN-G}, these points could be called \emph{$k$-Minkowskian points}, although we do not use this terminology in the sequel.
We avoid the term \emph{$k$-regular point}, which Lytchak--Nagano use in a different sense \cite[Section~11.4]{LN-G}.

The following theorem generalizes the corresponding parts of \cite[Theorem~1.2]{LN-G} and the first part of \cite[Theorem~1.3]{LN-G}.

\begin{thm}\label{thm:regular-part}
Let $X$ be a GNPC space.
Then, for every $k\ge0$, there exists a Lipschitz $k$-manifold $M^k$ that is open in $X$ and dense in $X^k$, such that
\[
\mathcal R_k\subset M^k\subset X^k.
\]
Moreover,
\[
\dim_{\mathrm H}(\bar X^k\setminus M^k)\le k-1,
\qquad
\dim_{\mathrm H}(M^k\setminus\mathcal R_k)\le k-2
\]
(where the corresponding set is empty if the right-hand side is negative).
\end{thm}

We now consider the singular part of the $k$-dimensional part $X^k$.
We say that a point $p\in X$ is \emph{$(k,0)$-strained} if $T_pX$ contains an isometric copy of a $k$-dimensional strictly convex normed space $V^k$ passing through its vertex, such that every affine line in $V^k$ is nonbranching in $T_pX$.
Strictly speaking, a $(k,0)$-strained point is defined differently in Section~\ref{sec:strainers}, and the equivalence with the above characterization will be proved later (Proposition~\ref{prop:cone-strainers}).
We denote by $X_{k,0}$ the set of $(k,0)$-strained points in $X$.
Clearly,
\[
\mathcal R_k\subset X_{k,0}.
\]

The following theorem generalizes \cite[Theorem~1.6]{LN-G}.

\begin{thm}\label{thm:rectifiability}
Let $X$ be a GNPC space and $k\ge1$.
Then $X\setminus X_{k,0}$ is a countable union of bi-Lipschitz images of compact subsets of $\mathbb R^{k-1}$.
In particular, $X\setminus X_{k,0}$ is countably $(k-1)$-rectifiable.
\end{thm}

Finally, we state a topological result whose GCBA counterpart appeared in another paper of Lytchak--Nagano \cite{LN-T}.
A \emph{geodesic tripod} in a metric space is an isometric copy of three nondegenerate intervals joined at a common endpoint.

The following theorem generalizes \cite[Theorem~1.4]{LN-T}.

\begin{thm}\label{thm:no-tripod}
Let $X$ be a connected GNPC space.
If $X$ contains no geodesic tripod, then $X$ is a topological manifold.
\end{thm}

The present paper focuses on the qualitative geometric structure of GNPC spaces. The finer quantitative aspects of the Lytchak--Nagano theory \cite[Theorems~1.2--1.5]{LN-G}, particularly those concerning canonical Hausdorff measures, as well as the development of corresponding Finsler analogues of their Riemannian structures, involve additional technical difficulties in the GNPC setting. We will therefore address these topics separately in future work.

\subsection{Structure of cone-type spaces}\label{subsec:cone-type}

We next turn to the geometry of tangent cones, which underlies the structure theorems stated above.
Motivated by Andreev's work on BNPC G-spaces of cone type \cite{Andreev2014,Andreev2017}, we introduce the class of globally GNPC spaces of cone type as a natural framework for this analysis (see Remark~\ref{rem:g-spaces} for the relation between GNPC spaces and G-spaces).

A \emph{globally GNPC space} is a proper, geodesically complete BNPC space.
Roughly speaking, such a space $T$ is \emph{of cone type} with vertex $o$ if it admits radial homotheties $h_\lambda$ centered at $o$, satisfying
\[
d(h_\lambda(u),h_\lambda(v))=\lambda d(u,v)
\]
for all $u,v\in T$ and $\lambda\ge0$.
The precise definition is given in Section~\ref{subsec:cone-type-preliminaries}.
These spaces are the natural BNPC counterparts of the Euclidean cones over compact, geodesically complete CAT($1$) spaces in the GCBA theory.

The connection with general GNPC spaces is provided by the following theorem.

\begin{thm}\label{thm:tangent-cone}
Let $X$ be a GNPC space.
Then, for every $p\in X$, the tangent cone $T_pX$ is a globally GNPC space of cone type.
\end{thm}

Note that Busemann nonpositive curvature is not preserved under Gromov--Hausdorff convergence in general (e.g., the convergence of $\ell^p$ norms on $\mathbb R^n$ to the $\ell^1$ or $\ell^\infty$ norm). Thus, Theorem~\ref{thm:tangent-cone} does not follow directly from the construction of tangent cones.
The conclusion of Theorem~\ref{thm:tangent-cone} was stated in an earlier version of \cite[v2, Proposition~A.4]{FT}, but the proof contained an error.
The nonbranching case was established by Andreev \cite[Lemma~6]{Andreev2014}.
In Section~\ref{sec:tangent-cones}, we give a different proof that allows branching geodesics.

We next establish a splitting theorem for globally GNPC spaces of cone type.
In the nonbranching case, Andreev \cite{Andreev2017} proved that such a space is isometric to a finite-dimensional strictly convex normed space.
We extend this result to spaces with branching geodesics.
See also \cite{Fukaya2024,Pinto2017} for related decomposition results.

For a globally GNPC space $T$ of cone type with vertex $o$, let $V_o$ be the union of $\{o\}$ and all nonbranching geodesic lines through $o$.
The following theorem shows that $V_o$ can be split off as a normed-space factor, leaving a residual factor with no nonbranching directions at its vertex.

\begin{thm}\label{thm:splitting-intro}
Let $T$ be a globally GNPC space of cone type with vertex $o$.
Then $V_o$ is a closed convex subset isometric to a finite-dimensional strictly convex normed space.
Moreover, the metric quotient $T/V_o$ is again a globally GNPC space of cone type, with no nonbranching geodesic line through its vertex, and $T$ admits a bi-Lipschitz decomposition
\[
T\cong V_o\times(T/V_o).
\]
\end{thm}

A more detailed statement of the theorem, including the precise definition of the quotient, is given in Section~\ref{sec:splitting}. This quotient construction can be viewed as a metric generalization of the usual quotient of normed vector spaces.

The cone-type assumption here is essential.
For instance, every geodesic line in hyperbolic space is nonbranching, although hyperbolic space is not isometric to a normed space.
In this sense, our theorem is more closely related to the spherical join decomposition of compact, geodesically complete CAT($1$) spaces than to the usual splitting theorem for CAT($0$) spaces.
See Section~\ref{subsec:comparison-cat} for a more detailed comparison.

We also obtain the following cone-type counterpart of Lytchak--Nagano's sphere theorem for CAT($1$) spaces \cite[Theorem~1.5]{LN-T}, from which Theorem~\ref{thm:no-tripod} follows.

\begin{thm}\label{thm:cone-no-tripod}
Let $T$ be a globally GNPC space of cone type with vertex $o$.
If $T$ contains no geodesic tripod centered at $o$, then $T$ is homeomorphic to a Euclidean space.
Moreover, every metric sphere centered at $o$ is homeomorphic to a sphere.
\end{thm}

\subsection{Relation to our previous work}\label{subsec:previous-work}

In our previous work \cite{FG}, we extended the topological results of Lytchak--Nagano \cite{LN-T} and Lytchak--Nagano--Stadler \cite{LNS} to the setting of BNPC spaces.
These include local results on topological and homology manifolds, as well as a global result on topological $4$-manifolds.
Despite the topological nature of these results, our main contribution was geometric: the development of a strainer theory for GNPC spaces.

Roughly speaking, a \emph{strainer} at a point $p$ is a finite collection of points around $p$ whose directions at $p$ behave like an almost orthonormal family of vectors.
The two key geometric properties of strainers in the GCBA setting \cite{LN-G,LN-T,LNS} are the almost nonbranching and almost orthogonality of geodesics.
The difficulty in the GNPC setting is the lack of a canonical notion of angle that captures both properties.
In \cite{FG}, we overcame this difficulty by introducing two distinct notions of angle and treating these properties separately.
See \cite[Section~1.6]{FG} for a more detailed discussion.

In the present paper, we revisit the theory of strainers from the viewpoint of tangent cones.
Theorem~\ref{thm:tangent-cone} enables us to derive the almost nonbranching and almost orthogonality required in the construction of strainers from the geometry of cone-type spaces.
Moreover, the splitting theorem~\ref{thm:splitting-intro} reveals the normed-space structure underlying strainers.
These connections are developed in Section~\ref{sec:strainers}.

In particular, Theorems~\ref{thm:dimension}--\ref{thm:rectifiability} resolve some of the problems raised in \cite[Section~8]{FG}.
In fact, some of their conclusions could be obtained more directly by using the strainer techniques developed there. Our main contribution here, however, is to establish the geometry of tangent cones and to connect it with the local geometry of GNPC spaces through the theory of strainers.
This provides a unified framework in which many of the arguments of Lytchak--Nagano \cite{LN-G} carry over verbatim, while others can be adapted by finding appropriate counterparts in cone-type spaces to the geometric constructions in CAT($1$) spaces.

\subsection{Outline of proofs}\label{subsec:outline-proofs}

We briefly outline the proofs of our main results.
We first prove Theorem~\ref{thm:tangent-cone} on tangent cones and Theorem~\ref{thm:splitting-intro} on the splitting of cone-type spaces.
We then develop the theory of strainers and use it to establish Theorems~\ref{thm:dimension}--\ref{thm:rectifiability}.
Finally, we prove Theorem~\ref{thm:cone-no-tripod} and deduce Theorem~\ref{thm:no-tripod}.

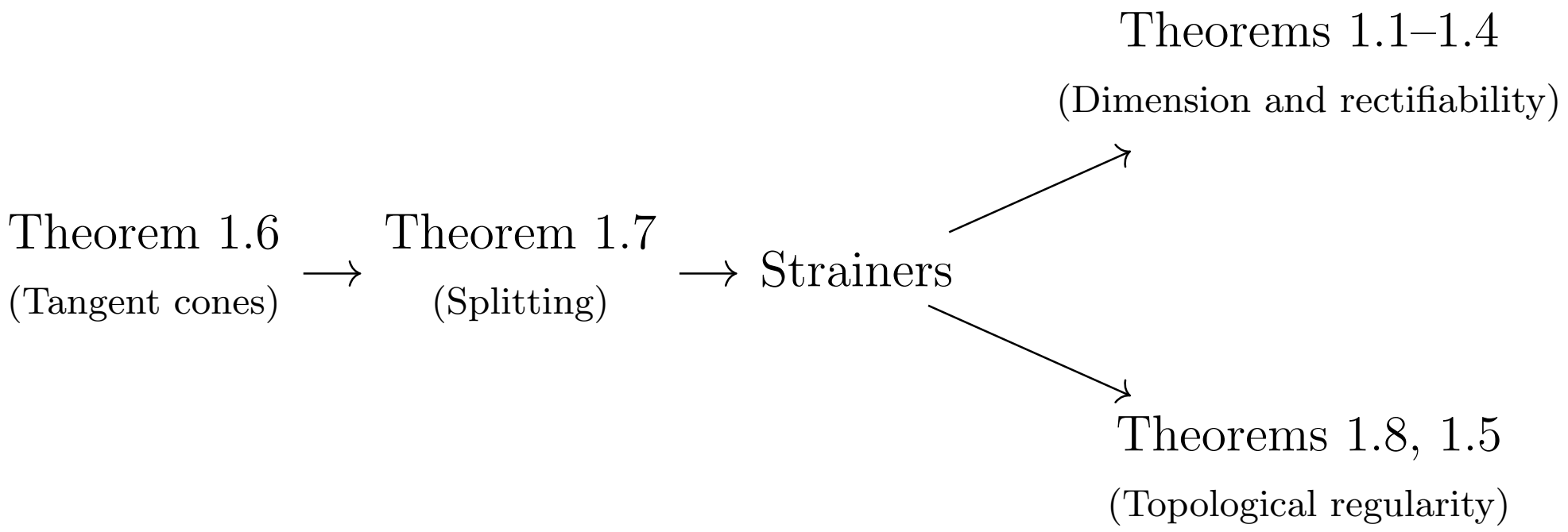
\[
\begin{tikzcd}[column sep=small, row sep=small]
&&&
\begin{gathered}
\text{Theorems~\ref{thm:dimension}--\ref{thm:rectifiability}}\\[-2pt]
\text{\scriptsize (Dimension and rectifiability)}
\end{gathered}
\\
\begin{gathered}
\text{Theorem~\ref{thm:tangent-cone}}\\[-2pt]
\text{\scriptsize (Tangent cones)}
\end{gathered}
\arrow[r] &
\begin{gathered}
\text{Theorem~\ref{thm:splitting-intro}}\\[-2pt]
\text{\scriptsize (Splitting)}
\end{gathered}
\arrow[r] &
\text{Strainers} \arrow[ru] \arrow[rd] &
\\
&&&
\begin{gathered}
\text{Theorems~\ref{thm:cone-no-tripod}, \ref{thm:no-tripod}}\\[-2pt]
\text{\scriptsize (Topological regularity)}
\end{gathered}
\end{tikzcd}
\]

The main difficulty in proving Theorem~\ref{thm:tangent-cone} is that the tangent cone initially inherits only a convex geodesic bicombing in the sense of Descombes--Lang \cite{DL}, rather than Busemann nonpositive curvature.
In particular, uniqueness of geodesics is not automatic. The key is to establish this uniqueness using special properties of the inherited bicombing that arise from Busemann convexity of the original space.

The proof of Theorem~\ref{thm:splitting-intro} largely follows Andreev's approach in the nonbranching case \cite{Andreev2017}.
A key ingredient is the normed strip lemma of Bowditch \cite{Bowditch1995}, which we use to establish a one-dimensional splitting along a nonbranching line through the vertex.
The resulting quotient is again a globally GNPC space of cone type.
By studying the behavior of nonbranching lines under the quotient projection, we can iterate this construction to obtain the desired decomposition.

To prove Theorems~\ref{thm:dimension}--\ref{thm:rectifiability}, we develop the theory of strainers from an infinitesimal viewpoint, building on our previous work \cite{FG}.
The splitting theorem allows us to characterize $(k,0)$-strained points through the maximal nonbranching subspaces of their tangent cones.
By comparing our definition of strainers with that in \cite{FG}, we also obtain the local properties of strainer maps needed in the subsequent arguments.

The proofs of Theorems~\ref{thm:dimension} and \ref{thm:rectifiability} follow the approach of Lytchak--Nagano \cite{LN-G}.
The key ingredient is the extension property of strainer maps established in our previous work \cite{FG}, with a slight modification.
Using this property, we show that the set of points where a strainer map cannot be extended to higher rank can be covered by countably many compact subsets on which the map is bi-Lipschitz.

To prove Theorem~\ref{thm:local-dimension}, the logarithmic map gives $\dim T_pX\le\dim_pX$.
The key to the reverse inequality is the upper semicontinuity of the infinitesimal dimension.
In establishing this property, we encounter an additional difficulty compared with the CAT case: the norms arising from tangent cones may vary from point to point.
We overcome this difficulty by using John's ellipsoid theorem \cite{John1948}, following the idea of \cite[Lemma~5.3]{FT}.

The proof of Theorem~\ref{thm:regular-part} uses the bi-Lipschitz charts provided by strainer maps, as established in \cite{FG}, to construct the Lipschitz manifold parts $M^k$.
The codimension-one estimate for $\bar X^k\setminus M^k$ follows from Theorem~\ref{thm:rectifiability}, together with an analogue of \cite[Lemma~11.7]{LN-G} proved by a different method.
The codimension-two estimate for $M^k\setminus\mathcal R_k$ is obtained from the same theorem by adapting the proof in \cite[Section~14.2]{LN-G} using our splitting theorem.

The proof of Theorem~\ref{thm:cone-no-tripod} follows the inductive approach of Lytchak--Nagano \cite{LN-T}.
At each point away from the vertex, the radial direction gives a nonbranching line in the tangent cone. Our splitting theorem then allows us to pass to a lower-dimensional quotient and apply the inductive hypothesis.
The topological arguments rely on the homotopy stability of strainer fibers and the manifold recognition theorem from \cite{FG}.
Finally, Theorem~\ref{thm:no-tripod} follows by applying Theorem~\ref{thm:cone-no-tripod} to tangent cones, together with the same topological tools.

\begin{org}
Section~\ref{sec:preliminaries} recalls basic notions and introduces spaces of cone type.
Sections~\ref{sec:tangent-cones} and \ref{sec:splitting} establish the structure of tangent cones (Theorem~\ref{thm:tangent-cone}) and the splitting theorem (Theorem~\ref{thm:splitting-intro}), respectively.
Building on these results, we develop the theory of strainers in Section~\ref{sec:strainers} and use it in Section~\ref{sec:dimension-rectifiability} to prove the dimensional and rectifiability results (Theorems~\ref{thm:dimension}--\ref{thm:rectifiability}).
Section~\ref{sec:topological-regularity} is devoted to the topological results (Theorems~\ref{thm:cone-no-tripod} and \ref{thm:no-tripod}).
\end{org}

\begin{ack}
The authors would like to thank Stephan Stadler for giving them the opportunity to collaborate on Busemann spaces.
They are also grateful to Alexander Lytchak, Koichi Nagano, Bang-Xian Han, Liming Yin, Shin-ichi Ohta, Tomohiro Fukaya, and Kenshiro Tashiro for helpful discussions.
The first author was supported by JSPS KAKENHI Grant No.~25K23336.
The second author was supported by NSFC Grant No.~12201102.
\end{ack}

\begin{ai}
By July 2026, the authors had obtained most of the results in this paper and worked out their proofs without the use of AI. The authors subsequently used ChatGPT (GPT-6, OpenAI) to facilitate the preparation of the manuscript and to refine some of the results and proofs (especially the proof of Theorem~\ref{thm:tangent-cone}). This was done primarily through iterative discussions of the mathematical arguments and their exposition, building on proof strategies already developed by the authors. The authors made all decisions regarding the content and organization of the paper and take full responsibility for its contents.
\end{ai}

\section{Preliminaries}\label{sec:preliminaries}

In this section, we recall some basic notions and properties of geodesic spaces, BNPC spaces, GNPC spaces, and spaces of cone type.

\begin{nota}
We write $d(x,y)$ for the distance between two points.
The open and closed metric balls centered at $p$ of radius $r$ are denoted by $B(p,r)$ and $\bar B(p,r)$, respectively, and $\partial B(p,r)$ denotes the metric sphere.
When necessary, we indicate the ambient space by a subscript.
The distance function from $p$ is denoted by $d_p=d(p,\cdot)$.
For a metric space $X$ and $\lambda>0$, we denote by $\lambda X$ the space $X$ with its metric multiplied by $\lambda$.
We write $xy$ for a chosen geodesic segment from $x$ to $y$, whenever there is no ambiguity.
\end{nota}

\subsection{Geodesic spaces}

A \emph{geodesic} is a constant-speed shortest path, and a \emph{local geodesic} is a curve that is locally a geodesic.
We allow constant geodesics but leave nonconstancy implicit when it is clear from the context.
A (nonconstant) geodesic defined on $[0,\infty)$ or $\R$ is called a \emph{ray} or a \emph{line}, respectively.
We often identify geodesic segments, rays, and lines with their images.

Two geodesics emanating from the same point are called \emph{opposite} if, after reparametrization, they together form a local geodesic through that point.
A geodesic is called \emph{branching} if it shares a nondegenerate subsegment with another geodesic but the two then separate.
It is called \emph{nonbranching} otherwise.

A metric space is called \emph{geodesic} if any two points can be joined by a geodesic, and \emph{uniquely geodesic} if any two points are joined by a unique geodesic segment.
A geodesic space is \emph{locally geodesically complete} if every nonconstant local geodesic segment can be extended beyond its endpoints as a local geodesic, and \emph{geodesically complete} if every such segment extends to a local geodesic defined on $\R$.

A metric space is \emph{proper} if every closed bounded subset is compact.
Every complete, locally compact geodesic space is proper; see \cite[Theorem~2.5.28]{BBI}.

\subsection{BNPC spaces}\label{subsec:bnpc}

For background on BNPC spaces, see \cite{Papadopoulos,Jost}; see also \cite[Sections~2.3 and~2.4]{FG} for examples and comparisons with CAT($0$) spaces.

\begin{dfn}\label{def:bnpc}
A complete geodesic space $X$ is called \emph{Busemann nonpositively curved (BNPC)} if, for any two constant-speed geodesics $\gamma,\eta:[0,1]\to X$, the function
\[
t\longmapsto d(\gamma(t),\eta(t))
\]
is convex.
We call this condition \emph{Busemann convexity}.
\end{dfn}

Every BNPC space is uniquely geodesic, and every local geodesic is a geodesic.
Moreover, all open and closed metric balls are convex, and every nonempty convex subset is contractible by geodesic contraction.
A BNPC space is geodesically complete if and only if it is locally geodesically complete (cf.~\cite[Proposition~9.1.28]{BBI}).

We will use two elementary consequences of Busemann convexity, related to the two notions of angles introduced in Section~\ref{subsec:angles}.
If $\gamma$ and $\eta$ are geodesics with the same initial point, then
\begin{equation}\label{eq:busemann-monotonicity}
t\longmapsto\frac{d(\gamma(t),\eta(t))}{t}
\end{equation}
is nondecreasing for $t>0$.
Likewise, for a point $p$ and a geodesic $\zeta$,
\begin{equation}\label{eq:distance-quotient}
t\longmapsto\frac{d(p,\zeta(t))-d(p,\zeta(0))}{t}
\end{equation}
is nondecreasing for $t>0$.
In particular, both quotients admit limits as $t\to0$.
The corresponding inequalities were called \emph{Busemann monotonicity} and \emph{Busemann convexity}, respectively, in \cite[Remark~2.2]{FG}.
To avoid confusion with Definition~\ref{def:bnpc}, we do not use this terminology here.

\subsection{GNPC spaces and tiny balls}

A metric space is \emph{locally BNPC} if every point has a neighborhood that is BNPC with respect to the ambient metric.
In our previous work \cite{FG}, we introduced the following notion.

\begin{dfn}\label{def:gnpc}
A \emph{GNPC space} is a separable, locally compact, locally geodesically complete, locally BNPC space.
\end{dfn}

All these conditions except separability are local.
In particular, every open subset of a GNPC space is again GNPC.
Every GCBA space of nonpositive curvature in the sense of Lytchak--Nagano \cite{LN-G,LN-T} is also a GNPC space.

Following Lytchak--Nagano \cite{LN-G,LN-T}, we recall the notion of tiny balls.

\begin{dfn}\label{def:tiny}
Let $X$ be a GNPC space.
An open metric ball $B$ of radius $r$ in $X$ is called a \emph{tiny ball} if the concentric closed ball of radius $10r$, denoted by $10\bar B$, is a compact BNPC space.
\end{dfn}

Every geodesic segment in $B$ can be extended at least $9r$ beyond each endpoint within $10\bar B$.
Every point of $X$ admits arbitrarily small tiny balls centered at it.
By separability, $X$ admits a countable cover by tiny balls.

The following properties are BNPC analogues of \cite[Propositions~5.1 and~5.3]{LN-G}.
Recall that a metric space is called \emph{doubling} if there exists a constant $N$ such that every ball of radius $r>0$ can be covered by at most $N$ balls of radius $r/2$. Such a constant $N$ is called a \emph{doubling constant}.

\begin{prop}\label{prop:tiny-properties}
Let $X$ be a GNPC space and $B$ a tiny ball.
Then $B$ is doubling and has finite Hausdorff dimension.
Moreover, for every $\varepsilon>0$ there exist $N$ and a $(1+\varepsilon)$-bi-Lipschitz embedding
\[
B\longrightarrow(\R^N,\|\cdot\|_\infty).
\]
The doubling constant of $B$ and the dimension $N$ can be bounded in terms of the cardinalities of separated subsets of $10\bar B$ at suitable scales.
\end{prop}

For the doubling property, see \cite[Proposition~3.1]{FG}; for the embedding, see \cite[Lemma~6.7 and Remark~6.8]{FG-Finsler}.
Both results use geodesic extension and Busemann convexity to control geometry at smaller scales by finite nets in the fixed compact ball $10\bar B$.
The same idea will reappear in the construction of tangent cones in Section~\ref{sec:tangent-cones}.

\subsection{Spaces of cone type}\label{subsec:cone-type-preliminaries}

We now introduce another class of spaces that plays a central role in this paper: globally GNPC spaces of cone type.
The notion of cone type was introduced by Andreev \cite{Andreev2014,Andreev2017} for BNPC G-spaces, where geodesics do not branch.
Here we consider it in a broader setting, allowing branching geodesics.

We call a proper, geodesically complete BNPC space a \emph{globally GNPC space}.
We define cone type as follows.

\begin{dfn}\label{def:cone-type}
Let $T$ be a globally GNPC space and $o\in T$.
We say that $T$ is \emph{of cone type} with vertex $o$ if every nonconstant geodesic segment emanating from $o$ extends uniquely to a ray and
\[
d(\lambda u,\lambda v)=\lambda d(u,v)
\]
for all $u,v\in T$ and $\lambda\ge0$, where $\lambda u$ denotes the point on the unique ray through $u$ at distance $\lambda d(o,u)$ from $o$.
\end{dfn}

For $\lambda>0$, the maps
\[h_\lambda:T\to T,\qquad h_\lambda(u)=\lambda u,\]
are called \emph{radial homotheties} centered at $o$.
For a space of cone type with vertex $o$, we write $|u|=d(o,u)$ when convenient.

For later use, we recall some basic properties of Busemann functions on cone-type spaces.
For a unit-speed ray $\gamma$ emanating from $o$, define its \emph{Busemann function} by
\[
b_\gamma(u):=\lim_{t\to\infty}
\bigl(d(u,\gamma(t))-t\bigr).
\]
By the triangle inequality, the limit exists and equals the corresponding infimum over $t\ge 0$.
The function $b_\gamma$ is $1$-Lipschitz and convex, where the latter follows from the BNPC property.
Moreover, the cone-type property implies that $b_\gamma$ is positively homogeneous, i.e.,
\[
b_\gamma(\lambda u)=\lambda b_\gamma(u)
\]
for every $u\in T$ and $\lambda>0$.

\begin{rem}\label{rem:g-spaces}
For comparison with Andreev's setting, we clarify the relation between GNPC spaces and G-spaces.
Roughly speaking, a \emph{G-space} (introduced by Busemann \cite{Busemann1955}) is a complete, locally compact geodesic space in which geodesics admit locally unique extensions.
Globally GNPC spaces without branching geodesics are precisely BNPC G-spaces.
More generally, complete geodesic GNPC spaces without branching geodesics are precisely locally BNPC G-spaces.
For the precise definition of a G-space, we refer to \cite[Section~2.1]{FG-Finsler}.
\end{rem}

\section{Tangent cones}\label{sec:tangent-cones}

In this section, we prove Theorem~\ref{thm:tangent-cone}.
The nonbranching case was established by Andreev \cite[Lemma~6]{Andreev2014}.
His proof uses the uniqueness of geodesic extensions to obtain a uniform lower bound for the moduli of convexity of the rescaled metrics and then applies his stability result \cite[Theorem~4.3]{Andreev2009}.
The argument for obtaining this uniform lower bound does not carry over directly to the branching case (cf.~\cite{FT}).
Instead, we establish the uniqueness of geodesics in the tangent cone by exploiting special properties of the inherited geodesic bicombing.

The organization of this section is as follows.
In Section~\ref{subsec:tangent-bicombings}, we recall standard results identifying the geodesic tangent cone with the Gromov--Hausdorff tangent cone and equipping it with a convex geodesic bicombing.
In Section~\ref{subsec:radial-uniqueness}, we establish the uniqueness of geodesics from the vertex using the special properties of this bicombing.
Finally, in Section~\ref{subsec:shortest-path-uniqueness}, we reduce the uniqueness of arbitrary geodesics to the radial case by using translations along radial rays.

\subsection{Tangent cones and bicombings}\label{subsec:tangent-bicombings}

We first introduce two notions of tangent cones, the geodesic tangent cone and the Gromov--Hausdorff tangent cone, and show that they coincide for GNPC spaces.
For a general treatment of tangent cones in metric spaces, see \cite{Lytchak2004}.

\begin{dfn}\label{def:geodesic-tangent}
Let $X$ be a GNPC space and $p\in X$.
Let $\Gamma_p$ be the set of germs of unit-speed geodesics emanating from $p$.
We define a pseudometric on $\Gamma_p\times[0,\infty)$ by
\[
d^*((\gamma,a),(\eta,b)):=\lim_{t\to0}\frac{d(\gamma(at),\eta(bt))}{t}.
\]
The limit exists by Busemann convexity and equals the infimum of the corresponding quotients over sufficiently small $t>0$.
The metric quotient of $\Gamma_p\times[0,\infty)$ by $d^*$ is called the \emph{geodesic tangent cone} of $X$ at $p$, denoted by $T_p^gX$.
We denote by $o$ the equivalence class of $(\gamma,0)$ and call it the \emph{vertex} of $T_p^gX$.
\end{dfn}

The metric quotient is proper, and hence complete, as shown in the proof of Lemma~\ref{lem:gh-tangent} below.
Thus no completion is needed here.

The construction gives a natural family of radial homotheties.
For $\lambda>0$, define a map $h_\lambda:T_p^gX\to T_p^gX$ by
\[
h_\lambda[(\gamma,a)]=[(\gamma,\lambda a)].
\]
By the definition of the tangent metric, we have
\[
d(h_\lambda(u),h_\lambda(v))=\lambda d(u,v)
\]
for any $u,v\in T_p^gX$.

In particular, for every $u\in T_p^gX\setminus\{o\}$, the curve $t\mapsto h_t(u)$, with $h_0(u)=o$, is a geodesic ray emanating from $o$.
This ray is called \emph{radial}.
At this stage, we do not know whether radial geodesics are the unique geodesics joining $o$ to their endpoints.
This will be established in Section~\ref{subsec:radial-uniqueness}.

\begin{dfn}\label{def:gh-tangent}
Let $X$ be a GNPC space and $p\in X$.
For a sequence of positive numbers $\lambda_i\to\infty$, a pointed Gromov--Hausdorff limit
\[
(T_p^{(\lambda_i)}X,o):=\lim_{i\to\infty}(\lambda_i X,p),
\]
if it exists, is called a \emph{Gromov--Hausdorff tangent cone} of $X$ at $p$ associated with $(\lambda_i)$.
Here $\lambda_i X$ denotes $X$ with its metric multiplied by $\lambda_i$, and $o$ is the limit base point.
\end{dfn}

By the local doubling property established in Proposition~\ref{prop:tiny-properties}, every sequence $\lambda_i\to\infty$ admits a subsequence for which the pointed Gromov--Hausdorff limit exists.
A priori, this limit may depend on the choice of the sequence.

We recall a brief proof of the following result, following \cite[Lemma~5.6 and Corollary~5.7]{LN-G}; see also \cite[Claim~5.17]{FT} for more details.

\begin{lem}\label{lem:gh-tangent}
Let $X$ be a GNPC space and $p\in X$.
Then the geodesic tangent cone $T_p^gX$ is isometric to every Gromov--Hausdorff tangent cone of $X$ at $p$.
In particular, the Gromov--Hausdorff tangent cone is unique up to isometry.
\end{lem}

In view of this lemma, we identify the geodesic tangent cone and the Gromov--Hausdorff tangent cone and denote them simply by $T_pX$, with vertex $o$.

\begin{proof}
Choose a tiny ball $B(p,\rho)$.
For $x\in B(p,\rho)\setminus\{p\}$, let $\gamma_x$ denote the unit-speed geodesic from $p$ to $x$.
The logarithmic map
\begin{equation}\label{eq:log-map}
\log_p x=[(\gamma_x,d(p,x))]
\end{equation}
is $1$-Lipschitz by the definition of the tangent metric (Definition~\ref{def:geodesic-tangent}) and Busemann convexity.
By local geodesic completeness, $\log_p$ maps $\bar B(p,r)$ onto $\bar B(o,r)$ for every $0<r<\rho$.
In particular, since $\bar B(p,r)$ is compact, $T_p^gX$ is proper.

Fix $\varepsilon>0$.
By compactness, we can choose finitely many geodesics from $p$ of length $\rho$ whose endpoints form an $\varepsilon\rho$-net of $\partial B(p,\rho)$.
By Busemann convexity, their restrictions to $[0,r]$ form an $\varepsilon r$-dense subset of $B(p,r)$.
On these finitely many geodesics, the rescaled distances converge uniformly to the tangent metric by Definition~\ref{def:geodesic-tangent}.
Consequently,
\[
\sup_{x,y\in B(p,r)}
\left|d(x,y)-d^*(\log_p x,\log_p y)\right|=o(r).
\]
Together with the surjectivity of $\log_p$, this proves the pointed Gromov--Hausdorff convergence to $T_p^gX$.
\end{proof}

\begin{rem}\label{rem:tangent-doubling}
By Proposition~\ref{prop:tiny-properties} and Lemma~\ref{lem:gh-tangent}, the tangent cones of a GNPC space are doubling.
Moreover, their doubling constants are uniformly bounded as the base point varies in a fixed tiny ball.
These properties will play an important role in Section~\ref{sec:dimension-rectifiability} but are not needed in this section.
\end{rem}

We next recall the notion of a convex geodesic bicombing introduced by Descombes--Lang \cite{DL}.
It generalizes the BNPC condition by requiring convexity only along a distinguished family of geodesics.
See also \cite[Section~7.4]{FG}.

\begin{dfn}\label{def:bicombing}
Let $Y$ be a geodesic space.
A \emph{geodesic bicombing} on $Y$ is a map
\[
\sigma:Y\times Y\times[0,1]\longrightarrow Y
\]
such that, for every $x,y\in Y$, the curve $\sigma_{xy}(t):=\sigma(x,y,t)$ is a constant-speed geodesic from $x$ to $y$.
A geodesic bicombing $\sigma$ is called
\begin{enumerate}
\item \emph{reversible} if $\sigma_{yx}(t)=\sigma_{xy}(1-t)$;
\item \emph{consistent} if
\[
\sigma_{\sigma_{xy}(s),\sigma_{xy}(t)}(r)
=\sigma_{xy}((1-r)s+rt)
\]
for $0\le s\le t\le1$ and $r\in[0,1]$;
\item \emph{convex} if the function
\[
t\longmapsto d(\sigma_{xy}(t),\sigma_{zw}(t))
\]
is convex for every $x,y,z,w\in Y$.
\end{enumerate}
\end{dfn}

Every BNPC space admits a unique consistent, reversible, convex geodesic bicombing.
Conversely, a complete, uniquely geodesic space admitting such a bicombing is BNPC.
Thus this notion weakens the BNPC condition by dropping the uniqueness of geodesics.

As in the BNPC case (Section~\ref{subsec:bnpc}), for a consistent, reversible, convex geodesic bicombing $\sigma$, every local $\sigma$-geodesic is a $\sigma$-geodesic.
Consequently, if the underlying space is complete, local extendability of $\sigma$-geodesics implies their global extendability to complete $\sigma$-lines.

The advantage of this weaker notion is that it is stable under Gromov--Hausdorff convergence.
In particular, we have the following.

\begin{lem}\label{lem:tangent-bicombing}
Let $X$ be a GNPC space and $p\in X$.
Then $T_pX$ admits a consistent, reversible, convex geodesic bicombing $\sigma$.
Moreover, every nonconstant $\sigma$-geodesic segment extends to a complete $\sigma$-line.
\end{lem}

\begin{proof}
By \cite[Proposition~7.25]{FG}, consistent, reversible, convex geodesic bicombings are stable under Gromov--Hausdorff convergence, as is their local extendability.
The unique geodesics in tiny balls therefore induce such a bicombing $\sigma$ on $T_pX$, which is locally extendable by the local geodesic completeness of $X$.
Since $T_pX$ is complete, every $\sigma$-geodesic segment extends to a complete $\sigma$-line.
\end{proof}

\subsection{Radial uniqueness}\label{subsec:radial-uniqueness}

In this subsection, we establish the uniqueness of geodesics from the vertex of the tangent cone.
Throughout the remainder of Section~\ref{sec:tangent-cones}, we fix the following setting and notation.

\begin{nota}
Let $X$ be a GNPC space and $p\in X$.
Write $T=T_pX$, let $o$ be its vertex, and fix a convex geodesic bicombing $\sigma$ on $T$ as in Lemma~\ref{lem:tangent-bicombing}.
We denote by $h_t$ the radial homothety with factor $t$ and write $|u|=d(o,u)$ for $u\in T$.
\end{nota}

We begin with two special properties of $\sigma$ at $o$, inherited from its construction.

\begin{lem}\label{lem:radial-antipodal}
The bicombing $\sigma$ satisfies the following:
\begin{enumerate}
\item For every $v\in T$ and $t\in[0,1]$, we have
\[
\sigma_{ov}(t)=h_t(v).
\]
\item If $u,v\in T$ satisfy
\[
d(u,v)=|u|+|v|,
\]
then $\sigma_{uv}$ passes through $o$.
\end{enumerate}
\end{lem}

We call (1) the \emph{radial property} and (2) the \emph{antipodal property} of $\sigma$. Note that the radial property identifies the distinguished $\sigma$-geodesic from $o$ to each point but does not yet assert the uniqueness of geodesics from $o$. Both properties will be essential below.

\begin{proof}
The first assertion follows from the construction of the tangent cone and the inherited bicombing.

For the second, choose unit-speed geodesics $\gamma_u,\gamma_v$ from $p$ representing $u,v$, and put
\[
u_r=\gamma_u(r|u|),\qquad
v_r=\gamma_v(r|v|).
\]
By the definition of the tangent metric (Definition~\ref{def:geodesic-tangent}), Busemann convexity, and the triangle inequality,
\[
d(u,v)\le r^{-1}d_X(u_r,v_r)\le |u|+|v|.
\]
Under the assumption, equality holds throughout.
Thus the geodesic segment from $u_r$ to $v_r$ passes through $p$.
Passing to the rescaled limit, we conclude that $\sigma_{uv}$ passes through $o$.
\end{proof}

\begin{rem}\label{rem:geodesic-lifting}
The proof of Lemma~\ref{lem:radial-antipodal}(2) is based on a simple property of the logarithmic map $\log_p$.
We record this property in a more general form, since we will use it repeatedly throughout the paper.

Let $F:(Z,z)\to(W,w)$ be a $1$-Lipschitz map between pointed geodesic spaces preserving distances from the base points.
Suppose that $u,v\in Z$ are such that $F(u)$ and $F(v)$ are joined by a geodesic segment through $w$.
Then
\[
d(u,z)+d(z,v)=d(F(u),F(v))\le d(u,v)\le d(u,z)+d(z,v).
\]
Thus $u$ and $v$ are joined by a geodesic segment through $z$.
\end{rem}

We now use Lemma~\ref{lem:radial-antipodal} to construct, for any $\sigma$-line, a parallel radial $\sigma$-line through $o$.
The proof is based on the same idea as Andreev's construction of homothetic lines in BNPC G-spaces of cone type \cite[Lemmas~7 and~8]{Andreev2017}.
The difficulty here is that we have to work with a convex geodesic bicombing without assuming the uniqueness of geodesics.

\begin{lem}\label{lem:radial-limit}
Let $\ell:\mathbb R\to T$ be a unit-speed $\sigma$-line.
Then there exists a unit-speed $\sigma$-line $\ell_0:\mathbb R\to T$ with $\ell_0(0)=o$ such that
\begin{equation}\label{eq:radial-distance}
d(\ell(t+h),\ell_0(t))=d(\ell(h),o)
\end{equation}
for all $t,h\in\mathbb R$.
\end{lem}

\begin{proof}
For $s>0$, define a unit-speed geodesic line by
\[
\ell_s(t)=h_s(\ell(t/s)).
\]
Note that we do not yet know whether $\ell_s$ is a $\sigma$-line.
Nevertheless, using the radial property (Lemma~\ref{lem:radial-antipodal}(1)), we will show that $\ell_s$ converges uniformly to a geodesic line $\ell_0$ through $o$. We will then use both the radial and antipodal properties (Lemma~\ref{lem:radial-antipodal}(1)--(2)) to show that $\ell_0$ is a $\sigma$-line, which will enable us to prove the distance identity \eqref{eq:radial-distance} by convexity.

Suppose $0<s_1<s_2$, and set $q=s_1/s_2$.
Applying $h_{s_2}^{-1}$ to $\ell_{s_1}(t)$ and $\ell_{s_2}(t)$, we obtain $h_q(\ell(t/s_1))$ and $\ell(t/s_2)$, respectively.
These are the time-$q$ points on the $\sigma$-geodesics from $o$ and $\ell(0)$ to the common endpoint $\ell(t/s_1)$ (by the radial property in Lemma~\ref{lem:radial-antipodal}(1) and the fact that $\ell$ is a $\sigma$-line, respectively).
See Figure~\ref{fig:radial-limit}.

\begin{figure}[ht]
\centering
\begin{tikzpicture}
  \coordinate (O) at (0,0);
  \coordinate (A) at (0,3);
  \coordinate (B) at (8,3);
  \coordinate (Q) at (4.8,3);
  \coordinate (P) at (4.8,1.8);
  \coordinate (C) at (3.36,1.26);
  \coordinate (D) at (3.36,2.1);

  \draw (-1,3) -- (9,3) node[right] {$\ell$};
  \draw (O) -- (B);
  \draw (O) -- (Q);

  \draw[densely dashed] (O) -- (A);
  \draw[densely dashed] (P) -- (Q);
  \draw[densely dashed] (C) -- (D);

  \foreach \X in {O,A,B,P,Q,C,D}
    \fill (\X) circle (1.5pt);

  \node[below left] at (O) {$o$};
  \node[above] at (A) {$\ell(0)$};
  \node[above] at (Q) {$\ell(t/s_2)$};
  \node[above] at (B) {$\ell(t/s_1)$};
  \node[below right] at (P) {$h_q(\ell(t/s_1))$};
  \node[below right] at (C) {$\ell_{s_1}(t)$};
  \node[above left] at (D) {$\ell_{s_2}(t)$};
\end{tikzpicture}
\caption{}\label{fig:radial-limit}
\end{figure}

Thus convexity gives
\[
d(h_q(\ell(t/s_1)),\ell(t/s_2))
\le (1-q)d(o,\ell(0)).
\]
Applying the homothety $h_{s_2}$ to both points, we obtain
\[
d(\ell_{s_1}(t),\ell_{s_2}(t))
\le (s_2-s_1)d(o,\ell(0)).
\]
Consequently, $\ell_s$ converges uniformly as $s\to0$ to a unit-speed line $\ell_0$ through $o$, with
\begin{equation}\label{eq:radial-limit-estimate}
d(\ell_s(t),\ell_0(t))\le sd(o,\ell(0)).
\end{equation}

Passing to the limit as $s\to 0$ in the identity
\[
h_r(\ell_s(t))=\ell_{rs}(rt),
\]
we see that both halves of $\ell_0$ are radial.
By the radial property in Lemma~\ref{lem:radial-antipodal}(1), they are $\sigma$-rays, and the antipodal property in Lemma~\ref{lem:radial-antipodal}(2) makes $\ell_0$ a $\sigma$-line.

Since both $\ell$ and $\ell_0$ are $\sigma$-lines, for each fixed $h$, the function
\[
t\longmapsto d(\ell(t+h),\ell_0(t))
\]
is convex on $\mathbb R$.
By the estimate \eqref{eq:radial-limit-estimate} with $s=1$ and the triangle inequality, it is bounded above by $d(o,\ell(0))+|h|$.
Hence it is constant, and evaluating at $t=0$ proves \eqref{eq:radial-distance}.
\end{proof}

The preceding lemmas yield the following radial uniqueness.

\begin{prop}\label{prop:radial-unique}
For every $v\in T$, the radial segment from $o$ to $v$ is the unique geodesic segment joining them.
\end{prop}

\begin{proof}
Let $z\ne o,v$ satisfy
\[
d(o,z)+d(z,v)=d(o,v).
\]
Put $a=d(o,z)$ and $b=d(z,v)$.
Extend $\sigma_{zv}$ to a unit-speed $\sigma$-line $\ell$ with $\ell(0)=z$ and $\ell(b)=v$, and let $\ell_0$ be the line given by Lemma~\ref{lem:radial-limit}.
Set
\[
x=\ell(-a-b),\qquad
w=\ell(-a),\qquad
y=\ell_0(-b).
\]
See Figure~\ref{fig:radial-uniqueness}.

\begin{figure}[ht]
\centering
\begin{tikzpicture}[x=0.014cm,y=-0.014cm]
  \coordinate (X) at (115,65);
  \coordinate (W) at (235,65);
  \coordinate (Z) at (405,65);
  \coordinate (V) at (525,65);
  \coordinate (Y) at (197,211);
  \coordinate (O) at (317,211);

  \draw (55,65) -- (580,65) node[right] {$\ell$};
  \draw (55,211) -- (580,211) node[right] {$\ell_0$};
  \draw (Z) -- (O);
  \draw[densely dashed] (X) -- (Y);
  \draw[densely dashed] (W) -- (O);

  \foreach \P in {X,W,Z,V,Y,O}
    \fill (\P) circle (1.5pt);

  \node[above] at (X) {$x$};
  \node[above] at (W) {$w$};
  \node[above] at (Z) {$z$};
  \node[above] at (V) {$v$};
  \node[below] at (Y) {$y$};
  \node[below] at (O) {$o$};

  \node[below] at (175,65) {$b$};
  \node[below] at (320,65) {$a$};
  \node[below] at (465,65) {$b$};
  \node[left] at (405,140) {$a$};
  \node[above] at (257,211) {$b$};
\end{tikzpicture}
\caption{}\label{fig:radial-uniqueness}
\end{figure}

By the distance formula \eqref{eq:radial-distance},
\[
d(z,y)=d(o,v)=a+b,
\qquad
d(x,y)=d(o,w).
\]
Since $d(o,z)=a$ and $d(o,y)=b$, the antipodal property in Lemma~\ref{lem:radial-antipodal}(2) gives
\[
\sigma_{zy}\left(\frac{a}{a+b}\right)=o.
\]
On the other hand,
\[
\sigma_{zx}\left(\frac{a}{a+b}\right)=w.
\]
Thus convexity of the bicombing yields
\[
d(o,w)\le\frac{a}{a+b}d(x,y)
=\frac{a}{a+b}d(o,w).
\]
Since $a/(a+b)<1$, we obtain $w=o$.
Hence $\ell$ passes through $o$, and the radial property in Lemma~\ref{lem:radial-antipodal}(1) implies that $z$ lies on the radial segment from $o$ to $v$.
\end{proof}

Radial uniqueness yields the following strict midpoint inequality.

\begin{cor}\label{cor:strict-midpoint}
Let $u,v\in T$ be distinct points with $|u|=|v|=r$.
Then
\[
d\left(o,\sigma_{uv}(1/2)\right)<r.
\]
\end{cor}

\begin{proof}
Put $m=\sigma_{uv}(1/2)$, and suppose that $d(o,m)=r$; see Figure~\ref{fig:strict-midpoint}.

\begin{figure}[ht]
\centering
\begin{tikzpicture}[x=0.0135cm,y=-0.0135cm]
  \coordinate (O) at (75,135);
  \coordinate (U) at (505,60);
  \coordinate (V) at (505,210);
  \coordinate (H) at (290,97.5);
  \coordinate (M) at (505,135);

  \draw (O) -- (U) -- (V) -- cycle;
  \draw[densely dashed] (O) -- (M);
  \draw[densely dashed] (H) -- (M);

  \foreach \P in {O,U,V,H,M}
    \fill (\P) circle (1.5pt);

  \node[left] at (O) {$o$};
  \node[above right] at (U) {$u$};
  \node[below right] at (V) {$v$};
  \node[right] at (M) {$m$};
  \node[above left] at (H) {$h_{1/2}(u)$};

  \path (O) -- (V) node[midway, below] {$r$};
\end{tikzpicture}
\caption{}\label{fig:strict-midpoint}
\end{figure}

By convexity of the bicombing,
\[
d(h_{1/2}(u),m)\le \frac12d(o,v)=\frac r2.
\]
Since $d(o,h_{1/2}(u))=r/2$, the triangle inequality forces equality.
Thus $h_{1/2}(u)$ lies on a geodesic segment from $o$ to $m$.
By Proposition~\ref{prop:radial-unique}, this segment is radial, so
\[
h_{1/2}(u)=h_{1/2}(m).
\]
Hence $u=m$, which implies $u=v$, a contradiction.
\end{proof}

\subsection{Uniqueness of geodesics}\label{subsec:shortest-path-uniqueness}

We now prepare to deduce the uniqueness of geodesics from radial uniqueness.
We begin with a standard construction of nonexpansive maps that play the role of translations along radial rays.
In our setting, Lemma~\ref{lem:radial-limit} provides an additional distance identity for these maps.

\begin{lem}\label{lem:radial-transport}
Let $v\in T\setminus\{o\}$.
There exists a family of $1$-Lipschitz maps $\Phi_v^t:T\to T$, $t\ge0$, such that, for every $z\in T$, the curve $t\mapsto\Phi_v^t(z)$ is a $\sigma$-ray of speed $|v|$ starting at $z$, and
\begin{equation}\label{eq:transport-distance}
d(\Phi_v^t(z),h_t(v))=d(o,z).
\end{equation}
In particular, $\Phi_v^t(o)=h_t(v)$, and $\Phi_v^t$ preserves distances between $o$ and $z$.
\end{lem}

\begin{proof}
We first construct the required asymptotic $\sigma$-ray and show that it depends nonexpansively on its starting point.
We then use the radial rescaling construction of Lemma~\ref{lem:radial-limit} to prove the distance identity \eqref{eq:transport-distance}.

For $R>0$, consider the $\sigma$-geodesic segment
\[
\gamma_R(t)=\sigma_{z,h_R(v)}(t/R),
\qquad 0\le t\le R.
\]
By convexity and the radial property in Lemma~\ref{lem:radial-antipodal}(1), we have
\begin{equation}\label{eq:asymptotic-ray-approximation}
d(\gamma_R(t),h_t(v))
\le \left(1-\frac{t}{R}\right)d(o,z).
\end{equation}
See Figure~\ref{fig:radial-transport}.

\begin{figure}[ht]
\centering
\begin{tikzpicture}
  \coordinate (O) at (0,0);
  \coordinate (Z) at (1.4,2.3);
  \coordinate (B) at (11,0);
  \coordinate (U) at (2.2,0);
  \coordinate (G) at (3.32,1.84);
  \coordinate (V) at (3.6,2.3);

  \draw[->] (O) -- (11.7,0);
  \draw[densely dashed,->] (Z) -- (11.7,2.3);
  \draw (Z) -- (B);

  \draw[densely dotted] (O) -- (Z);
  \draw[densely dotted] (U) -- (G);

  \foreach \X in {O,Z,B,U,G,V}
    \fill (\X) circle (1.5pt);

  \node[below left] at (O) {$o$};
  \node[above left] at (Z) {$z$};
  \node[below] at (U) {$h_t(v)$};
  \node[below] at (B) {$h_R(v)$};
  \node[above] at (V) {$\gamma(t)$};
  \node[below, xshift=10pt, yshift=-5pt] at (G) {$\gamma_R(t)$};
\end{tikzpicture}
\caption{}\label{fig:radial-transport}
\end{figure}

Since $T$ is proper, a subsequence of $\gamma_R$ converges to a $\sigma$-ray $\gamma$ of speed $|v|$ starting at $z$.
Moreover, passing to the limit in \eqref{eq:asymptotic-ray-approximation}, we obtain
\begin{equation}\label{eq:asymptotic-ray-estimate}
d(\gamma(t),h_t(v))\le d(o,z).
\end{equation}
Such a ray is unique, since the distance between any two such $\sigma$-rays is convex, bounded, and vanishes at $t=0$.
Thus the whole family converges, and we define
\[
\Phi_v^t(z)=\gamma(t).
\]

Applying convexity to the $\sigma$-geodesics from $z,w$ to the common endpoint $h_R(v)$, and passing to the limit as $R\to\infty$, gives
\[
d(\Phi_v^t(z),\Phi_v^t(w))\le d(z,w).
\]
Therefore $\Phi_v^t$ is $1$-Lipschitz.

It remains to prove \eqref{eq:transport-distance}.
Extend the $\sigma$-ray $\gamma(t)=\Phi_v^t(z)$ to a complete $\sigma$-line $\ell$ with the same constant speed, and let $\ell_0$ be its radial limit given by Lemma~\ref{lem:radial-limit}, applied after a constant reparametrization.
For every $t\ge0$ and $s>0$, the estimate \eqref{eq:asymptotic-ray-estimate} gives
\[
d(h_s(\ell(t/s)),h_t(v))
=s\,d(\ell(t/s),h_{t/s}(v))
\le s\,d(o,z).
\]
Letting $s\to0$, we obtain $\ell_0(t)=h_t(v)$ for all $t\ge0$.
By the distance formula \eqref{eq:radial-distance},
\[
d(\Phi_v^t(z),h_t(v))
=d(\ell(t),\ell_0(t))
=d(o,\ell(0))
=d(o,z),
\]
as desired.
\end{proof}

We next use the nonexpansive maps constructed in Lemma~\ref{lem:radial-transport} to move one endpoint of a prescribed pair to the vertex while preserving the distance between the endpoints.

\begin{lem}\label{lem:endpoint-transport}
Let $a\in T\setminus\{o\}$ and $b\in T$.
Then there exists a $1$-Lipschitz map $\Phi:T\to T$ preserving distances between $o$ and every point of $T$ such that
\[
\Phi(a)=o,\qquad d(\Phi(a),\Phi(b))=d(a,b).
\]
\end{lem}

\begin{proof}
Let $\ell(t)=\Phi_a^t(b)$ for $t\ge0$, and extend this ray to a complete $\sigma$-line with the same speed $d(o,a)$.
Let $\ell_0$ be its radial limit given by Lemma~\ref{lem:radial-limit}, after a constant reparametrization.
By the same argument as in the previous proof, we have
\[
\ell_0(t)=h_t(a)\qquad(t\ge0).
\]
Put
\[
a^-=\ell_0(-1),\qquad b'=\ell(-1),
\]
and define $\Phi=\Phi_{a^-}^1$; see Figure~\ref{fig:endpoint-transport}.

\begin{figure}[ht]
\centering
\begin{tikzpicture}
  \coordinate (Bm) at (-2.4,2.3);
  \coordinate (B) at (0,2.3);
  \coordinate (Am) at (-2.4,0);
  \coordinate (O) at (0,0);
  \coordinate (A) at (2.4,0);

  \draw (-3.2,2.3) -- (3.2,2.3) node[right] {$\ell$};
  \draw (-3.2,0) -- (3.2,0) node[right] {$\ell_0$};

  \draw[densely dashed] (Bm) -- (O);
  \draw[densely dashed] (B) -- (A);

  \draw[->] (-0.4,2.7) -- (-2,2.7);
  \draw[->] (2,-0.45) -- (0.4,-0.45);

  \foreach \X in {Bm,B,Am,O,A}
    \fill (\X) circle (1.5pt);

  \node[above] at (Bm) {$b'$};
  \node[above] at (B) {$b$};
  \node[below] at (Am) {$a^-$};
  \node[below] at (O) {$o$};
  \node[below] at (A) {$a$};
\end{tikzpicture}
\caption{}\label{fig:endpoint-transport}
\end{figure}

By Lemma~\ref{lem:radial-transport}, $\Phi$ is $1$-Lipschitz and preserves distances between $o$ and any point of $T$.
Let us show the remaining properties.
By Lemma~\ref{lem:radial-limit}, the rays $t\mapsto\ell(-t)$ and $t\mapsto\ell_0(1-t)$ stay at bounded distance from $t\mapsto h_t(a^-)$.
By uniqueness of asymptotic $\sigma$-rays (see the proof of Lemma~\ref{lem:radial-transport}), we obtain
\[
\Phi(a)=o,\qquad \Phi(b)=b'.
\]
The distance formula \eqref{eq:radial-distance} therefore gives
\[
d(\Phi(a),\Phi(b))=d(o,b')=d(\ell_0(1),\ell(0))=d(a,b),
\]
as desired.
\end{proof}

We need one more elementary fact about metric intervals to prove Theorem~\ref{thm:tangent-cone}.
For $a,b\in T$, we call the set
\[
I(a,b)=\{z\in T:d(a,z)+d(z,b)=d(a,b)\}
\]
the \emph{metric interval} between $a$ and $b$.
It is the union of all geodesic segments joining $a$ and $b$.
In particular, the geodesic segment between $a$ and $b$ is unique if and only if $I(a,b)=\sigma_{ab}([0,1])$.

\begin{lem}\label{lem:interval}
The metric interval $I(a,b)$ is $\sigma$-convex, and $d(a,\cdot)$ is $\sigma$-affine on $I(a,b)$.
In particular, for every $r\ge0$, the set
\[
C_r=\{z\in I(a,b):d(a,z)=r\}
\]
is $\sigma$-convex.
See Figure~\ref{fig:metric-interval}.

\begin{figure}[ht]
\centering
\begin{tikzpicture}[scale=0.72, line cap=round,line join=round]
  \coordinate (A) at (0,0);
  \coordinate (B) at (8,0);

  \draw (A) .. controls (2,2.25) and (6,2.25) .. coordinate[pos=0.38] (U) (B);
  \draw (A) .. controls (2,-2.25) and (6,-2.25) .. coordinate[pos=0.38] (V) (B);
  \draw (U) -- (V);

  \foreach \P in {A,B,U,V}
    \fill (\P) circle (1.5pt);

  \node[left] at (A) {$a$};
  \node[right] at (B) {$b$};
  \path (U) -- (V) node[midway,left] {$C_r$};
  \node at (5.75,0) {$I(a,b)$};
\end{tikzpicture}
\caption{}\label{fig:metric-interval}
\end{figure}
\end{lem}

\begin{proof}
Let $z,w\in I(a,b)$, and put $x=\sigma_{zw}(t)$.
By convexity,
\[
\begin{aligned}
d(a,x)&\le(1-t)d(a,z)+td(a,w),\\
d(b,x)&\le(1-t)d(b,z)+td(b,w).
\end{aligned}
\]
The sum of the right-hand sides equals $d(a,b)$, while the triangle inequality gives
\[
d(a,x)+d(b,x)\ge d(a,b).
\]
Thus equality holds throughout.
Hence $x\in I(a,b)$, and $d(a,\cdot)$ is $\sigma$-affine on $I(a,b)$.
The last assertion follows immediately.
\end{proof}

We are now ready to prove Theorem~\ref{thm:tangent-cone}.

\begin{proof}[Proof of Theorem~\ref{thm:tangent-cone}]
We show that $T$ is uniquely geodesic.
By Proposition~\ref{prop:radial-unique}, it suffices to consider geodesics joining $a\in T\setminus\{o\}$ and $b\in T$.

Let $\Phi:T\to T$ be the nonexpansive map given by Lemma~\ref{lem:endpoint-transport}.
For every $z\in I(a,b)$, we have
\[
\begin{aligned}
d(a,b)
&=d(\Phi(a),\Phi(b))\\
&\le d(\Phi(a),\Phi(z))+d(\Phi(z),\Phi(b))\\
&\le d(a,z)+d(z,b)\\
&=d(a,b).
\end{aligned}
\]
Thus $\Phi$ maps $I(a,b)$ into $I(\Phi(a),\Phi(b))$, preserving distances to both endpoints.
Since $\Phi(a)=o$, Proposition~\ref{prop:radial-unique} implies that $I(\Phi(a),\Phi(b))$ is the unique radial segment from $o$ to $\Phi(b)$.

It follows that $\Phi$ is constant on each level set $C_r$ of $d(a,\cdot)$ in $I(a,b)$.
Since
\[
d(o,\cdot)=d(\Phi(o),\Phi(\cdot)),
\]
the function $d(o,\cdot)$ is also constant on $C_r$.
By Lemma~\ref{lem:interval}, $C_r$ is $\sigma$-convex, and hence Corollary~\ref{cor:strict-midpoint} implies that $C_r$ cannot contain two distinct points.
Thus the geodesic joining $a$ and $b$ is unique.

Hence $T$ is uniquely geodesic, and the convexity of $\sigma$ implies that $T$ is BNPC.
The remaining assertions follow from Section~\ref{subsec:tangent-bicombings}.
\end{proof}

The following example shows that, without geodesic completeness, a Gromov--Hausdorff tangent cone of a proper BNPC space need not be uniquely geodesic.

\begin{ex}\label{ex:non-bnpc-gh}
The construction is a modification of \cite[Example~2.9]{FT}.
Choose sequences $r_i\downarrow0$ and $m_i\to\infty$, with $m_i>1$, such that $r_{i+1}/r_i\to0$.
Let $D_i$ be the closed ball of radius $r_i$ in $(\R^2,\|\cdot\|_{m_i})$, where $\|\cdot\|_m$ denotes the $\ell^m$-norm.
Construct a metric space $Y$ by attaching each $D_i$ to $\R$, identifying its center with $r_i\in\R$.

The resulting space $Y$ is proper and BNPC, but not locally geodesically complete.
Setting $o=0\in\R\subset Y$, we have
\[
(r_i^{-1}Y,o)\longrightarrow (Y_\infty,o)
\]
in the pointed Gromov--Hausdorff topology, where $Y_\infty$ is obtained by attaching the closed unit ball of $(\R^2,\|\cdot\|_\infty)$ at its center to $1\in\R$.

Thus $Y_\infty$ is not uniquely geodesic, and hence not BNPC.
(On the other hand, the geodesic tangent cone $T_o^gY$ is isometric to $\R$.)
\end{ex}

\section{Splitting theorem}\label{sec:splitting}

In this section, we establish the splitting theorem for globally GNPC spaces of cone type.
We first introduce the necessary definitions and give a detailed version of Theorem~\ref{thm:splitting-intro}.

Recall that a geodesic line $a$ in a geodesic space is called \emph{nonbranching} if every geodesic line containing a nondegenerate subsegment of $a$ coincides with $a$.
Two geodesic lines are called \emph{parallel} if their Hausdorff distance is finite.

Let $T$ be a globally GNPC space of cone type with vertex $o$.
We define the \emph{maximal nonbranching subset} of $T$ by
\[
V_o:=\{o\}\cup\bigcup\left\{
a(\R):\begin{array}{l}
a\text{ is a nonbranching geodesic line}\\
\text{in }T\text{ passing through }o
\end{array}\right\}.
\]
More generally, for each $x\in T$, we denote by $V_x$ the union of $\{x\}$ and all geodesic lines through $x$ parallel to a nonbranching geodesic line through $o$.
Intuitively speaking, $V_x$ is $V_o$ translated by the ``vector'' $x$.

The following is a more detailed version of Theorem~\ref{thm:splitting-intro}.
It shows that $V_o$ and the sets $V_x$ play the roles of a linear subspace and its cosets in the quotient construction for normed vector spaces.

\begin{thm}\label{thm:splitting-detailed}
Let $T$ be a globally GNPC space of cone type with vertex $o$, and put $V=V_o$.
Then $V$ is isometric to a finite-dimensional strictly convex normed vector space.
Moreover, the following hold:
\begin{enumerate}
\item The sets $V_x$ form a partition of $T$ into closed convex subsets isometric to $V$.
Every geodesic line contained in any $V_x$ is nonbranching in $T$.
\item The quotient space
\[
T/V:=\{V_x:x\in T\},
\]
endowed with the Hausdorff distance, is a globally GNPC space of cone type with vertex $V$.
Its maximal nonbranching subset is $\{V\}$, and the natural projection $\pi:T\to T/V$ is an affine submetry.
\item There exists a bi-Lipschitz homeomorphism
\[
\Phi:T\longrightarrow V\times(T/V)
\]
whose second component is $\pi$ and which restricts to the identity on $V$, identified with $V\times\{V\}$.
\end{enumerate}
\end{thm}

The product $V\times(T/V)$ may be endowed with the Euclidean product metric or any bi-Lipschitz equivalent metric.
The notion of an affine submetry is recalled in Section~\ref{subsec:splitting-preliminaries}.

The special case $T=V$ recovers Andreev's theorem \cite{Andreev2017} for BNPC G-spaces of cone type.
In fact, his theorem will also be used in the proof below to establish the normed space structure of $V$.
Related decomposition results for BNPC spaces were obtained by Fukaya \cite{Fukaya2024}, who established a topological product decomposition along parallel geodesic lines, and by Pinto \cite{Pinto2017}, who studied decompositions using Clifford isometries.

\begin{rem}\label{rem:nonbranching-fibers}
In general, $V_x$ need not contain all nonbranching geodesic lines through $x$.
For example, let $T$ be the Euclidean cone of total angle greater than $2\pi$, with vertex $o$.
Every geodesic line through $o$ branches, so $V_o=\{o\}$ and $V_x=\{x\}$ for every $x\in T$.
On the other hand, every point $x\ne o$ lies on a nonbranching geodesic line avoiding $o$.
\end{rem}

\begin{rem}
One could further show that the sets $V_x$ are precisely the orbits under Clifford isometries of $T$ and that $V_o$ coincides with the set of all possible vertices of $T$.
In particular, $V_o$ is independent of the choice of $o$.
However, since our main interest lies in applying the splitting theorem to the structure theory of general GNPC spaces, we do not pursue these aspects further here.
\end{rem}

The organization of this section is as follows.
Section~\ref{subsec:splitting-preliminaries} recalls the preliminary facts and notions needed in the proof.
In Section~\ref{subsec:one-dimensional-splitting}, we prove the one-dimensional splitting theorem.
We then establish the maximal splitting in Section~\ref{subsec:maximal-splitting} by iterating the one-dimensional construction.
Finally, Section~\ref{subsec:comparison-cat} compares our results with the spherical join decomposition for geodesically complete CAT($1$) spaces.

\subsection{Preliminaries}\label{subsec:splitting-preliminaries}

We recall some basic facts about asymptotic rays and parallel lines in BNPC spaces, notably Bowditch's normed strip lemma \cite{Bowditch1995} and Andreev's result on the space of parallel lines \cite{Andreev2010} (cf.~\cite{Fukaya2024}).
We also recall the property of nearest-point projections in BNPC spaces and the notions of affine maps and submetries.

Two geodesic rays are called \emph{asymptotic} if their Hausdorff distance is finite.
Let $X$ be a proper BNPC space.
For any geodesic ray $a:[0,\infty)\to X$ and any $x\in X$, there exists a unique ray $b$ starting at $x$ asymptotic to $a$.
Moreover, with unit-speed parametrizations,
\[
d(a(t),b(t))\le d(a(0),x)
\qquad(t\ge0).
\]
These facts follow from the same compactness and convexity argument as in the first part of the proof of Lemma~\ref{lem:radial-transport}.
See also \cite[Proposition~10.1.7]{Papadopoulos}.

Recall that two geodesic lines are called \emph{parallel} if their Hausdorff distance is finite.
Let $X$ be a BNPC space and let $a,b:\R\to X$ be parallel lines with compatible unit-speed parametrizations.
By Busemann convexity, the function
\[
t\longmapsto d(a(t),b(t))
\]
is convex and bounded on $\R$, and hence constant.
In particular, two parallel lines passing through the same point must coincide.

A stronger description of parallel lines is given by the following normed strip lemma of Bowditch \cite[Section~1]{Bowditch1995}.

\begin{lem}\label{lem:normed-strip}
Any two distinct parallel lines in a BNPC space bound a convex subset isometric to a strip in a strictly convex normed plane.
\end{lem}

For a geodesic line $a$ in a BNPC space $X$, let $Y_a$ denote the set of all lines parallel to $a$, endowed with the Hausdorff distance $d_H$.
The following result of Andreev \cite[Lemma~2.7]{Andreev2010} ensures that the quotient retains the BNPC property; see also Fukaya \cite[Theorem~3.13 and Proposition~3.11]{Fukaya2024}, where uniqueness of geodesics in the quotient is proved explicitly.

\begin{lem}\label{lem:parallel-line-quotient}
Let $X$ be a BNPC space and $a$ a geodesic line in $X$.
Then $Y_a$ is a BNPC space.
\end{lem}

In addition to the above two lemmas, we often use the following basic fact.
In a proper BNPC space, every point has a unique nearest point in any nonempty closed convex subset; see, e.g., \cite[Proposition~8.4.8]{Papadopoulos}.

A map between geodesic spaces is called \emph{affine} if it maps every constant-speed geodesic segment to a constant-speed geodesic segment, possibly a point.
A map $f:X\to Y$ between metric spaces is called a \emph{submetry} if
\[
f(\bar B(x,r))=\bar B(f(x),r)
\]
for every $x\in X$ and $r\ge0$.
These two properties describe how the quotient projection in Theorem~\ref{thm:splitting-detailed} interacts with geodesics and metric balls, respectively.

\subsection{One-dimensional splitting}\label{subsec:one-dimensional-splitting}

In this subsection, we establish a one-dimensional splitting along a nonbranching line, which will be used in the proof of Theorem~\ref{thm:splitting-intro}.

\begin{prop}\label{prop:one-dimensional}
Let $T$ be a globally GNPC space of cone type with vertex $o$, and let $a$ be a nonbranching geodesic line through $o$.
Then every point of $T$ lies on a unique nonbranching geodesic line parallel to $a$.

Let $Y_a$ be the set of these lines, endowed with the Hausdorff distance, and let $\pi_a:T\to Y_a$ be the natural projection.
Then $Y_a$ is a globally GNPC space of cone type, and $\pi_a$ is an affine submetry.
Moreover, there exists a bi-Lipschitz homeomorphism
\[
T\longrightarrow Y_a\times\R
\]
whose projection to $Y_a$ coincides with $\pi_a$.
\end{prop}

The first assertion highlights the role of geodesic completeness and the cone-type structure: a single nonbranching line through the vertex gives rise to a foliation of the whole space by parallel nonbranching lines.

\begin{rem}\label{rem:fukaya-splitting}
Proposition~\ref{prop:one-dimensional} is closely related to Fukaya's topological product decomposition of the parallel set of a geodesic line in a BNPC space \cite[Theorem~1.2]{Fukaya2024}. By the first assertion of the proposition, this parallel set is the whole space, so Fukaya's theorem applies to $T$. Nevertheless, we give a direct proof without using his decomposition theorem. Moreover, our splitting map is the inverse of Fukaya's evaluation map \cite[Theorem~4.5]{Fukaya2024} and the argument below also shows that his map is bi-Lipschitz.
\end{rem}

\begin{proof}[Proof of Proposition~\ref{prop:one-dimensional}]
We divide the proof into four steps.
We first construct a foliation of $T$ by nonbranching lines parallel to $a$.
We then show that $\pi_a$ is an affine submetry and verify that $Y_a$ is again a globally GNPC space of cone type.
Finally, we construct the bi-Lipschitz decomposition.

\step{Step~1}
We show that every point of $T$ lies on a unique nonbranching line parallel to $a$.
The argument uses the radial rescaling construction, as in the proof of Lemma~\ref{lem:radial-limit} and Andreev's work in the setting of G-spaces \cite[Lemmas~7 and~8]{Andreev2017}.
We give the details here in the present setting.

Let $a:\R\to T$ be a unit-speed parametrization with $a(0)=o$, and fix $x\in T$.
As recalled in Section~\ref{subsec:splitting-preliminaries}, there exists a unique unit-speed ray $c_+$ starting at $x$ and asymptotic to the positive ray of $a$, satisfying
\begin{equation}\label{eq:one-dimensional-asymptotic}
d(c_+(t),a(t))\le d(o,x)
\qquad(t\ge0).
\end{equation}
By geodesic completeness, extend $c_+$ to a unit-speed line $c:\R\to T$ with $c(0)=x$.

For $0<\lambda<1$, define
\[
c_\lambda(t)=h_\lambda(c(t/\lambda)),
\qquad t\in\R,
\]
where $h_\lambda$ is the radial homothety centered at $o$.
See Figure~\ref{fig:one-dimensional-rescaling}.

\begin{figure}[ht]
\centering
\begin{tikzpicture}[scale=0.9, line cap=round]
  \coordinate (O) at (0,0);
  \coordinate (X) at (0,2.7);
  \coordinate (A) at (3,0);
  \coordinate (C) at (3,2.7);
  \coordinate (D) at (9,2.7);
  \coordinate (E) at (3,0.9);

  \draw[thick] (-0.8,2.7) -- (9.5,2.7);
  \draw[thick] (-0.8,0) -- (9.5,0);
  \draw[thick] (O) -- (D);

  \draw[densely dotted] (X) -- (O);
  \draw[densely dotted] (C) -- (A);

  \foreach \P in {O,X,A,C,D,E}
    \fill (\P) circle (1.6pt);

  \node[above left=5pt] at (X) {$x$};
  \node[below left=5pt] at (O) {$o$};
  \node[above=6pt] at (C) {$c(t)$};
  \node[above=6pt] at (D) {$c(t/\lambda)$};
  \node[below=6pt] at (A) {$a(t)$};
  \node[above left=2pt] at (E) {$c_\lambda(t)$};

  \node[right=6pt] at (9.5,2.7) {$c$};
  \node[right=6pt] at (9.5,0) {$a$};
\end{tikzpicture}
\caption{}\label{fig:one-dimensional-rescaling}
\end{figure}

Since $c(t)$ and $c_\lambda(t)$ are the time-$\lambda$ points on the geodesics from $x$ and $o$, respectively, to the common endpoint $c(t/\lambda)$, Busemann convexity gives
\begin{equation}\label{eq:one-dimensional-rescaling}
d(c(t),c_\lambda(t))
\le(1-\lambda)d(o,x)
\qquad(t\in\R).
\end{equation}
By properness, as $\lambda\to0$, a subsequence of the lines $c_\lambda$ converges to a unit-speed line $c_0$ through $o$.

For $t\ge0$, the homothety property and \eqref{eq:one-dimensional-asymptotic} give
\[
d(c_\lambda(t),a(t))=\lambda d(c(t/\lambda),a(t/\lambda))\le\lambda d(o,x).
\]
Hence $c_0(t)=a(t)$ for all $t\ge0$.
Since $a$ is nonbranching, we obtain $c_0=a$.
Letting $\lambda\to0$ in \eqref{eq:one-dimensional-rescaling}, we conclude that
\[
d(c(t),a(t))\le d(o,x)
\qquad(t\in\R).
\]
Thus $c$ is parallel to $a$.
Its uniqueness follows from the uniqueness of parallel lines through a given point, recalled in Section~\ref{subsec:splitting-preliminaries}.

Finally, we show that $c$ is nonbranching. Otherwise, we could choose a line $\tilde c\ne c$ agreeing with $c$ on a half-line. By the above argument (reversing the orientation of $a$ if necessary), $\tilde c$ is also parallel to $a$. This contradicts the uniqueness of a parallel line through a given point.

\step{Step~2}
We next show that the natural projection $\pi_a:T\to Y_a$ is an affine submetry.

By the normed strip lemma (Lemma~\ref{lem:normed-strip}), for every $x\in T$ and $L\in Y_a$, we have
\[
d(x,L)=d_H(\pi_a(x),L).
\]
Consequently,
\[
\pi_a(B(x,r))=B(\pi_a(x),r)
\]
for every $r>0$, and the same holds for closed balls.
Thus $\pi_a$ is a submetry.

To prove affinity, let $c$ be a constant-speed geodesic segment in $T$.
Unless $\pi_a\circ c$ is constant, $c$ is contained in a convex normed strip bounded by two $a$-parallel lines (Lemma~\ref{lem:normed-strip}).
Within this strip, $\pi_a$ agrees with the linear quotient by their common direction, and hence maps $c$ to a constant-speed geodesic segment.
Thus $\pi_a$ is affine.

\step{Step~3}
We verify that $Y_a$ is a globally GNPC space of cone type.

The BNPC property of $Y_a$ was recalled in Lemma~\ref{lem:parallel-line-quotient}.
Since $\pi_a$ is a submetry, every closed ball in $Y_a$ is the image of a closed ball in $T$.
Thus $Y_a$ is proper.

To prove geodesic completeness, let $L,M\in Y_a$ be distinct.
Choose $x\in L$ and $y\in M$, and extend the geodesic segment $xy$ to a line in $T$.
Since $\pi_a$ is affine and $L\ne M$, the image of this line is a geodesic line in $Y_a$ extending the segment $LM$.
Thus $Y_a$ is geodesically complete.

We now show that $Y_a$ is of cone type with vertex $a$.
For any $L,M\in Y_a$ and $\lambda>0$, the radial homothety $h_\lambda$ preserves $a$ and satisfies
\[
d_H(h_\lambda(L),h_\lambda(M))
=\lambda d_H(L,M).
\]
Thus $h_\lambda$ maps lines parallel to $a$ to lines parallel to $a$, and induces a homothety
\[
\bar h_\lambda:Y_a\to Y_a,\qquad
\bar h_\lambda(L)=h_\lambda(L).
\]
For $0<\lambda<1$, the normed strip bounded by $a$ and $L$ shows that $\bar h_\lambda(L)$ lies on the geodesic segment $aL$ at parameter $\lambda$.
Hence $Y_a$ is of cone type.

\step{Step~4}
Finally, we construct a bi-Lipschitz homeomorphism between $T$ and $Y_a\times\R$.
As noted in Remark~\ref{rem:fukaya-splitting}, the resulting map is the inverse of Fukaya's evaluation map \cite[Theorem~4.5]{Fukaya2024}.

We use the negative of the Busemann function associated with $a$, defined by
\[
h(x):=\lim_{t\to\infty}\bigl(t-d(x,a(t))\bigr).
\]
It is well-defined and $1$-Lipschitz.
The sign is chosen so that $h$ increases at unit speed in the direction of $a$ (and hence our splitting map is the inverse of Fukaya's map).

Indeed, let $L\in Y_a$ be parametrized by unit speed with orientation consistent with $a$.
By the normed strip lemma (Lemma~\ref{lem:normed-strip}), we have
\[
h(L(s))=h(L(0))+s
\]
for all $s\in\R$; see also \cite[Lemma~4.8]{Fukaya2024}.
Thus $h$ restricts to an isometry from each line $L$ onto $\R$.

Consequently,
\[
\Phi=(\pi_a,h):T\longrightarrow Y_a\times\R
\]
is a bijection.
Equip the product with the sum metric
\[
D((L,s),(M,t))
=d_H(L,M)+|s-t|.
\]
Since $\pi_a$ and $h$ are both $1$-Lipschitz,
\begin{equation}\label{eq:splitting-lipschitz}
D(\Phi(x),\Phi(y))\le 2d(x,y).
\end{equation}

Conversely, put
\[r=d_H(\pi_a(x),\pi_a(y))\]
and choose $z\in\pi_a(y)$ with $d(x,z)=r$ (see Figure~\ref{fig:one-dimensional-estimate}).
As $z$ and $y$ lie on the same parallel line, we have $d(z,y)=|h(z)-h(y)|$.
Moreover, since $h$ is $1$-Lipschitz, we have $|h(z)-h(x)|\le d(x,z)=r$.

\begin{figure}[ht]
\centering
\begin{tikzpicture}[scale=0.9, line cap=round]
  \coordinate (X) at (0,2.5);
  \coordinate (Z) at (0,0);
  \coordinate (Y) at (4.5,0);

  \draw[thick] (-1.2,2.5) -- (5.5,2.5);
  \draw[thick] (-1.2,0) -- (5.5,0);

  \draw[thick] (X) -- (Z);
  \draw[densely dashed] (X) -- (Y);

  \foreach \p in {X,Z,Y}
    \fill (\p) circle (1.6pt);

  \node[above=5pt] at (X) {$x$};
  \node[below=5pt] at (Z) {$z$};
  \node[below=5pt] at (Y) {$y$};
  \node[left=8pt] at (0,1.25) {$r$};

  \node[right=5pt] at (5.5,2.5) {$\pi_a(x)$};
  \node[right=5pt] at (5.5,0) {$\pi_a(y)$};
\end{tikzpicture}
\caption{}
\label{fig:one-dimensional-estimate}
\end{figure}

Therefore,
\begin{equation}\label{eq:splitting-colipschitz}
\begin{aligned}
d(x,y)
&\le d(x,z)+d(z,y)\\
&=r+|h(z)-h(y)|\\
&\le r+|h(z)-h(x)|+|h(x)-h(y)|\\
&\le 2r+|h(x)-h(y)|\\
&\le 2D(\Phi(x),\Phi(y)).
\end{aligned}
\end{equation}
Combining \eqref{eq:splitting-lipschitz} and \eqref{eq:splitting-colipschitz}, we conclude that $\Phi$ is bi-Lipschitz.
\end{proof}

\subsection{Maximal splitting}\label{subsec:maximal-splitting}

We now prove Theorem~\ref{thm:splitting-detailed}. Our proof follows Andreev's inductive approach in the setting of G-spaces \cite[proof of Theorem~1]{Andreev2017}. We first show that the maximal nonbranching subset $V$ is a BNPC G-space of cone type and apply Andreev's theorem to obtain its normed-space structure. We then iterate the one-dimensional splitting to construct the quotient $T/V$ and the bi-Lipschitz decomposition.

Let $T$ be a globally GNPC space of cone type with vertex $o$.
For every nonbranching line $a$ through $o$, let
\[
\pi_a:T\longrightarrow Y_a
\]
be the affine submetry given by Proposition~\ref{prop:one-dimensional}.
We prepare two lemmas for $\pi_a$.

We first describe the inverse images of lines under $\pi_a$; cf.~\cite[Lemma~5.7]{Fukaya2024}.

\begin{lem}\label{lem:plane-lift}
For every line $\ell\subset Y_a$, the inverse image $\pi_a^{-1}(\ell)$ is a convex subset isometric to a strictly convex normed plane.
\end{lem}

\begin{proof}
Put $W=\pi_a^{-1}(\ell)$.
Since $\pi_a$ is affine and $Y_a$ is uniquely geodesic, $W$ is convex.
To show that $W$ is isometric to a normed plane, we first express it as an increasing union of normed strips.

Parametrize $\ell$ by a unit-speed line $\Gamma:\R\to Y_a$, and write $L_s=\Gamma(s)$.
For $R>0$, put
\[
W_R=\pi_a^{-1}(\Gamma([-R,R])).
\]
By the normed strip lemma (Lemma~\ref{lem:normed-strip}), the lines $L_{-R}$ and $L_R$ bound a convex normed strip.
By the uniqueness of geodesics in $Y_a$, the foliation of this strip by lines parallel to $a$ projects precisely onto $\Gamma([-R,R])$.
Thus $W_R$ is this normed strip.

Fix $p\in L_0$, and let $c(s)$ be its unique nearest point in $L_s$.
The normed strip structure shows that $c:\R\to T$ is a unit-speed line satisfying $\pi_a\circ c=\Gamma$ (see Figure~\ref{fig:plane-lift}).

\begin{figure}[ht]
\centering
\begin{tikzpicture}[scale=0.9,line cap=round]
  \coordinate (P) at (-1.3,0);
  \coordinate (C) at (-1.3,1.7);
  \coordinate (F) at (2.0,1.7);

  \fill[black!5] (-3.7,-2.0) rectangle (3.7,3.3);

  \foreach \y in {-2.0,0,1.7,3.3}{
    \draw[thick] (-3.7,\y) -- (3.7,\y);
  }

  \draw[thick] (-1.3,-2.5) -- (-1.3,3.8);

  \fill (P) circle (1.6pt);
  \fill (C) circle (1.6pt);
  \fill (F) circle (1.6pt);

  \node[above=3pt] at (-1.3,3.8) {$c$};
  \node[below left=4pt] at (P) {$p$};
  \node[below left=4pt] at (C) {$c(s)$};
  \node[above=5pt] at (F) {$F(s,t)$};
  \node[right=6pt] at (3.7,1.7) {$L_s$};
  \node[right=6pt] at (3.7,0) {$L_0$};
  \node[anchor=north west] at (-3.45,3.05) {$W_R$};
\end{tikzpicture}
\caption{}
\label{fig:plane-lift}
\end{figure}

Choose unit-speed parametrizations $\gamma_s:\R\to L_s$ with $\gamma_s(0)=c(s)$ and orientations consistent with $a$.
Define
\[
F:\R^2\longrightarrow W,\qquad
F(s,t)=\gamma_s(t).
\]
For each $R>0$, the restriction of $F$ to $[-R,R]\times\R$ is an isometry onto $W_R$ for some strictly convex norm on $\R^2$.
Since these isometries come from the same map $F$, the corresponding norms agree on overlaps.
Consequently, they determine a single strictly convex norm for which $F$ is an isometry onto $W$.
\end{proof}

Next we compare nonbranching lines in $T$ and $Y_a$.

\begin{lem}\label{lem:nonbranching}
Let $b$ be a line in $T$.
Then $b$ is nonbranching in $T$ if and only if $\pi_a(b)$ is either a point or a nonbranching line in $Y_a$.
\end{lem}

\begin{proof}
If $\pi_a(b)$ is a point, then $b$ is a fiber of $\pi_a$, which is nonbranching by Proposition~\ref{prop:one-dimensional}.
Thus we may assume that $\ell=\pi_a(b)$ is a line.

Suppose that $b$ is nonbranching.
If another line $\ell'\subset Y_a$ shares a nondegenerate segment with $\ell$, then $\pi_a^{-1}(\ell')$ contains a nondegenerate segment of $b$.
By Lemma~\ref{lem:plane-lift}, this segment extends to a line $b'$ in the normed plane $\pi_a^{-1}(\ell')$ (see Figure~\ref{fig:nonbranching-lift}).
Nonbranching of $b$ implies $b'=b$, and hence $\ell=\ell'$.

\begin{figure}[ht]
\centering
\begin{tikzpicture}[scale=0.82, line cap=round, line join=round]
  \draw[densely dashed]
    (0,0) -- (-1.55,-2.25) -- (4.65,-2.25) -- (6.20,0);

  \draw[semithick]
    (-0.75,2.95) -- (5.45,2.95) -- (6.20,0) -- (0,0) -- cycle;
  \draw[semithick]
    (0,0) -- (1.05,-2.75) -- (7.25,-2.75) -- (6.20,0);
  \draw[semithick] (0,0) -- (6.20,0);

  \draw[very thick]
    (1.95,2.95) -- (2.75,0) -- (3.80,-2.75);
  \draw[very thick,densely dashed]
    (2.75,0) -- (1.35,-2.25);

  \node[anchor=east] at (-1.80,-1.55) {$\pi_a^{-1}(\ell')$};
  \node[anchor=west] at (7.40,-1.65) {$\pi_a^{-1}(\ell)$};

  \node[anchor=east] at (3.25,1.38) {$b$};
  \node[anchor=west] at (1.25,-0.72) {$b'$};
\end{tikzpicture}
\caption{}
\label{fig:nonbranching-lift}
\end{figure}

Conversely, suppose that $\ell$ is nonbranching and that a line $b'$ shares a nondegenerate segment with $b$.
By affinity, $\pi_a(b')$ is a line sharing a nondegenerate segment with $\ell$, and therefore equals $\ell$.
Thus $b$ and $b'$ lie in the same strictly convex normed plane $\pi_a^{-1}(\ell)$ and must coincide.
\end{proof}

Using the above two lemmas, we establish the normed-space structure of $V$ asserted in Theorem~\ref{thm:splitting-detailed}.

\begin{prop}\label{prop:normed-V}
Let $T$ be a globally GNPC space of cone type with vertex $o$, and put $V=V_o$.
Then $V$ is a closed convex subset of $T$ isometric to a finite-dimensional strictly convex normed vector space.
Moreover, every geodesic line contained in $V$ is nonbranching in $T$.
\end{prop}

\begin{proof}
We show that $V$ is a closed convex subset of $T$ in which every geodesic segment extends to a nonbranching line contained in $V$.
It then follows that $V$ is a BNPC G-space of cone type, and its normed-space structure follows from Andreev's theorem \cite[Theorem~1]{Andreev2017}.

\step{Step~1}
We first show that $V$ is convex and that every geodesic segment in $V$ extends to a nonbranching line contained in $V$.

Let $x,y\in V$ be distinct, and choose nonbranching lines $a,b$ through $o$ containing $x,y$, respectively.
If $a=b$, then $xy\subset a\subset V$.
Otherwise, put
\[
\ell=\pi_a(b),\qquad W=\pi_a^{-1}(\ell).
\]
Since $a\ne b$ and $\pi_a$ is affine, the image $\ell$ is a line.
By Lemma~\ref{lem:plane-lift}, $W$ is a convex subset isometric to a strictly convex normed plane containing $a$ and $b$ (see Figure~\ref{fig:convexity-V}).
Moreover, $\ell$ is nonbranching in $Y_a$ by Lemma~\ref{lem:nonbranching}, since $b$ is nonbranching in $T$.
The same lemma then implies that every line in $W$ is nonbranching in $T$, since its image under $\pi_a$ is either a point or $\ell$.

\begin{figure}[ht]
\centering
\begin{tikzpicture}[scale=0.9,line cap=round,line join=round]
  \coordinate (P1) at (-4.7,-1.6);
  \coordinate (P2) at (2.5,-1.6);
  \coordinate (P3) at (4.7,1.6);
  \coordinate (P4) at (-2.5,1.6);
  \draw[thin] (P1)--(P2)--(P3)--(P4)--cycle;

  \coordinate (Aminus) at ($(P1)!0.5!(P4)$);
  \coordinate (Aplus) at ($(P2)!0.5!(P3)$);
  \coordinate (Bminus) at ($(P1)!0.5!(P2)$);
  \coordinate (Bplus) at ($(P4)!0.5!(P3)$);

  \coordinate (O) at ($(Aminus)!0.5!(Aplus)$);
  \coordinate (X) at ($(O)!0.73!(Aplus)$);
  \coordinate (Y) at ($(O)!0.59!(Bplus)$);

  \draw[thick] (Aminus)--(Aplus);
  \draw[thick] (Bminus)--(Bplus);
  \draw[densely dashed] (X)--(Y);

  \foreach \P in {O,X,Y} {\fill (\P) circle (1.6pt);}

  \node[below right=2pt] at (O) {$o$};
  \node[below=4pt] at (X) {$x$};
  \node[left=4pt] at (Y) {$y$};
  \node[right=6pt] at (Aplus) {$a$};
  \node[above=3pt] at (Bplus) {$b$};
  \node at (-1.95,0.88) {$W$};
  \node at (-3.7,2.12) {$V$};
\end{tikzpicture}
\caption{}
\label{fig:convexity-V}
\end{figure}

Since $W$ is a normed plane containing $o$, every point of $W$ lies on a line through $o$ contained in $W$.
By the preceding paragraph, such a line is nonbranching in $T$.
Hence $W$ is contained in $V$.
In particular, we have
\[
xy\subset W\subset V.
\]
Together with the case $a=b$, this proves that $V$ is convex.

The argument above also shows that every geodesic segment in $V$ extends to a nonbranching line contained in $V$.
In particular, every line contained in $V$ is nonbranching in $T$, since it must coincide with such an extension of any of its subsegments.

\step{Step~2}
We next show that $V$ is closed.

Let $x_i\in V$ converge to $x\ne o$, and choose nonbranching unit-speed lines $a_i$ with $a_i(0)=o$ and $a_i(d(o,x_i))=x_i$.
By properness, a subsequence of $a_i$ converges to a line $a$ through $o$ and $x$.
We claim that $a$ is nonbranching.

We first show that the lines parallel to $a$ form a foliation of $T$.
Fix $p\in T$.
By Proposition~\ref{prop:one-dimensional}, there exists a line $b_i$ through $p$ parallel to $a_i$.
Parametrize $b_i$ by unit speed in the same direction as $a_i$, with $b_i(0)=p$.
Then
\[
d(a_i(t),b_i(t))=d(o,p)\qquad(t\in\R).
\]
Passing to a further subsequence, we obtain a line through $p$ parallel to $a$.
Since $p$ was arbitrary and parallel lines through a point are unique, we get the desired foliation.

We now prove that $a$ is nonbranching.
Suppose otherwise, and let $a'\ne a$ be a line sharing a nondegenerate segment with $a$.
Choose $p\in a'\setminus a$, and let $b$ be the line through $p$ parallel to $a$.
See Figure~\ref{fig:nonbranching-limit}.

\begin{figure}[ht]
\centering
\begin{tikzpicture}[scale=0.85, line cap=round, line join=round]
  \draw[thick] (-0.5,0) -- (8.2,0);
  \draw[thick] (-0.5,2.25) -- (8.2,2.25);

  \draw[very thick] (0.55,0) -- (2.7,0);

  \draw[thick,densely dashed] (2.7,0) -- (4.9,2.25) -- (5.65,3.02);

  \fill (4.9,2.25) circle (1.7pt);

  \node[above left=3pt] at (4.9,2.25) {$p$};
  \node[right=4pt] at (5.65,3.02) {$a'$};
  \node[right=5pt] at (8.2,2.25) {$b$};
  \node[right=5pt] at (8.2,0) {$a$};
\end{tikzpicture}
\caption{}
\label{fig:nonbranching-limit}
\end{figure}

The convex normed strip bounded by $a$ and $b$ contains a segment of $a'$ which initially follows $a$ and then leaves it.
This contradicts the strict convexity of the norm.
Hence $a$ is nonbranching, and $x\in V$.

\step{Step~3}
Finally, we show that $V$ is a BNPC G-space of cone type and apply Andreev's theorem.

By Steps~1 and~2, $V$ is a closed convex subset of $T$, and every nondegenerate geodesic segment in $V$ extends to a nonbranching line contained in $V$.
Thus $V$ is a BNPC G-space (see Remark~\ref{rem:g-spaces}).
Moreover, the radial homotheties of $T$ preserve $V$, so $V$ is of cone type with vertex $o$.
The conclusion now follows from \cite[Theorem~1]{Andreev2017}.
\end{proof}

We are now ready to prove Theorem~\ref{thm:splitting-detailed}.

\begin{proof}[Proof of Theorem~\ref{thm:splitting-detailed}]
By Proposition~\ref{prop:normed-V}, $V$ is a finite-dimensional strictly convex normed space.
If $V=\{o\}$, the theorem is immediate.
Henceforth, let $n=\dim V>0$.

The proof proceeds as follows.
We first construct an auxiliary affine submetry
\[
q:T\longrightarrow Y
\]
by iterating the one-dimensional splitting of Proposition~\ref{prop:one-dimensional}.
We then show that its fibers coincide with the intrinsically defined subsets $V_x$, thereby identifying $Y$ with $T/V$ and $q$ with the natural projection $\pi$.
Finally, we establish the bi-Lipschitz decomposition.

\step{Step~1}
We first construct an affine submetry $q\colon T\to Y$, where $Y$ is a globally GNPC space of cone type with vertex $o_Y$, such that
\[
q^{-1}(o_Y)=V,\qquad V_Y=\{o_Y\}.
\]
Here and below, $V_Y$ denotes the maximal nonbranching subset of a cone-type space $Y$ with respect to its vertex.

Choose a nonbranching line $a\subset V$ through $o$, and let $\pi_a:T\to Y_a$ be the affine submetry given by Proposition~\ref{prop:one-dimensional}.
We first establish the following property, which allows us to iterate this construction.

\begin{clm}
We have
\[
\pi_a^{-1}(V_{Y_a})=V.
\]
\end{clm}

\begin{proof}[Proof of the claim]
By Lemma~\ref{lem:nonbranching}, every nonbranching line through $o$ projects either to the vertex $a$ or to a nonbranching line through $a$.
Hence $V\subset\pi_a^{-1}(V_{Y_a})$.

Conversely, for every nonbranching line $\ell$ through $a$ in $Y_a$, we have $\pi_a^{-1}(\ell)\subset V$ by the same argument as in Step~1 of the proof of Proposition~\ref{prop:normed-V}.
Since $\pi_a^{-1}(\{a\})=a\subset V$, the reverse inclusion follows.
\end{proof}

Since $V$ is a normed space, the restriction of $\pi_a$ to $V$ is the quotient by the direction of $a$.
Therefore,
\[
V_{Y_a}\cong V/a,\qquad \dim V_{Y_a}=n-1,
\]
where $n=\dim V$.

By Proposition~\ref{prop:one-dimensional}, $Y_a$ satisfies the same assumptions as $T$.
Repeating this construction, we obtain a sequence of affine submetries
\[
T=T_0\xrightarrow{\pi_1}T_1
\xrightarrow{\pi_2}\cdots
\xrightarrow{\pi_n}T_n=Y,
\]
where the dimension of the maximal nonbranching subset decreases by one at each step.
Thus $Y$ is a globally GNPC space of cone type with $V_Y=\{o_Y\}$.

Moreover, the composition
\[
q:=\pi_n\circ\cdots\circ\pi_1:T\longrightarrow Y
\]
is an affine submetry, and repeated application of the claim gives $q^{-1}(o_Y)=V$, as desired.

\step{Step~2}
We next establish several geometric properties of the fibers of $q$.
In particular, we show that the nearest-point projections between any two fibers are surjective isometries.

For each $x\in T$, put $F_x=q^{-1}(q(x))$.
Since $q$ is an affine submetry, its fibers are closed and convex, and
\begin{equation}\label{eq:fiber-distance}
d(u,F_z)=d_H(F_x,F_z)=d_Y(q(x),q(z))
\end{equation}
for all $x,z\in T$ and $u\in F_x$.
Moreover, by repeated application of Lemma~\ref{lem:nonbranching}, every line contained in a fiber of $q$ is nonbranching in $T$.

We show that the nearest-point projection between any two fibers is a surjective isometry.
Let $F_x,F_z$ be distinct fibers, put $\delta=d_Y(q(x),q(z))$, and let
\[
P:F_x\longrightarrow F_z
\]
be the nearest-point projection.
By \eqref{eq:fiber-distance}, the reverse nearest-point projection is the inverse of $P$.
Thus $P$ is bijective.

We first observe that $P$ is affine.
Let $c:[0,1]\to F_x$ be a constant-speed segment, and let $\bar c$ be the constant-speed segment joining $P(c(0))$ and $P(c(1))$.
By Busemann convexity,
\[
\delta\le d(c(t),\bar c(t))
\le(1-t)\delta+t\delta=\delta.
\]
By uniqueness of nearest points, $P(c(t))=\bar c(t)$, proving that $P$ is affine (see Figure~\ref{fig:fiber-projection}).

\begin{figure}[ht]
\centering
\begin{tikzpicture}[scale=0.82, line cap=round, line join=round]
  \draw[semithick] (-0.4,2.0) -- (6.7,2.0);
  \draw[semithick] (-0.4,0) -- (6.7,0);
  \draw[very thick] (1.0,2.0) -- (5.0,2.0);
  \draw[very thick] (1.0,0) -- (5.0,0);

  \draw[densely dashed,->] (1.0,1.91) -- (1.0,0.09);
  \draw[densely dashed] (3.0,1.91) -- (3.0,0.09);
  \draw[densely dashed,->] (5.0,1.91) -- (5.0,0.09);

  \foreach \u in {1.0,3.0,5.0} {
    \fill (\u,2.0) circle (1.8pt);
    \fill (\u,0) circle (1.8pt);
  }

  \node[above=5pt] at (3.0,2.0) {$c$};
  \node[below=5pt] at (3.0,0) {$\bar c$};
  \node[left=7pt] at (1.0,1.0) {$P$};
  \node[right=6pt] at (3.0,1.0) {$\delta$};
  \node[right=5pt] at (6.7,2.0) {$F_x$};
  \node[right=5pt] at (6.7,0) {$F_z$};
\end{tikzpicture}
\caption{}
\label{fig:fiber-projection}
\end{figure}

We now show that $P$ is an isometry.
Since $P$ is affine and injective, it maps every line in $F_x$ onto a line in $F_z$.
These lines are parallel, since corresponding points are at the constant distance $\delta$ by \eqref{eq:fiber-distance}.
By the normed strip lemma (Lemma~\ref{lem:normed-strip}), $P$ restricts to an isometry on each such line.

On the other hand, every segment contained in $F_x$ extends to a line in $F_x$, since $T$ is geodesically complete and $q$ is affine.
Thus $P$ is an isometry.
In particular, since $F_o=V$, every fiber is isometric to $V$.

\step{Step~3}
We now identify the fibers of $q$ with the subsets $V_x$ and prove assertions (1) and (2) of Theorem~\ref{thm:splitting-detailed}.
We first establish the following claim.

\begin{clm}\label{clm:fiber-Vx}
For every $x\in T$, we have
\[
F_x=V_x.
\]
\end{clm}

\begin{proof}[Proof of the claim]
Fix $x\in T$.
We first show that $V_x\subset F_x$.
Let $a$ be a nonbranching line through $o$, and let $L$ be the line through $x$ parallel to $a$.
Since $q$ maps $a$ to $o_Y$ and is $1$-Lipschitz, the image $q(L)$ is bounded.
On the other hand, $q$ is affine, so its restriction to $L$ is either constant or a constant-speed geodesic line.
Thus $q(L)$ is a point, and hence $L\subset F_x$.
This proves the inclusion.

We next show that $F_x\subset V_x$.
Let $z\in F_x$, and assume $z\ne x$.
By Step~2, the nearest-point projection $P:V\to F_x$ is a surjective isometry sending lines to parallel lines.
Lift $x$ and $z$ to the points $P^{-1}(x)$ and $P^{-1}(z)$ in $V$ and then choose the line $b\subset V$ through these two points.
Let $a\subset V$ be the line through $o$ parallel to $b$; see Figure~\ref{fig:fiber-Vx}.

\begin{figure}[ht]
\centering
\vspace{5pt}
\begin{tikzpicture}[scale=0.95,line cap=round,line join=round]
  \draw[semithick]
    (0,0) -- (6.25,0) -- (7.5,-2.35) -- (1.25,-2.35) -- cycle;
  \draw[semithick]
    (0,-3.4) -- (6.25,-3.4) -- (7.5,-5.75) -- (1.25,-5.75) -- cycle;

  \draw[thick] (0.95,-0.55) -- (6.54255,-0.55);
  \draw[very thick] (1.65,-1.65) -- (7.12766,-1.65);
  \draw[very thick] (1.65,-5.05) -- (7.12766,-5.05);

  \foreach \u in {2.65,4.75} {
    \draw[densely dashed,->] (\u,-1.65) -- (\u,-5.05);
  }
  \foreach \u in {2.65,4.75} {
    \fill (\u,-1.65) circle (1.8pt);
    \fill (\u,-5.05) circle (1.8pt);
  }
  \fill (1.95,-0.55) circle (1.8pt);

  \node[above right=1pt] at (1.95,-0.55) {$o$};
  \node[above left=1pt] at (2.65,-1.65) {$P^{-1}(x)$};
  \node[above right=1pt] at (4.75,-1.65) {$P^{-1}(z)$};
  \node[below left=1pt] at (2.65,-5.05) {$x$};
  \node[below right=1pt] at (4.75,-5.05) {$z$};
  \node[right=7pt] at (6.54255,-0.55) {$a$};
  \node[right=7pt] at (7.12766,-1.65) {$b$};
  \node[right=7pt] at (7.12766,-5.05) {$P(b)$};
  \node[left=6pt] at (2.65,-2.875) {$P$};
  \node at (8.1,-0.4) {$V$};
  \node at (8.1,-3.8) {$F_x$};
\end{tikzpicture}
\caption{}
\label{fig:fiber-Vx}
\end{figure}

Since $P(b)$ is parallel to $b$, it is also parallel to $a$.
Moreover, $P(b)$ contains $x$ and $z$.
Hence $z\in V_x$, proving the reverse inclusion and the claim.
\end{proof}

We now deduce assertions (1) and (2).
By the above claim, the sets $V_x$ are precisely the fibers of $q$.
Thus assertion (1) follows from Step~2.

Moreover, the correspondence $y\mapsto q^{-1}(y)$ defines an isometry from $Y$ onto $T/V$, endowed with the Hausdorff distance, by \eqref{eq:fiber-distance}.
Under this identification, $q$ coincides with the natural projection
\[
\pi:T\longrightarrow T/V.
\]
Therefore, assertion (2) follows from Step~1.

\step{Step~4}
We prove assertion (3) by iterating the bi-Lipschitz decomposition in Proposition~\ref{prop:one-dimensional}.

The sequence of quotients constructed in Step~1 yields a bi-Lipschitz homeomorphism
\[
\Psi=(q,\theta):T\longrightarrow Y\times\R^n,
\]
where $n=\dim V$.
Since $q^{-1}(o_Y)=V$, the restriction $A:=\theta|_V:V\to\R^n$ is a bi-Lipschitz homeomorphism.
Identifying $Y$ with $T/V$ as in Step~3, we define
\[
\Phi:T\longrightarrow V\times(T/V),\qquad
\Phi(x)=\bigl(A^{-1}(\theta(x)),\pi(x)\bigr).
\]
Then $\Phi$ is a bi-Lipschitz homeomorphism whose second component is $\pi$ and whose restriction to $V$ is the identity under the identification $V=V\times\{V\}$.
This proves assertion (3) and completes the proof.
\end{proof}

\subsection{Comparison with the CAT case}\label{subsec:comparison-cat}

We conclude by comparing our splitting theorem with the spherical join decomposition for CAT($1$) spaces discussed by Lytchak--Nagano \cite[Section~6.1]{LN-G}.
Throughout this subsection, we denote by
\[\Sigma,\qquad C\Sigma\]
a compact, geodesically complete CAT($1$) space of diameter $\pi$ and its Euclidean cone, respectively.
Product spaces are equipped with the Euclidean product metric.

The comparison begins with analogous half-plane constructions in the two settings, which require no nonbranching assumption.
We then explain how nonbranching leads to one-dimensional splittings in both settings, comparing the CAT($1$) case with Proposition~\ref{prop:one-dimensional}.
Finally, we compare the corresponding maximal decomposition in the CAT($1$) setting with that of Theorem~\ref{thm:splitting-detailed}.

\subsubsection*{Half-planes}

We first describe the half-plane construction in the CAT($1$) setting.
Let $\xi,\eta\in\Sigma$ satisfy $0<d(\xi,\eta)<\pi$.
By geodesic completeness, the segment $\xi\eta$ extends to a geodesic segment of length $\pi$.
The Euclidean cone over this extended segment is a convex Euclidean half-plane in $C\Sigma$.

The following lemma gives an analogous construction for globally GNPC spaces of cone type.
Its proof uses the radial rescaling construction from Lemma~\ref{lem:radial-limit} and Proposition~\ref{prop:one-dimensional}.

\begin{lem}\label{lem:halfplane}
Let $T$ be a globally GNPC space of cone type with vertex $o$, and let $a,b$ be distinct, nonopposite unit-speed geodesic rays starting at $o$.
Then there exists a closed convex subset $H\subset T$ containing $a$ and $b$ and isometric to a half-plane in a strictly convex normed plane, whose boundary line extends $a$.
\end{lem}

\begin{proof}
Put $p=b(1)$, and choose a unit-speed geodesic line $c$ with $c(0)=p$ whose positive ray is asymptotic to $a$.
For $0<\lambda<1$, using the radial homothety, define
\[
c_\lambda(t)=h_\lambda(c(t/\lambda)),\qquad t\in\R.
\]
See Figure~\ref{fig:halfplane}.

\begin{figure}[ht]
\centering
\begin{tikzpicture}[scale=1.2,line cap=round,line join=round,>=stealth]
  \coordinate (O) at (0,0);
  \coordinate (P) at (1.5,1.8);
  \coordinate (B) at (2.125,2.55);

  \draw[thick] (-3.25,1.8) -- (3.25,1.8);
  \draw[thick] (-3.25,0.9) -- (3.25,0.9);

  \draw[thick,->] (O) -- (3.25,0);
  \draw[thick,->] (O) -- (B);

  \fill (O) circle (1.6pt);
  \fill (P) circle (1.6pt);
  \node[below=4pt] at (O) {$o$};
  \node[above left=3pt] at (P) {$p$};
  \node[above right=3pt] at (B) {$b$};
  \node[right=5pt] at (3.25,1.8) {$c$};
  \node[right=5pt] at (3.25,0.9) {$c_\lambda$};
  \node[right=5pt] at (3.25,0) {$a$};
\end{tikzpicture}
\caption{}
\label{fig:halfplane}
\end{figure}

As in Step~1 of the proof of Proposition~\ref{prop:one-dimensional}, passing to a subsequence as $\lambda\to0$, we obtain a line $c_0$ through $o$ extending $a$ and parallel to $c$.
Note that the nonbranching assumption in that proof is first used afterward to identify $c_0$ with the prescribed line, and is not needed here.

Since $a$ and $b$ are distinct and nonopposite, $c\ne c_0$.
By Lemma~\ref{lem:normed-strip}, these lines bound a convex normed strip $S$.
Since $S$ is convex and contains $o$, the rescaled strips $h_R(S)$, $R\ge1$, are nested.
Their normed-strip structures are compatible under the homotheties.
Consequently,
\[
H:=\bigcup_{R\ge1}h_R(S)
\]
is a convex subset isometric to a half-plane in a strictly convex normed plane.
It contains both rays, since $a\subset c_0$ and $p=b(1)\in S$.
Moreover, $H$ is closed in $T$, since it is complete.
\end{proof}

In both the CAT($1$) and BNPC settings, the half-plane construction requires no nonbranching assumption.
However, when geodesics branch, a prescribed ray need not determine a unique boundary line of the half-plane.

\subsubsection*{One-dimensional splitting}

We now explain how nonbranching allows the half-planes constructed above to fit together.

Recall that a point $\xi\in\Sigma$ is called \emph{spherical} if it has a unique antipode (see \cite[Definition~6.1]{LN-G}).
Equivalently, the corresponding ray in $C\Sigma$ is contained in a nonbranching line through the vertex.

If $\xi$ is spherical, all the Euclidean half-planes constructed above from $\xi$ and other directions share the same boundary line, determined by $\xi$ and its unique antipode.
The lune lemma of Ballmann--Brin \cite[Lemma~2.5]{BallmannBrin1999} describes how these half-planes fit together isometrically, yielding a spherical suspension decomposition
\[
\Sigma=S^0*\Sigma',
\qquad
C\Sigma=\R\times C\Sigma'.
\]

Similarly, let $T$ be a globally GNPC space of cone type with vertex $o$, and let $a$ be a nonbranching line through $o$.
Since $a$ is nonbranching, in the construction of Lemma~\ref{lem:halfplane}, the limiting line $c_0$ necessarily coincides with $a$.
Thus the resulting normed half-planes share the common boundary line $a$ and cover $T$.
This yields the foliation by lines parallel to $a$, and hence the affine submetry and bi-Lipschitz decomposition of Proposition~\ref{prop:one-dimensional}.

\subsubsection*{Maximal splitting}

Finally, we compare the maximal decompositions obtained by iterating the preceding one-dimensional splittings.
See also \cite[Corollary~4.4]{Lytchak2005Rigidity} for a more general result in the CAT($1$) setting.

Let $\Sigma^0$ denote the set of all spherical points of $\Sigma$.
Iterating the spherical suspension decomposition above yields
\[
\Sigma=S^{k-1}*\Sigma',
\]
where $\Sigma'$ has no spherical points.
Indeed, this process terminates after finitely many steps, since otherwise $\Sigma$ would contain infinitely many points at pairwise distance $\pi/2$, contradicting compactness.
The spherical points of $\Sigma$ are precisely those of the round sphere $S^{k-1}$.
Thus $\Sigma^0$, if nonempty, is a $\pi$-convex round sphere.

Passing to the Euclidean cone, we obtain
\[
C\Sigma=\R^k\times C\Sigma'.
\]
Under this identification,
\[
V_o=C\Sigma^0=\R^k,
\qquad
(C\Sigma)/V_o=C\Sigma'.
\]
Thus the decomposition of Theorem~\ref{thm:splitting-detailed} agrees with this isometric splitting for Euclidean cones.
In the general BNPC setting, $V_o$ is a strictly convex normed space, and the splitting is bi-Lipschitz rather than isometric.

\section{Strainers}\label{sec:strainers}

In this section, we develop the theory of strainers for GNPC spaces needed in the proofs of our main results.

Strainers were first introduced by Burago--Gromov--Perelman in the study of Alexandrov spaces with curvature bounded below \cite{BGP}, and were later developed by Lytchak--Nagano for GCBA spaces \cite{LN-G,LN-T}.
In the latter setting, strainers are used to control the almost nonbranching and almost orthogonality of geodesics.
The authors extended the strainer theory to GNPC spaces \cite{FG} by introducing two notions of angles to control these properties separately.
A related theory for Busemann concave spaces was subsequently developed by Han--Yin \cite{HY-I,HY-II}.

In \cite{FG}, strainers for GNPC spaces were formulated in terms of local conditions in the ambient space, tailored to their topological applications.
Here we revisit these conditions from an infinitesimal viewpoint, using tangent cones constructed in Section~\ref{sec:tangent-cones}.
This allows us to clarify the geometric meaning of strainers through the splitting theorem of Section~\ref{sec:splitting}.

The organization of this section is as follows. In Section~\ref{subsec:angles}, we recall two notions of angles, establish their basic properties, and relate them to tangent cones. In Section~\ref{subsec:cone-strainers}, we introduce strainers on globally GNPC spaces of cone type and characterize them using the splitting theorem. In Section~\ref{subsec:gnpc-strainers}, we extend the definition to general GNPC spaces and establish the basic properties of strainers. Finally, in Section~\ref{subsec:original-formulation}, we compare our definition with that in \cite{FG} and use the results established there to derive further consequences.

\subsection{Angles}\label{subsec:angles}

We recall two notions of angles introduced in \cite{FG}. In CAT spaces, both coincide with the usual angle between geodesics, whereas they may differ in general BNPC spaces. The first angle measures the infinitesimal separation of geodesics and controls branching, while the second describes the first variation of a distance function and controls orthogonality; see also \cite[Section~3]{FG-Finsler} for the latter.
These notions of angles have also been adapted to the setting of Busemann concave spaces by Han--Yin \cite{HY-I,HY-II}.

In \cite{FG}, these angles were defined for triples of points using Euclidean comparison angles to emphasize their geometric meaning and facilitate comparison with the CAT case.
Here we reformulate them in terms of geodesics to clarify their relation to tangent cones.
We define them directly in terms of distance quotients in \eqref{eq:busemann-monotonicity} and \eqref{eq:distance-quotient}.

Throughout this subsection, geodesics emanating from a point are parametrized by $t\ge 0$, with that point corresponding to $t=0$. All parameters are understood to lie in their respective domains.

Let $X$ be a GNPC space and $B$ a tiny ball in $X$.
Let $\gamma,\eta$ be unit-speed geodesics emanating from a point $x\in B$ and contained in $B$.

\begin{dfn}\label{def:tangent-angle}
We define the \emph{tangent angle} $\angle(\gamma,\eta)\in[0,\pi]$ by
\[
2\sin\frac{\angle(\gamma,\eta)}{2}
:=\lim_{t\to0}\frac{d(\gamma(t),\eta(t))}{t}.
\]
By monotonicity \eqref{eq:busemann-monotonicity}, the limit exists and equals the infimum of the quotient.
See Figure~\ref{fig:tangent-angle-definition}.

\begin{figure}[ht]
\centering
\begin{tikzpicture}[line cap=round,line join=round,>=stealth]
  \coordinate (X) at (0,0);
  \coordinate (G) at (4.5,0);
  \coordinate (E) at (50:4.5);
  \coordinate (Gt) at (2.1,0);
  \coordinate (Et) at (50:2.1);
  \draw[thin] (X)--(G) (X)--(E);
  \draw[semithick] (Gt)--(X)--(Et)--cycle;
  \draw[->,thin] (1.7,-0.25)--(0.72,-0.25);
  \draw[->,thin] ($(Et)+(140:0.28)-(50:0.28)$)--($(X)+(140:0.28)+(50:0.72)$);
  \draw[thin] (0.48,0) arc[start angle=0,end angle=50,radius=0.48];
  \fill (X) circle (1.6pt);
  \fill (Gt) circle (1.6pt);
  \fill (Et) circle (1.6pt);
  \node[below left=2pt] at (X) {$x$};
  \node[below=4pt] at (Gt) {$\gamma(t)$};
  \node[above left=4pt] at (Et) {$\eta(t)$};
  \node[above right=2pt] at (E) {$\eta$};
  \node[right=3pt] at (G) {$\gamma$};
\end{tikzpicture}
\caption{}
\label{fig:tangent-angle-definition}
\end{figure}
\end{dfn}

The terminology reflects the fact that this angle is determined by the distance between the corresponding unit points in the tangent cone $T_xX$ (see Lemmas~\ref{lem:cone-angles} and \ref{lem:tangent-angles}).

\begin{rem}\label{rem:tangent-angle}
By the Euclidean cosine law, the tangent angle can also be expressed as
\[
\angle(\gamma,\eta)
=\lim_{t\to0}\widetilde\angle_x(\gamma(t),\eta(t)),
\]
where $\widetilde\angle_x$ denotes the Euclidean comparison angle at $x$.
In \cite[Definition~4.3]{FG}, the angle $\angle_x(y,z)$ was defined as the limit of the Euclidean comparison angles obtained by contracting $y$ and $z$ toward $x$ by the same factor.
Thus the tangent angle defined above corresponds to the case $d(x,y)=d(x,z)$.
This special case suffices for our purposes; see Remark~\ref{rem:angle-scales} for the general case.
\end{rem}

\begin{dfn}\label{def:first-variation-angle}
Fix any $R>0$.
We define the \emph{first-variation angle} associated with $\gamma$ in the direction $\eta$, denoted by $\angle_\gamma\eta\in[0,\pi]$, by
\[
-\cos\angle_\gamma\eta
:=\lim_{t\to0}\frac{d(\gamma(R),\eta(t))-R}{t}.
\]
By monotonicity \eqref{eq:distance-quotient}, the limit exists and equals the infimum of the quotient.
We show in Lemma~\ref{lem:first-variation-angle} that the limit is independent of the choice of $R$.
See Figure~\ref{fig:first-variation-angle-definition}.

\begin{figure}[ht]
\centering
\begin{tikzpicture}[line cap=round,line join=round,>=stealth]
  \coordinate (X) at (0,0);
  \coordinate (G) at (4.5,0);
  \coordinate (E) at (50:4.5);
  \coordinate (Et) at (50:2.1);
  \coordinate (GR) at (3.65,0);
  \draw[thin] (X)--(G) (X)--(E);
  \draw[semithick] (GR)--(X)--(Et)--cycle;
  \draw[->,thin] ($(Et)+(140:0.28)-(50:0.28)$)--($(X)+(140:0.28)+(50:0.72)$);
  \draw[thin] (0.48,0) arc[start angle=0,end angle=50,radius=0.48];
  \fill (X) circle (1.6pt);
  \fill (GR) circle (1.6pt);
  \fill (Et) circle (1.6pt);
  \node[below left=2pt] at (X) {$x$};
  \node[below=4pt] at (GR) {$\gamma(R)$};
  \node[above left=4pt] at (Et) {$\eta(t)$};
  \node[above right=2pt] at (E) {$\eta$};
  \node[right=3pt] at (G) {$\gamma$};
\end{tikzpicture}
\caption{}
\label{fig:first-variation-angle-definition}
\end{figure}
\end{dfn}

Unlike the tangent angle, which is symmetric in $\gamma$ and $\eta$, the first-variation angle is generally asymmetric.
It is natural to regard the latter as a function of $\eta$ for each fixed $\gamma$, which motivates the notation $\angle_\gamma\eta$.

\begin{rem}\label{rem:first-variation-angle}
By the Euclidean cosine law, the first-variation angle can also be expressed as
\[
\angle_\gamma\eta
=\lim_{t\to0}\widetilde\angle_x(\gamma(R),\eta(t)).
\]
This is precisely the angle introduced in \cite[Definition~4.7]{FG}, where one point is kept fixed while the other approaches $x$ along a geodesic; see also \cite[Definition~3.1]{FG-Finsler}.
\end{rem}

\begin{lem}\label{lem:first-variation-angle}
The first-variation angle in Definition~\ref{def:first-variation-angle} is independent of $R$.
\end{lem}

\begin{proof}
For each $R>0$, put
\[
A_R:=\lim_{t\to0}\frac{d(\gamma(R),\eta(t))-R}{t}.
\]
We show that $A_R=A_r$ whenever $0<r<R$.

First, the triangle inequality gives
\[
d(\gamma(R),\eta(t))
\le R-r+d(\gamma(r),\eta(t)).
\]
Subtracting $R$, dividing by $t$, and letting $t\to0$, we obtain $A_R\le A_r$ (cf.~\cite[Lemma~3.12]{FG-Finsler}).

\begin{figure}[ht]
\centering
\begin{tikzpicture}[scale=0.85, line cap=round, every node/.style={font=\small}]
  \coordinate (x) at (0,0);
  \coordinate (gr) at (2.8,0);
  \coordinate (gR) at (7,0);
  \coordinate (et) at (0.4,1.5);
  \coordinate (eT) at (1,3.75);

  \draw (x)--(8.4,0) node[right] {$\gamma$};
  \draw (x)--(1.28,4.8) node[above] {$\eta$};

  \draw[densely dashed] (et)--(gR);
  \draw[thick] (et)--(gr);
  \draw[thick] (eT)--(gR);

  \foreach \p in {x,gr,gR,et,eT}
    \fill (\p) circle (1.7pt);

  \node[below left] at (x) {$x$};
  \node[below] at (gr) {$\gamma(r)$};
  \node[below] at (gR) {$\gamma(R)$};
  \node[left] at (et) {$\eta(t)$};
  \node[left] at (eT) {$\eta\left(\frac{R}{r}t\right)$};
\end{tikzpicture}
\caption{}
\label{fig:first-variation-angle}
\end{figure}

For the reverse inequality, apply Busemann convexity to the geodesics from $x$ to $\gamma(R)$ and $\eta(Rt/r)$ at the common parameter $r/R$; see Figure~\ref{fig:first-variation-angle}.
We obtain
\[
d(\gamma(r),\eta(t))
\le\frac{r}{R}
d\left(\gamma(R),\eta\left(\frac{R}{r}t\right)\right).
\]
Subtracting $r$, dividing by $t$, and letting $t\to0$, we obtain $A_r\le A_R$.
Thus $A_R=A_r$, proving the assertion.
\end{proof}

We next establish some basic properties of the two angles.
We begin with their upper semicontinuity, which follows from the monotonicity of the distance quotients in \eqref{eq:busemann-monotonicity} and \eqref{eq:distance-quotient}.
Compare with \cite[Lemma~4.8 and Remark~4.9]{FG} and \cite[Lemma~3.8]{FG-Finsler}.

\begin{lem}\label{lem:angle-semicontinuity}
Let $B$ be a tiny ball of a GNPC space $X$.
Suppose that $x_i\to x\in B$, and let $\gamma_i,\eta_i$ be unit-speed geodesics emanating from $x_i$, defined on a common interval $[0,a]$ and contained in $B$.
If $\gamma_i\to\gamma$ and $\eta_i\to\eta$ uniformly, then
\[
\limsup_{i\to\infty}\angle(\gamma_i,\eta_i)\le\angle(\gamma,\eta),
\qquad
\limsup_{i\to\infty}\angle_{\gamma_i}\eta_i\le\angle_\gamma\eta.
\]
\end{lem}

\begin{proof}
By Definition~\ref{def:tangent-angle} and monotonicity \eqref{eq:busemann-monotonicity}, for every $0<t<a$,
\[
2\sin\frac{\angle(\gamma_i,\eta_i)}2
\le\frac{d(\gamma_i(t),\eta_i(t))}{t}.
\]
Passing to the upper limit as $i\to\infty$ and then letting $t\to0$, we obtain the first assertion.

For the second assertion, fix $R\in(0,a)$.
By Definition~\ref{def:first-variation-angle} and monotonicity \eqref{eq:distance-quotient}, for every $0<t<a$,
\[
-\cos\angle_{\gamma_i}\eta_i
\le\frac{d(\gamma_i(R),\eta_i(t))-R}{t}.
\]
Passing to the upper limit as $i\to\infty$ and then letting $t\to0$, we obtain the second assertion.
\end{proof}

Recall that two unit-speed geodesics emanating from the same point are \emph{opposite} if they together form a local geodesic through that point.
By Busemann convexity, this is equivalent to their tangent angle being $\pi$ (cf.~Remark~\ref{rem:geodesic-lifting}).

We observe the following inequality for first-variation angles, which is a geodesic reformulation of \cite[Lemma~4.12]{FG}; see also \cite[Lemma~3.9]{FG-Finsler}.
This can be viewed as a special case of the triangle inequality for angles in the CAT setting.

\begin{lem}\label{lem:angle-opposite}
Let $\gamma,\eta,\bar\eta$ be unit-speed geodesics in a tiny ball $B$ of a GNPC space, emanating from the same point $x\in B$.
Suppose that $\eta$ and $\bar\eta$ are opposite.
Then
\[
\angle_\gamma\eta+\angle_\gamma\bar\eta\ge\pi.
\]
\end{lem}

\begin{proof}
Fix $R>0$ in the domain of $\gamma$.
By Busemann convexity,
\[
2R\le d(\gamma(R),\eta(t))+d(\gamma(R),\bar\eta(t)).
\]
Subtracting $2R$, dividing by $t$, and letting $t\to0$, we obtain
\[
\cos\angle_\gamma\eta+\cos\angle_\gamma\bar\eta\le0,
\]
which implies the assertion.
\end{proof}

We also record the following Lipschitz estimate, which controls the variation of the first-variation angle in terms of the tangent angle between directions.
The estimate itself was not stated explicitly in \cite{FG}, but the underlying argument was used implicitly in \cite[proofs of Lemma~4.11 and Propositions~5.5 and~5.7]{FG}.
This can also be viewed as a version of the triangle inequality for angles.

\begin{lem}\label{lem:angle-lipschitz}
Let $\gamma,\eta,\eta'$ be unit-speed geodesics in a tiny ball $B$ of a GNPC space, emanating from the same point $x\in B$.
Then
\[
\left|\cos\angle_\gamma\eta-\cos\angle_\gamma\eta'\right|
\le 2\sin\frac{\angle(\eta,\eta')}{2}.
\]
See Figure~\ref{fig:angle-lipschitz}.

\begin{figure}[ht]
\centering
\begin{tikzpicture}[line cap=round,line join=round,>=stealth]
  \coordinate (X) at (0,0);
  \coordinate (G) at (260:4.0);
  \coordinate (E) at (0:3.5);
  \coordinate (Ep) at (22:3.5);
  \draw[semithick] (G)--(X)--(E) (X)--(Ep);
  \draw[semithick,->] (X)--(0:1.6);
  \draw[semithick,->] (X)--(22:1.6);
  \draw[thin] (-100:0.75) arc[start angle=-100,end angle=0,radius=0.75];
  \draw[thin] (-100:0.97) arc[start angle=-100,end angle=22,radius=0.97];
  \fill (X) circle (1.6pt);
  \node[above left=3pt] at (X) {$x$};
  \node[below left=2pt] at (G) {$\gamma$};
  \node[right=3pt] at (E) {$\eta$};
  \node[above right=2pt] at (Ep) {$\eta'$};
\end{tikzpicture}
\caption{}
\label{fig:angle-lipschitz}
\end{figure}
\end{lem}

\begin{proof}
Fix $R>0$ in the domain of $\gamma$.
By the triangle inequality,
\[
\left|d(\gamma(R),\eta(t))-d(\gamma(R),\eta'(t))\right|
\le d(\eta(t),\eta'(t)).
\]
Subtracting $R$ from each of the two distances on the left, dividing by $t$, and letting $t\to0$, we obtain the assertion by Definitions~\ref{def:tangent-angle} and \ref{def:first-variation-angle}.
\end{proof}

We now express the two angles on a globally GNPC space of cone type in terms of its metric and Busemann functions (see Section~\ref{subsec:cone-type-preliminaries}).
In this setting, the infinitesimal angle data can be described in terms of global geometric quantities.

\begin{lem}\label{lem:cone-angles}
Let $T$ be a globally GNPC space of cone type with vertex $o$, and let $\gamma,\eta$ be unit-speed rays emanating from $o$.
Then
\[
2\sin\frac{\angle(\gamma,\eta)}2=d(\gamma(1),\eta(1)),
\qquad
-\cos\angle_\gamma\eta=b_\gamma(\eta(1)),
\]
where $b_\gamma$ is the Busemann function associated with $\gamma$.
\end{lem}

\begin{proof}
By the cone-type property,
\[
d(\gamma(t),\eta(t))=t\,d(\gamma(1),\eta(1)).
\]
The first identity follows immediately from Definition~\ref{def:tangent-angle}.

For the second identity, the same property gives
\[
d(\gamma(1),\eta(t))
=t\,d(\gamma(1/t),\eta(1)).
\]
Subtracting $1$ from both sides, dividing by $t$, and letting $t\to0$, we obtain, by Definition~\ref{def:first-variation-angle},
\[
-\cos\angle_\gamma\eta=\lim_{t\to0}\left(d(\gamma(1/t),\eta(1))-\frac1t\right)=b_\gamma(\eta(1)).
\]
This completes the proof.
\end{proof}

Finally, we return to general GNPC spaces and use the preceding lemma to show that both angles agree with the corresponding angles in their tangent cones.

\begin{lem}\label{lem:tangent-angles}
Let $X$ be a GNPC space, and let $\gamma,\eta$ be unit-speed geodesics emanating from $x\in X$.
Denote by $\hat\gamma,\hat\eta$ the corresponding rays in $T_xX$.
Then
\[
\angle(\gamma,\eta)=\angle(\hat\gamma,\hat\eta),
\qquad
\angle_\gamma\eta=\angle_{\hat\gamma}\hat\eta.
\]
\end{lem}

\begin{proof}
By the definition of the tangent metric (Definition~\ref{def:geodesic-tangent}),
\[
d(\hat\gamma(1),\hat\eta(1))
=\lim_{t\to0}\frac{d(\gamma(t),\eta(t))}{t}.
\]
The first identity follows from Definition~\ref{def:tangent-angle} and Lemma~\ref{lem:cone-angles}.

For the second identity, recall that the limit defining a Busemann function equals the corresponding infimum.
Thus Lemma~\ref{lem:cone-angles} and Definition~\ref{def:geodesic-tangent} give
\[
\begin{aligned}
-\cos\angle_{\hat\gamma}\hat\eta
&=b_{\hat\gamma}(\hat\eta(1))\\
&=\inf_{s>0}\left(d(\hat\gamma(s),\hat\eta(1))-s\right)\\
&=\inf_{s>0}\inf_{t>0}
\frac{d(\gamma(st),\eta(t))-st}{t}.
\end{aligned}
\]
Setting $R=st$ and using Definition~\ref{def:first-variation-angle} and Lemma~\ref{lem:first-variation-angle}, we obtain the second identity.
\end{proof}

We now use the first-variation angle to relate distance functions on $X$ to Busemann functions on its tangent cones (cf.~\cite[Section~9]{Lytchak2004}).

\begin{lem}\label{lem:distance-blowup}
Let $X$ be a GNPC space, $B$ a tiny ball in $X$, and $x,p\in B$ distinct points.
Let $\gamma$ be the unit-speed geodesic from $x$ to $p$, and let $\hat\gamma$ be the corresponding ray in $T_xX$.
Consider the pointed Gromov--Hausdorff convergence $(r^{-1}X,x)\to(T_xX,o)$ as $r\to0$.
Then the normalized distance functions
\[
\frac{d_p-d_p(x)}{r}
\]
on $r^{-1}X$ converge to the Busemann function $b_{\hat\gamma}$ on $T_xX$.
\end{lem}

\begin{proof}
Let $\eta$ be any unit-speed geodesic emanating from $x$, and let $\hat\eta$ be the corresponding ray in $T_xX$.
By the definition of the first-variation angle, Lemmas~\ref{lem:cone-angles} and \ref{lem:tangent-angles}, and the positive homogeneity of Busemann functions on cone-type spaces, for every $t\ge0$,
\[
\lim_{r\to0}\frac{d(p,\eta(rt))-d(p,x)}{r}
=-t\cos\angle_\gamma\eta
=b_{\hat\gamma}(\hat\eta(t)).
\]
Since every point of $T_xX$ lies on a radial ray and the normalized distance functions are $1$-Lipschitz on $r^{-1}X$, this gives the desired convergence (cf.~\cite[v2, proof of Lemma~A.8]{FT}).
\end{proof}

We conclude this subsection with an observation on the relationship between the two notions of angles.

\begin{rem}\label{rem:angle-scales}
The tangent angle defined above corresponds to comparing two geodesics at equal scales.
More generally, for unit-speed geodesics $\gamma,\eta$ emanating from $x\in X$ and $\lambda>0$, we define
\[
\theta_\lambda(\gamma,\eta)
:=\lim_{t\to0}
\widetilde\angle_x(\gamma(\lambda t),\eta(t)),
\]
where $\widetilde\angle_x$ denotes the Euclidean comparison angle at $x$.
By the definition of the tangent metric (Definition~\ref{def:geodesic-tangent}), this limit exists, and the family $\theta_\lambda$ describes the full metric of the tangent cone.
In particular,
\[
\theta_1(\gamma,\eta)=\angle(\gamma,\eta),\qquad\lim_{\lambda\to\infty}\theta_\lambda(\gamma,\eta)=\angle_\gamma\eta,\qquad\lim_{\lambda\to0}\theta_\lambda(\gamma,\eta)=\angle_\eta\gamma.
\]
The last two identities follow from Lemmas~\ref{lem:cone-angles} and \ref{lem:tangent-angles}.
Thus the tangent angle and the first-variation angle arise from the same family of infinitesimal comparison angles, corresponding to different ratios of radial scales.
\end{rem}

\subsection{Strainers on cone-type spaces}\label{subsec:cone-strainers}

In this subsection, we define strainers on globally GNPC spaces of cone type using the two angles introduced in Section~\ref{subsec:angles}.
We then use the splitting theorem in Section~\ref{sec:splitting} to characterize the existence of strainers with arbitrarily small error in terms of the dimension of the maximal nonbranching subspace.
The definition of strainers on general GNPC spaces is deferred to the next subsection.

Let $T$ be a globally GNPC space of cone type with vertex $o$.
In this setting, two rays emanating from $o$ are opposite if and only if they together form a geodesic line.

We first define one-dimensional strainers of $T$ by requiring almost nonbranching conditions.

\begin{dfn}\label{def:one-strainer}
Let $\delta>0$.
A unit-speed ray $\gamma$ emanating from $o$ is called a \emph{$(1,\delta)$-strainer} of $T$ if
\[
\angle(\eta,\eta')<\delta
\]
for any two rays $\eta,\eta'$ opposite to $\gamma$.
We call $\gamma$ a \emph{$(1,0)$-strainer} if it has a unique opposite ray.
See Figure~\ref{fig:one-strainer}.

\begin{figure}[ht]
\centering
\begin{tikzpicture}[scale=0.8,line cap=round,line join=round]
  \coordinate (O) at (0,0);
  \coordinate (G) at (180:4.2);
  \coordinate (E) at (10:4.0);
  \coordinate (Ep) at (-10:4.0);

  \draw[semithick] (O)--(G);
  \draw[semithick] (O)--(E);
  \draw[semithick] (O)--(Ep);

  \draw[thin] (10:0.95) arc[start angle=10,end angle=-10,radius=0.95];

  \fill (O) circle (1.6pt);

  \node[above left=2pt] at (O) {$o$};
  \node[left=3pt] at (G) {$\gamma$};
  \node[above right=2pt] at (E) {$\eta$};
  \node[below right=2pt] at (Ep) {$\eta'$};
\end{tikzpicture}
\caption{}
\label{fig:one-strainer}
\end{figure}
\end{dfn}

We impose no upper bound on $\delta$ in the definition, although many of the subsequent results require $\delta$ to be sufficiently small.

\begin{rem}\label{rem:spherical-strainer}
The preceding condition corresponds to the $\delta$-spherical condition of Lytchak--Nagano \cite[Definition~6.2]{LN-G} in the CAT setting.
Their condition is formulated in terms of sums of distances on the space of directions, but is equivalent, up to a change of $\delta$, to requiring the antipodes of a point to be close to one another \cite[Lemma~6.3]{LN-G}.
We use the latter formulation directly, since the former is not available in the same form in the BNPC setting.
Indeed, even when geodesics do not branch, analogous angle sums may exceed $\pi$, as can happen in nonsmooth strictly convex normed spaces.
\end{rem}

Following \cite[Definition~5.2]{FG}, we next define higher-dimensional strainers of $T$ inductively by imposing almost orthogonality conditions.
Compare with \cite[Definition~6.4 and Corollary~6.5]{LN-G} in the CAT setting.

\begin{dfn}\label{def:k-strainer}
Let $k\ge 2$ and $\delta>0$.
A $k$-tuple $(\gamma_1,\ldots,\gamma_k)$ of unit-speed rays emanating from $o$ is called a \emph{$(k,\delta)$-strainer} of $T$ if the following conditions hold:
\begin{enumerate}
\item $(\gamma_1,\ldots,\gamma_{k-1})$ is a $(k-1,\delta)$-strainer of $T$.
\item $\gamma_k$ is a $(1,\delta)$-strainer of $T$.
\item For every $i<k$ and every ray $\eta_k$ opposite to $\gamma_k$,
\[
\angle_{\gamma_i}\gamma_k<\frac{\pi}{2}+\delta,
\qquad
\angle_{\gamma_i}\eta_k<\frac{\pi}{2}+\delta.
\]
\end{enumerate}
We call $(\gamma_1,\ldots,\gamma_k)$ a \emph{$(k,0)$-strainer} of $T$ if each $\gamma_i$ has a unique opposite ray $\bar\gamma_i$ and
\[
\angle_{\gamma_i}\gamma_j
=\angle_{\gamma_i}\bar\gamma_j
=\frac{\pi}{2}
\qquad (i<j).
\]
See Figure~\ref{fig:k-strainer}.

\begin{figure}[ht]
\centering
\begin{tikzpicture}[scale=1.2,line cap=round,line join=round]
  \coordinate (O) at (0,0);
  \coordinate (Gk) at (-2.3,0);
  \coordinate (Ek) at (2.3,0);
  \coordinate (G) at (0,-3.6);
  \draw[semithick] (Gk)--(O)--(Ek);
  \draw[semithick] (O)--(G);
  \draw[thin,dashed] (O)--(10:2.3) (O)--(-10:2.3);
  \draw[thin] (180:0.5) arc[start angle=180,end angle=270,radius=0.5];
  \draw[thin] (270:0.5) arc[start angle=270,end angle=360,radius=0.5];
  \fill (O) circle (1.6pt);
  \node[above left=3pt] at (O) {$o$};
  \node[left=3pt] at (Gk) {$\gamma_k$};
  \node[right=3pt] at (Ek) {$\eta_k$};
  \node[below=3pt] at (G) {$\gamma_1,\dots,\gamma_{k-1}$};
\end{tikzpicture}
\caption{}
\label{fig:k-strainer}
\end{figure}
\end{dfn}

We make a few observations concerning the preceding definition.
Although condition (3) involves only upper bounds, Lemma~\ref{lem:angle-opposite} implies the corresponding lower bounds.
In particular, for every $i<j$ and every ray $\eta_j$ opposite to $\gamma_j$, we have
\begin{equation}\label{eq:strainer-two-sided}
\left|\angle_{\gamma_i}\gamma_j-\frac{\pi}{2}\right|<\delta,
\qquad
\left|\angle_{\gamma_i}\eta_j-\frac{\pi}{2}\right|<\delta.
\end{equation}
Since the first-variation angle is asymmetric, we impose no conditions on the angles with the arguments reversed. Thus, the order of the rays in a strainer matters.
Finally, the requirement that condition (3) hold for every opposite ray can be replaced by the existence of an opposite ray satisfying the same inequalities, up to a change of $\delta$.
This follows from the definition of a $(1,\delta)$-strainer and Lemma~\ref{lem:angle-lipschitz}.

We now use the splitting theorem established in Section~\ref{sec:splitting} to characterize the existence of strainers.
The following is the main result of this subsection.

\begin{prop}\label{prop:cone-strainers}
Let $T$ be a globally GNPC space of cone type with vertex $o$, and let $V_o$ denote its maximal nonbranching subspace.
Then, for every integer $k\ge 1$, the following conditions are equivalent:
\begin{enumerate}
\item $\dim V_o\ge k$.
\item $T$ admits a $(k,0)$-strainer.
\item For every $\delta>0$, $T$ admits a $(k,\delta)$-strainer.
\end{enumerate}
\end{prop}

In the CAT setting, the corresponding characterization follows from Lytchak--Nagano \cite[Proposition~6.6]{LN-G}, which is based on the spherical join decomposition discussed in Section~\ref{subsec:comparison-cat}.
See Remark~\ref{rem:cone-strainers-comparison} for a more detailed comparison.

\begin{proof}
We prove the implications (1) $\Rightarrow$ (2) $\Rightarrow$ (3) $\Rightarrow$ (1).
The first follows from the geometry of finite-dimensional normed spaces, and the second is immediate. The main part is the last implication, where we first obtain nonbranching limit lines and then establish the linear independence of their directions using limits of Busemann functions.

\step{Step~1}
We prove (1) $\Rightarrow$ (2).

Suppose that $\dim V_o\ge k$.
Identify $V_o$ with a finite-dimensional normed vector space with origin $o$, and denote its norm by $\|\cdot\|$.
Set $E_1=V_o$.
Inductively, for $1\le i\le k$, choose a unit vector $v_i\in E_i$ at which the restriction of the norm to $E_i$ is differentiable, and denote its derivative by $\ell_i\in E_i^*$.
For $i<k$, set
\[
E_{i+1}=\ker\ell_i.
\]
Such a choice is possible since every finite-dimensional norm is differentiable at some unit vector.
By construction, for $i<j$,
\[
\ell_i(v_j)=0.
\]

Let $\gamma_i(t)=tv_i$ and $\bar\gamma_i(t)=-tv_i$.
By the definition of $V_o$, each $\gamma_i$ is a $(1,0)$-strainer of $T$ with unique opposite ray $\bar\gamma_i$.
Moreover, for $i<j$, the definition of the first-variation angle (Definition~\ref{def:first-variation-angle}) gives
\[
-\cos\angle_{\gamma_i}\gamma_j
=\lim_{t\to0}\frac{\|v_i-tv_j\|-1}{t}
=-\ell_i(v_j)=0.
\]
Similarly, $-\cos\angle_{\gamma_i}\bar\gamma_j=\ell_i(v_j)=0$.
Thus,
\[
\angle_{\gamma_i}\gamma_j
=\angle_{\gamma_i}\bar\gamma_j
=\frac{\pi}{2}.
\]
Therefore, $(\gamma_1,\ldots,\gamma_k)$ is a $(k,0)$-strainer of $T$.

\step{Step~2}
The implication (2) $\Rightarrow$ (3) is immediate.
We prove the remaining implication (3) $\Rightarrow$ (1) in two steps.
In this step, we show that limits of approximate strainers yield $k$ unit vectors in $V_o$.

Let $\delta_n\to0$, and choose a $(k,\delta_n)$-strainer \[(\gamma_{1,n},\ldots,\gamma_{k,n})\] of $T$.
For each $i$, choose a ray $\eta_{i,n}$ opposite to $\gamma_{i,n}$, and let $a_{i,n}$ be the unit-speed line formed by these rays.
By properness, passing to a subsequence, we may assume that $a_{i,n}$ converges to a line $a_i$ for each $i$.

We claim that each $a_i$ is nonbranching.
To this end, we first construct a foliation of $T$ by lines parallel to $a_i$, as in Step~2 of the proof of Proposition~\ref{prop:normed-V}.

Fix $i$ and $x\in T$.
Let $c_{i,n}$ be a line through $x$ extending the ray asymptotic to $\gamma_{i,n}$.
By the radial rescaling argument in the proof of Proposition~\ref{prop:one-dimensional} (cf.~Lemma~\ref{lem:halfplane}), there exists a line $a'_{i,n}$ through $o$, agreeing with $\gamma_{i,n}$ on the positive half-line and parallel to $c_{i,n}$.
See Figure~\ref{fig:almost-nonbranching-lines}.

\begin{figure}[ht]
\centering
\begin{tikzpicture}[x=1cm,y=1cm,line cap=round,line join=round,>=stealth]
  \draw[very thick] (-4.7,2.15) -- (5.4,2.15);
  \node[above right] at (3.5,2.15) {$c_{i,n}$};

  \draw[very thick] (-4.7,0) -- (5.4,0);
  \draw[very thick,densely dashed] (0,0) .. controls (-1.25,-0.05) and (-3.4,-0.47) .. (-4.7,-0.65);
  \node[above] at (-3.55,0.04) {$a'_{i,n}$};
  \node[below] at (-3.65,-0.66) {$a_{i,n}$};
  \node[above] at (3.38,0.02) {$\gamma_{i,n}$};

  \draw[densely dotted] (0,0) -- (1.10,2.15);
  \fill (0,0) circle (1.6pt);
  \fill (1.10,2.15) circle (1.6pt);
  \node[below right] at (0,0) {$o$};
  \node[above right] at (1.10,2.15) {$x$};
\end{tikzpicture}
\caption{}
\label{fig:almost-nonbranching-lines}
\end{figure}

Since the negative rays of $a_{i,n}$ and $a'_{i,n}$ are both opposite to $\gamma_{i,n}$, the $(1,\delta_n)$-strainer condition implies that $a'_{i,n}$ also converges to $a_i$.
Passing to a subsequence, $c_{i,n}$ converges to a line through $x$ parallel to $a_i$.

Since $x$ was arbitrary, the lines parallel to $a_i$ form a foliation of $T$.
We can now apply the argument in Step~2 of the proof of Proposition~\ref{prop:normed-V}.
Indeed, if $a_i$ branched, a line sharing a nondegenerate segment with $a_i$ would leave it and meet another leaf of the foliation.
The convex normed strip between these two leaves would then contain a branching geodesic, contradicting the strict convexity of its norm.
Hence $a_i$ is nonbranching.

Thus, setting $v_i=a_i(1)$, we obtain $k$ unit vectors
\[v_1,\ldots,v_k\in V_o.\]

\step{Step~3}
We show that the vectors $v_1,\ldots,v_k$ obtained in Step~2 are linearly independent.

For each $i$ and $n$, let
\[b_{i,n}=b_{\gamma_{i,n}}\]
be the Busemann function associated with $\gamma_{i,n}$ (see Section~\ref{subsec:cone-type-preliminaries}).
Since these functions are $1$-Lipschitz and vanish at $o$, by properness we may pass to a subsequence such that $b_{i,n}$ converges to a function $b_i$ on $T$ for each $i$.
The limit functions $b_i$ are convex and positively homogeneous, and satisfy $b_i(v_i)=-1$.

By Lemma~\ref{lem:cone-angles} and the almost orthogonality conditions \eqref{eq:strainer-two-sided}, for $i<j$ we have
\[
\left|b_{i,n}(\gamma_{j,n}(1))\right|<\sin\delta_n,
\qquad
\left|b_{i,n}(\eta_{j,n}(1))\right|<\sin\delta_n.
\]
Passing to the limit, we obtain
\[
b_i(v_j)=b_i(-v_j)=0.
\]

Now let $W_i=\operatorname{span}\{v_{i+1},\ldots,v_k\}$ for $i<k$.
By convexity and positive homogeneity, $b_i$ is subadditive on $V_o$.
Thus, the identities above imply that for any $w\in W_i$,
\[
b_i(w)\le0,\qquad b_i(-w)\le0.
\]
On the other hand, subadditivity also gives
\[
b_i(w)+b_i(-w)\ge b_i(0)=0.
\]
Hence $b_i$ vanishes identically on $W_i$.
Since $b_i(v_i)=-1$, we conclude that $v_i\notin W_i$ for every $i<k$.
Thus $v_1,\ldots,v_k$ are linearly independent, and consequently $\dim V_o\ge k$.
This proves (3) $\Rightarrow$ (1) and completes the proof.
\end{proof}

\begin{rem}\label{rem:cone-strainers-comparison}
We compare the above proof with that of \cite[Proposition~6.6]{LN-G} to explain the additional difficulties in the BNPC setting.
In the CAT case, the inequalities defining $\delta$-spherical points pass directly to the limit as $\delta\to0$ (cf.~Remark~\ref{rem:spherical-strainer}).
In our setting, it is not immediate from the $(1,\delta)$-strainer condition that a limit ray has a unique opposite ray.
This is why we construct a foliation by parallel lines in Step~2.
Moreover, while linear independence in the CAT setting follows from the orthogonality of the limiting directions, in Step~3 we establish it using limits of Busemann functions.
\end{rem}

\subsection{Strainers on GNPC spaces}\label{subsec:gnpc-strainers}

In this subsection, we define strainers on GNPC spaces in terms of their tangent cones.
We then prove the openness of the strainer condition and establish the existence and extension properties of strainers.
The comparison with the original formulation in \cite{FG} is deferred to the next subsection.

Let $X$ be a GNPC space and $B$ a tiny ball in $X$.

\begin{dfn}\label{def:gnpc-strainer}
Let $k\ge1$, $\delta\ge0$, and $x\in B$.
A $k$-tuple $(p_1,\ldots,p_k)$ of points in $B\setminus\{x\}$ is called a \emph{$(k,\delta)$-strainer} at $x$ if the rays in $T_xX$ corresponding to the geodesics $xp_1,\ldots,xp_k$ form a $(k,\delta)$-strainer of $T_xX$.
We say that $x$ is \emph{$(k,\delta)$-strained} if it admits a $(k,\delta)$-strainer.

The associated distance map
\[
F=(d_{p_1},\ldots,d_{p_k}):B\longrightarrow\R^k
\]
is called a \emph{$(k,\delta)$-strainer map} at $x$.
We say that $F$ is a \emph{$(k,\delta)$-strainer map} on a subset $U\subset B$ if it is a $(k,\delta)$-strainer map at every point of $U$.
\end{dfn}

By convention, every point is \emph{$(0,\delta)$-strained} for any $\delta\ge0$, and the constant map to $\mathbb R^0$ is a \emph{$(0,\delta)$-strainer map}.

\begin{rem}
By Lemma~\ref{lem:tangent-angles}, two geodesics in $B$ emanating from $x$ are opposite if and only if their corresponding rays in $T_xX$ are opposite.
The same lemma thus allows us to formulate the strainer conditions directly in terms of geodesics in $B$ and their angles.
\end{rem}

We denote by $X_{k,\delta}$ the set of all $(k,\delta)$-strained points in $X$.
By Proposition~\ref{prop:cone-strainers}, $x\in X_{k,0}$ if and only if the maximal nonbranching subspace of $T_xX$ has dimension at least $k$, as mentioned in Section~\ref{subsec:gnpc-structure}.
The same proposition also gives
\[
X_{k,0}=\bigcap_{\delta>0}X_{k,\delta}.
\]

The strainer condition is open, as follows from the strict upper bounds in its definition and the upper semicontinuity of angles.

\begin{lem}\label{lem:strainer-openness}
Let $\delta>0$.
If $(p_1,\ldots,p_k)$ is a $(k,\delta)$-strainer at $x\in B$, then it is a $(k,\delta)$-strainer at every point of some neighborhood of $x$.
In particular, $X_{k,\delta}$ is open.
\end{lem}

\begin{proof}
Suppose otherwise, and choose $x_j\to x$ where the strainer condition fails.
By local compactness and geodesic extendability, we can pass to a subsequence along which the geodesics witnessing this failure converge, with opposite pairs remaining opposite in the limit.
The upper semicontinuity of both angles (Lemma~\ref{lem:angle-semicontinuity}) then implies that one of the defining inequalities fails at $x$, a contradiction.
\end{proof}

The preceding openness property also extends to convergent sequences of tiny balls.
Following Lytchak--Nagano \cite[Definition~5.12]{LN-G}, let $X_j$ and $X$ be GNPC spaces, and let $B_j\subset X_j$ and $B\subset X$ be tiny balls of the same radius $r>0$.
Denote by $10\bar B_j$ and $10\bar B$ the concentric closed balls of radius $10r$.
Suppose that
\begin{equation}\label{eq:tiny-ball-convergence}
10\bar B_j\longrightarrow 10\bar B,
\qquad
\bar B_j\longrightarrow\bar B
\end{equation}
in the Gromov--Hausdorff topology, with the centers corresponding under the convergence.
We emphasize that the limit space $X$ is assumed to be GNPC, since this property is not preserved under Gromov--Hausdorff convergence in general.

\begin{lem}\label{lem:strainer-liftability}
In the above setting, suppose that $x_j,p_{1,j},\ldots,p_{k,j}\in B_j$ converge to $x,p_1,\ldots,p_k\in B$, respectively, where $p_i\ne x$.
If $(p_1,\ldots,p_k)$ is a $(k,\delta)$-strainer at $x$ for some $\delta>0$, then $(p_{1,j},\ldots,p_{k,j})$ is a $(k,\delta)$-strainer at $x_j$ for all sufficiently large $j$.
\end{lem}

\begin{proof}
The proof is the same as that of the preceding lemma.
The uniform geodesic extendability and compactness allow us to take limits of opposite geodesics.
Moreover, both angles are upper semicontinuous under the present convergence, by the same argument as in Lemma~\ref{lem:angle-semicontinuity}.
Thus the strict upper bounds in the strainer conditions can be lifted, as required.
\end{proof}

\begin{rem}\label{rem:uniform-doubling}
In the convergence setting of \eqref{eq:tiny-ball-convergence}, the tiny balls $B_j$ are doubling by Proposition~\ref{prop:tiny-properties}.
Moreover, the argument in its proof (see \cite[Proposition~3.1]{FG}), together with the convergence of the enlarged balls $10\bar B_j$, shows that their doubling constants are uniformly bounded.
We will use this property later.
\end{rem}

We now study the existence and extension properties of strainers, as in \cite{LN-G,FG}.

We first establish the existence of 1-strainers near any given point, corresponding to \cite[Proposition~5.5]{FG} (cf.~\cite[Proposition~7.3]{LN-G}).
Unlike the proof in \cite{FG}, which works directly in the original space, here we pass to the tangent cone and use its cone-type structure and the liftability of strainers.

\begin{prop}\label{prop:one-strainer-existence}
Let $X$ be a GNPC space, $p\in X$, and $\delta>0$.
Then $p$ is a $(1,\delta)$-strainer at every point of a sufficiently small punctured neighborhood of $p$.
\end{prop}

\begin{proof}
Suppose otherwise.
Then there exist $x_j\to p$ such that $p$ is not a $(1,\delta)$-strainer at $x_j$.
Put $r_j=d(p,x_j)$.
By Lemma~\ref{lem:gh-tangent}, the rescaled spaces $(r_j^{-1}X,p)$ converge to $(T_pX,o)$ in the pointed Gromov--Hausdorff topology.
Passing to a subsequence, the points $x_j$ converge to a point $v\in T_pX$ with $d(o,v)=1$.

By Theorem~\ref{thm:tangent-cone}, $T_pX$ is a GNPC space of cone type, so the geodesic $ov$ extends uniquely beyond $v$.
Thus $o$ is a $(1,0)$-strainer at $v$.
Applying Lemma~\ref{lem:strainer-liftability} to tiny balls of a fixed radius in the rescaled spaces, we conclude that $p$ is a $(1,\delta)$-strainer at $x_j$ for all sufficiently large $j$, a contradiction.
\end{proof}

We next establish an extension property for strainers, corresponding to \cite[Proposition~5.7]{FG} (cf.~\cite[Proposition~9.4]{LN-G}).
The proof again passes to the tangent cone, this time using the convergence of normalized distance functions to Busemann functions.
See also \cite[Lemma~6.6]{FG-Finsler} for a related result.

\begin{prop}\label{prop:strainer-extension}
Let $X$ be a GNPC space, $B$ a tiny ball, and $p_1,\ldots,p_k\in B$ a $(k,\delta)$-strainer at $x\in B$, where $k\ge 1$ and $\delta>0$.
Let $F=(d_{p_1},\ldots,d_{p_k})$ be the associated strainer map.
Suppose that $y\ne x$ is sufficiently close to $x$ and
\[
|F(y)-F(x)|<\delta'd(x,y),
\]
where $\delta'>0$ is sufficiently small depending only on $\delta$.
Then $(p_1,\ldots,p_k,x)$ is a $(k+1,\delta)$-strainer at $y$.
\end{prop}

\begin{proof}
By Lemma~\ref{lem:strainer-openness}, $(p_1,\ldots,p_k)$ remains a $(k,\delta)$-strainer at $y$ when $y$ is sufficiently close to $x$.
Moreover, Proposition~\ref{prop:one-strainer-existence} shows that $x$ is a $(1,\delta)$-strainer at $y$.
It remains to verify the almost orthogonality conditions involving the new strainer point $x$.

Let $y_j\to x$ be any sequence satisfying the assumption, and put $r_j=d(x,y_j)$.
By Lemma~\ref{lem:gh-tangent}, the rescaled spaces $(r_j^{-1}X,x)$ converge to $(T_xX,o)$ in the pointed Gromov--Hausdorff topology.
Passing to a subsequence, the points $y_j$ converge to a point $v\in T_xX$ with $d(o,v)=1$.

For each $1\le i\le k$, let $b_i$ be the Busemann function on $T_xX$ associated with the ray corresponding to $xp_i$.
By Lemma~\ref{lem:distance-blowup}, the normalized distance functions
\[
\frac{d_{p_i}-d_{p_i}(x)}{r_j}
\]
converge to $b_i$.
Thus the assumption on $F$ gives
\[
|b_i(v)|\le\delta'.
\]

For each $j$, choose $z_j$ arbitrarily on a geodesic extension of $xy_j$ beyond $y_j$, with $d(y_j,z_j)=r_j$.
Under the rescaling, $z_j$ converges to $2v$.
See Figure~\ref{fig:strainer-extension} (where the right-hand picture illustrates the idealized case $\delta'=0$).

\begin{figure}[ht]
\centering
\begin{tikzpicture}[line cap=round, every node/.style={font=\small}, >=stealth]
  \coordinate (x) at (-5.25,1.5);
  \coordinate (y) at (-4.4,1.5);
  \coordinate (z) at (-3.55,1.5);
  \coordinate (p) at (-4.6,-2.1);

  \draw[densely dashed] (p)--(x) (p)--(z);
  \draw (x)--(z) (y)--(p);

  \draw (y) ++(180:0.28) arc[start angle=180,end angle=267,radius=0.28];
  \draw (y) ++(0:0.28) arc[start angle=0,end angle=-93,radius=0.28];

  \foreach \q in {x,y,z,p}
    \fill (\q) circle (1.4pt);

  \node[above] at (x) {$x$};
  \node[above] at (y) {$y_j$};
  \node[above] at (z) {$z_j$};
  \node[below] at (p) {$p_1,\ldots,p_k$};

  \draw[->,thick] (-2.5,-0.15)--(-0.65,-0.15);

  \coordinate (o) at (0.9,1.5);
  \coordinate (v) at (1.8,1.5);
  \coordinate (w) at (2.7,1.5);

  \draw[->] (o)--(3.5,1.5);
  \draw[densely dashed] (o)--(0.9,-2.1) (w)--(2.7,-2.1);
  \draw[->] (v)--(1.8,-2.1);

  \draw (1.55,1.5)--(1.55,1.25)--(1.8,1.25);
  \draw (2.05,1.5)--(2.05,1.25)--(1.8,1.25);

  \foreach \q in {o,v,w}
    \fill (\q) circle (1.4pt);

  \node[above] at (o) {$o$};
  \node[above] at (v) {$v$};
  \node[above] at (w) {$2v$};
  \node[below] at (1.8,-2.1) {$b_1,\ldots,b_k$};
\end{tikzpicture}
\caption{}
\label{fig:strainer-extension}
\end{figure}

Let $D^-_{i,j}$ and $D^+_{i,j}$ denote the first variations of $d_{p_i}$ at $y_j$ in the directions of $x$ and $z_j$, respectively.
By Definition~\ref{def:first-variation-angle} and monotonicity \eqref{eq:distance-quotient},
\[
\begin{aligned}
D^-_{i,j}
&\le \frac{d(p_i,x)-d(p_i,y_j)}{r_j},\\
D^+_{i,j}
&\le \frac{d(p_i,z_j)-d(p_i,y_j)}{r_j}.
\end{aligned}
\]
Passing to the upper limits and using Lemma~\ref{lem:distance-blowup} and the homogeneity of $b_i$, we obtain
\[
\begin{aligned}
\limsup_{j\to\infty}D^-_{i,j}
&\le -b_i(v)\le\delta',\\
\limsup_{j\to\infty}D^+_{i,j}
&\le b_i(2v)-b_i(v)
=b_i(v)\le\delta'.
\end{aligned}
\]
Consequently, the first-variation angles between the geodesic from $y_j$ to $p_i$ and the directions toward $x$ and $z_j$ are less than $\pi/2+\delta$ for all sufficiently large $j$, provided that $\delta'\ll\delta$.
Since the sequence $y_j$ and the geodesic extensions were arbitrary, the almost orthogonality conditions hold whenever $y$ is sufficiently close to $x$.
This completes the proof.
\end{proof}

\subsection{Comparison with the original formulation}\label{subsec:original-formulation}

In this subsection, we compare our infinitesimal definition of strainers with the original formulation in our previous work \cite{FG}.
We show that every strainer in the present sense is also a strainer in the sense of \cite{FG}, with a possibly larger error.
This allows us to apply the results established there to derive further properties of strainer maps and their applications.

Unless otherwise stated, strainers and strainer maps in this subsection are understood in the sense of Definition~\ref{def:gnpc-strainer}.

We first establish the following comparison between the two definitions.
Here and below, $\varkappa(\delta)$ denotes a positive function tending to zero as $\delta\to0$, which may vary from one occurrence to another.

\begin{prop}\label{prop:strainer-comparison}
Let $X$ be a GNPC space, $B$ a tiny ball, and $p_1,\ldots,p_k\in B$ a $(k,\delta)$-strainer at $x\in B$, where $\delta>0$ is sufficiently small.
Then $p_1,\ldots,p_k$ is a $(k,\varkappa(\delta))$-strainer at $x$ in the sense of \cite[Definitions~5.1 and~5.2]{FG}.
\end{prop}

\begin{proof}
We divide the proof into two steps, treating first the case $k=1$ and then the general case by induction.
The respective arguments are very similar to those in the proofs of \cite[Propositions~5.5 and~5.7]{FG}.

\step{Step~1}
We first prove the assertion for $1$-strainers.

Let $p\in B$ be a $(1,\delta)$-strainer at $x$, and let $\gamma$ be the unit-speed geodesic from $x$ to $p$.
Choose a unit-speed geodesic $\eta$ opposite to $\gamma$, and put $\bar p=\eta(\rho)\in B$ for some sufficiently small $\rho>0$.
For $y$ near $x$, let $\gamma_y$ and $\eta_y$ be the unit-speed geodesics from $y$ to $p$ and $\bar p$, respectively, and let $\tau_y$ be any opposite geodesic to $\gamma_y$.
See Figure~\ref{fig:strainer-comparison}.

\begin{figure}[ht]
\centering
\begin{tikzpicture}[scale=1.2, line cap=round, line join=round, every node/.style={font=\small}, >=stealth]
  \coordinate (p) at (-1.9,-2.5);
  \coordinate (pb) at (1.04,1.91);
  \coordinate (x) at ($(p)!.5!(pb)$);
  \coordinate (y) at ($(x)+(0.36,-0.21)$);
  \coordinate (t) at ($(y)!2.65cm!180:(p)$);

  \draw (p)--(pb);
  \draw (p)--(y);
  \draw[->] (y)--(t);
  \draw[densely dashed] (y)--(pb);
  \pic[draw,angle radius=6mm] {angle=t--y--pb};

  \foreach \q in {p,x,y,pb}
    \fill (\q) circle (1.5pt);

  \node[below left] at (p) {$p$};
  \node[above left] at (x) {$x$};
  \node[below right] at (y) {$y$};
  \node[above] at (pb) {$\bar p$};

  \node[above left] at ($(p)!.47!(x)$) {$\gamma$};
  \node[below right] at ($(p)!.56!(y)$) {$\gamma_y$};
  \node[above left] at ($(x)!.57!(pb)$) {$\eta$};
  \node[right] at ($(y)!.56!(pb)$) {$\eta_y$};
  \node[below right] at ($(y)!.62!(t)$) {$\tau_y$};
\end{tikzpicture}
\caption{}
\label{fig:strainer-comparison}
\end{figure}

We claim that, for all $y$ sufficiently close to $x$, every opposite geodesic $\tau_y$ to $\gamma_y$ satisfies
\[
\angle(\tau_y,\eta_y)<\delta.
\]
Indeed, otherwise there would exist $y_j\to x$ and opposite geodesics $\tau_j$ to $\gamma_{y_j}$ such that $\angle(\tau_j,\eta_{y_j})\ge\delta$.
By local compactness and geodesic extendability, passing to a subsequence, we may assume that $\tau_j\to\tau$ and $\eta_{y_j}\to\eta$ on a common interval.
By the upper semicontinuity of the tangent angle (Lemma~\ref{lem:angle-semicontinuity}), we have $\angle(\tau,\eta)\ge\delta$.
Since both $\tau$ and $\eta$ are opposite to $\gamma$, this contradicts the $(1,\delta)$-strainer condition at $x$.

By the Lipschitz estimate in Lemma~\ref{lem:angle-lipschitz}, the above bound on $\angle(\tau_y,\eta_y)$ implies that $\angle_{\gamma_y}\tau_y$ and $\angle_{\gamma_y}\eta_y$ differ by less than $\varkappa(\delta)$.
Since $\tau_y$ is opposite to $\gamma_y$, the former equals $\pi$, and hence
\[
\angle_{\gamma_y}\eta_y>\pi-\varkappa(\delta)
\]
for every $y$ sufficiently close to $x$.
Since $\bar p$ is fixed, this is precisely the $(1,\varkappa(\delta))$-strainer condition in \cite[Definition~5.1]{FG}.

\step{Step~2}
We prove the assertion for general $k$ by induction.

Let $p_1,\ldots,p_k$ be a $(k,\delta)$-strainer at $x$.
By the induction hypothesis, $p_1,\ldots,p_{k-1}$ form a $(k-1,\varkappa(\delta))$-strainer at $x$ in the sense of \cite[Definitions~5.1 and~5.2]{FG}.
By Step~1, we can also choose a fixed opposite point $\bar p_k$ for $p_k$.
It remains to verify the almost orthogonality conditions involving $p_k$ and $\bar p_k$.

For $y$ sufficiently close to $x$, let $\gamma_{i,y}$ and $\gamma_{k,y}$ be the unit-speed geodesics from $y$ to $p_i$ and $p_k$, respectively.
Let $\eta_{k,y}$ be the geodesic from $y$ to $\bar p_k$, and choose any opposite geodesic $\tau_{k,y}$ to $\gamma_{k,y}$.
See Figure~\ref{fig:strainer-comparison-step2}.

\begin{figure}[ht]
\centering
\begin{tikzpicture}[scale=1.2, line cap=round, line join=round, every node/.style={font=\small}, >=stealth]
  \coordinate (pk) at (-2.65,0);
  \coordinate (pb) at (2.65,0);
  \coordinate (x) at ($(pk)!.5!(pb)$);
  \coordinate (y) at ($(x)+(0,-0.40)$);
  \coordinate (t) at ($(y)!2.85cm!180:(pk)$);
  \coordinate (pi) at ($(y)+(-0.26,-3.9)$);

  \draw[->] (pk)--(y)--(t);
  \draw[densely dashed] (y)--(pb);
  \draw (y)--(pi);
  \pic[draw,angle radius=4mm] {angle=pk--y--pi};
  \pic[draw,angle radius=4mm] {angle=pi--y--t};

  \foreach \q in {pk,x,pb,y,pi}
    \fill (\q) circle (1.5pt);

  \node[above] at (pk) {$p_k$};
  \node[above] at (x) {$x$};
  \node[above] at (pb) {$\bar p_k$};
  \node[above right] at (y) {$y$};
  \node[below] at (pi) {$p_1,\ldots,p_{k-1}$};

  \node[below] at ($(pk)!.47!(y)$) {$\gamma_{k,y}$};
  \node[above] at ($(y)!.60!(pb)$) {$\eta_{k,y}$};
  \node[below] at ($(y)!.62!(t)$) {$\tau_{k,y}$};
  \node[left] at ($(y)!.55!(pi)$) {$\gamma_{i,y}$};
\end{tikzpicture}
\caption{}
\label{fig:strainer-comparison-step2}
\end{figure}

By the openness of the strainer condition (Lemma~\ref{lem:strainer-openness}) and the almost orthogonality \eqref{eq:strainer-two-sided}, for each $i<k$,
\[
\left|\angle_{\gamma_{i,y}}\gamma_{k,y}-\frac{\pi}{2}\right|<\delta,
\qquad
\left|\angle_{\gamma_{i,y}}\tau_{k,y}-\frac{\pi}{2}\right|<\delta.
\]
Moreover, as shown in Step~1, we have $\angle(\tau_{k,y},\eta_{k,y})<\delta$.
Applying Lemma~\ref{lem:angle-lipschitz} as in Step~1, we obtain
\[
\left|\angle_{\gamma_{i,y}}\eta_{k,y}-\frac{\pi}{2}\right|
<\varkappa(\delta).
\]
Thus all the conditions of \cite[Definition~5.2]{FG} are satisfied, completing the proof.
\end{proof}

The comparison above allows us to apply the following local properties of strainer maps established in \cite[Proposition~5.17 and Theorems~5.10,~5.11]{FG}.
For the definitions of $\varepsilon$-openness and local uniform contractibility of fibers, see \cite[Definitions~5.14 and~2.11]{FG}, respectively.

\begin{cor}\label{cor:strainer-map-properties}
Let $X$ be a GNPC space, $B$ a tiny ball, and $F:B\to\mathbb R^k$ a $(k,\delta)$-strainer map at $x\in B$, where $\delta>0$ is sufficiently small depending only on $k$.
Then $F$ is $\varepsilon_k$-open and has locally uniformly contractible fibers in a neighborhood of $x$, where $\varepsilon_k>0$ depends only on $k$.
Moreover, there exist arbitrarily small contractible open neighborhoods $V$ of $x$ such that
\[
F|_V:V\longrightarrow F(V)
\]
is a Hurewicz fibration with contractible fibers.
\end{cor}

The following result was essentially proved in \cite[Theorem~5.30]{FG}.
However, we cannot directly apply that result, since the non-complementability assumption there does not follow from the corresponding assumption in our setting.
This is because the comparison of strainers established above is only one-sided.
Nevertheless, the same proof applies, using Corollary~\ref{cor:strainer-map-properties} and Proposition~\ref{prop:strainer-extension} in place of the corresponding results in \cite{FG}.

\begin{thm}\label{thm:bilipschitz-chart}
Let $X$ be a GNPC space, $B$ a tiny ball, and $F:B\to\mathbb R^k$ a $(k,\delta)$-strainer map at $x\in B$, where $\delta>0$ is sufficiently small depending only on $k$.
Suppose that no point in some neighborhood of $x$ is $(k+1,\delta)$-strained.
Then $F$ restricts to a bi-Lipschitz homeomorphism from an open neighborhood of $x$ onto an open subset of $\mathbb R^k$.
\end{thm}

We next establish the homotopy stability of fibers of strainer maps, following Lytchak--Nagano \cite[Theorem~13.1]{LN-G}.
In our previous work, we proved a special case for metric spheres \cite[Lemma~7.16]{FG} and observed that it is an instance of the general stability of strainer fibers \cite[Remark~7.17]{FG}.
Here we give a precise formulation of the general result.

\begin{thm}\label{thm:strainer-fiber-stability}
Under the convergence setting in \eqref{eq:tiny-ball-convergence}, let $F_j:B_j\to\mathbb R^k$ be distance maps converging to a distance map $F:B\to\mathbb R^k$.
Suppose that $F$ is a $(k,\delta)$-strainer map on an open subset $U\subset B$, where $\delta>0$ is sufficiently small depending only on $k$.
Let $t_j\to t\in\mathbb R^k$, and assume that
\[
\Pi=F^{-1}(t)\cap U
\]
is nonempty and compact.

Then, after shrinking $U$ around $\Pi$ if necessary, there exist corresponding open subsets $U_j\subset B_j$ such that $F_j$ are $(k,\delta)$-strainer maps on $U_j$, and the fibers
\[
\Pi_j=F_j^{-1}(t_j)\cap U_j
\]
are compact and converge to $\Pi$ in the Gromov--Hausdorff topology.
Moreover, $\Pi_j$ is homotopy equivalent to $\Pi$ for all sufficiently large $j$.
\end{thm}

\begin{proof}
We briefly outline the proof, following the argument of \cite[Theorem~13.1]{LN-G}.

By the compactness of $\Pi$, we may shrink $U$ around $\Pi$ and choose corresponding open subsets $U_j$ by Lemma~\ref{lem:strainer-liftability}.
Using the argument in the proof of Proposition~\ref{prop:strainer-comparison} and a finite covering of $\Pi$, we obtain a uniform positive lower bound for the straining radii near $\Pi_j$ in the sense of \cite[Definition~5.3]{FG} (roughly speaking, the straining radius measures the size of a ball on which the strainer conditions hold with a fixed choice of opposite points).

By Corollary~\ref{cor:strainer-map-properties}, the maps $F_j$ and $F$ are $\varepsilon_k$-open and have locally uniformly contractible fibers.
The uniform lower bound on the straining radii ensures that both properties hold on a scale independent of $j$, as in the proofs of \cite[Propositions~5.17 and~5.19]{FG}.
Moreover, by Remark~\ref{rem:uniform-doubling}, the dimensions of the fibers $\Pi_j$ and $\Pi$ are uniformly bounded.
Consequently, $\Pi_j$ converges to $\Pi$ in the Gromov--Hausdorff topology, and Petersen's homotopy stability theorem \cite[Theorem~A]{Pet90} (see also \cite{GPW-erratum}) gives
\[
\Pi_j\simeq\Pi
\]
for all sufficiently large $j$.
\end{proof}

Finally, we identify the homotopy type of small metric spheres with that of the unit sphere in the tangent cone, extending \cite[Theorem~1.12]{LN-G}.
In our previous work \cite[Theorem~1.5]{FG}, we proved that sufficiently small metric spheres and punctured balls around a point have the same homotopy type.
Although the methods developed there already provided the main ingredients for the following result, we did not formulate it, since tangent cones were outside the scope of that work.

For a GNPC space $X$ and $p\in X$, let $o_p$ denote the vertex of $T_pX$, and write
\[
\Sigma_pX:=\partial B_{T_pX}(o_p,1).
\]
Unlike in the CAT setting, we regard $\Sigma_pX$ simply as a subset of $T_pX$, rather than as a space of directions equipped with an angular metric.

\begin{cor}\label{cor:metric-sphere-tangent}
Let $X$ be a GNPC space and $p\in X$.
Then, for every sufficiently small $r>0$, the metric sphere $\partial B(p,r)$ is homotopy equivalent to $\Sigma_pX$.
\end{cor}

\begin{proof}
The proof follows that of \cite[Theorem~1.12]{LN-G}.

Let $r_j\to0$ be an arbitrary sequence of positive numbers.
By Lemma~\ref{lem:gh-tangent}, the rescaled spaces $(r_j^{-1}X,p)$ converge to $(T_pX,o_p)$ in the pointed Gromov--Hausdorff topology, and the corresponding distance functions converge to $d(o_p,\cdot)$.

Since $T_pX$ is a GNPC space of cone type by Theorem~\ref{thm:tangent-cone}, $d(o_p,\cdot)$ is a $(1,0)$-strainer map on $T_pX\setminus\{o_p\}$.
Applying Theorem~\ref{thm:strainer-fiber-stability} on homotopy stability to the compact fiber $\Sigma_pX=d(o_p,\cdot)^{-1}(1)$, we obtain
\[
\partial B(p,r_j)\simeq\Sigma_pX
\]
for all sufficiently large $j$.
Since the sequence $r_j\to0$ was arbitrary, the conclusion follows.
\end{proof}

As a consequence of the preceding corollary and \cite[Theorems~1.1 and~1.5]{FG}, we obtain an infinitesimal characterization of topological manifolds among GNPC spaces.
Namely, a GNPC space $X$ is a topological $n$-manifold, $n\ge1$, if and only if
\[
\Sigma_pX\simeq S^{n-1}
\]
for every $p\in X$.

\section{Dimension and rectifiability}\label{sec:dimension-rectifiability}

In this section, we use the theory of strainers developed in Section~\ref{sec:strainers} to establish Theorems~\ref{thm:dimension}--\ref{thm:rectifiability}.
Much of the argument of Lytchak--Nagano \cite{LN-G} carries over to our setting using the properties of strainer maps established above.
Some arguments, however, require a different treatment based on the geometry of tangent cones developed in Sections~\ref{sec:tangent-cones} and~\ref{sec:splitting}.

The organization of this section is as follows.
In Section~\ref{subsec:rectifiability}, we prove Theorem~\ref{thm:rectifiability} on rectifiability.
In Section~\ref{subsec:dimensions}, we prove Theorems~\ref{thm:dimension} and \ref{thm:local-dimension} on dimensions.
In Section~\ref{subsec:regular-parts}, we prove Theorem~\ref{thm:regular-part} on regular parts.

\subsection{Rectifiability}\label{subsec:rectifiability}

We begin by proving Theorem~\ref{thm:rectifiability}, following the approach of Lytchak--Nagano \cite{LN-G}.
The key ingredient is a qualitative version of their result on the nonextendibility of strainer maps \cite[Theorem~10.5]{LN-G}.
Using the extension property established in Proposition~\ref{prop:strainer-extension}, we show that the set where a strainer map cannot be extended to higher rank is a countable union of compact subsets on which the map is bi-Lipschitz.

\begin{prop}\label{prop:nonextendibility}
Let $X$ be a GNPC space, $B$ a tiny ball, and $F:B\to\mathbb R^k$ a $(k,\delta)$-strainer map on an open subset $U\subset B$, where $k\ge 1$ and $\delta>0$.
Let $E\subset U$ be the set of points $x$ at which $F$ cannot be extended to a $(k+1,\delta)$-strainer map by adjoining a distance function.
Then $E$ is a countable union of compact subsets $E_j$ such that
\[
F|_{E_j}:E_j\longrightarrow F(E_j)
\]
is bi-Lipschitz for every $j$.
In particular, $E$ is countably $k$-rectifiable.
\end{prop}

\begin{proof}
By Lemma~\ref{lem:strainer-openness}, extendibility to a $(k+1,\delta)$-strainer map is an open condition.
Hence $E$ is closed in $U$.

Let $\delta'>0$ be sufficiently small depending only on $\delta$, as in Proposition~\ref{prop:strainer-extension}.
We first show that, for every $x\in E$, there exists $r_x>0$ such that
\begin{equation}\label{eq:nonextendibility-slope}
|F(y)-F(x)|\ge\delta'd(x,y)
\end{equation}
for all $y\in E\cap B(x,r_x)$.

Indeed, otherwise there would exist distinct points $y_j\in E$ converging to $x$ such that
\[
|F(y_j)-F(x)|<\delta'd(x,y_j).
\]
By Proposition~\ref{prop:strainer-extension}, the tuple $(p_1,\ldots,p_k,x)$ is a $(k+1,\delta)$-strainer at $y_j$ for all sufficiently large $j$, a contradiction.

We now follow the argument of \cite[Lemma~3.1]{Lyt05}.
For each positive integer $m$, let $E_m$ be the set of points $x\in E$ for which \eqref{eq:nonextendibility-slope} holds for all $y\in E\cap B(x,1/m)$.
Then each $E_m$ is closed in $U$, and
\[
E=\bigcup_{m=1}^{\infty}E_m.
\]
By \eqref{eq:nonextendibility-slope}, the restriction of $F$ to each $E_m$ is locally bi-Lipschitz.
Since $E_m$ is locally compact and second countable, it can be covered by countably many compact subsets on which $F$ is bi-Lipschitz.
This completes the proof.
\end{proof}

Applying Proposition~\ref{prop:nonextendibility}, we obtain the following qualitative analogue of \cite[Proposition~10.6]{LN-G}.

\begin{prop}\label{prop:rectifiability-delta}
Let $X$ be a GNPC space and $k\ge1$.
Then, for every $\delta>0$, the set $X\setminus X_{k,\delta}$ is a countable union of bi-Lipschitz images of compact subsets of $\mathbb R^{k-1}$.
\end{prop}

\begin{proof}
We proceed by induction on $k$.
For $k=1$, Proposition~\ref{prop:one-strainer-existence} implies that $X\setminus X_{1,\delta}$ is discrete.
Since $X$ is separable, this set is countable.

Suppose that the assertion holds for $k$.
Fix $\delta>0$.
We have
\[
X\setminus X_{k+1,\delta}
\subset
(X\setminus X_{k,\delta})
\cup
(X_{k,\delta}\setminus X_{k+1,\delta}).
\]
The first set on the right-hand side is a countable union of bi-Lipschitz images of compact subsets of $\mathbb R^{k-1}$, by the induction hypothesis.

We now consider the second set.
For each $x\in X_{k,\delta}\setminus X_{k+1,\delta}$, choose a $(k,\delta)$-strainer map $F$ at $x$.
By Lemma~\ref{lem:strainer-openness}, $F$ remains a $(k,\delta)$-strainer map on some neighborhood $U$ of $x$.
Every point of $U\setminus X_{k+1,\delta}$ belongs to the nonextendibility set of $F$.
Since $U\setminus X_{k+1,\delta}$ is closed in $U$, Proposition~\ref{prop:nonextendibility} implies that it is a countable union of bi-Lipschitz images of compact subsets of $\mathbb R^k$.
By second countability, the same holds for $X_{k,\delta}\setminus X_{k+1,\delta}$.
This completes the induction.
\end{proof}

Finally, we let the strainer error tend to zero to obtain Theorem~\ref{thm:rectifiability}.

\begin{proof}[Proof of Theorem~\ref{thm:rectifiability}]
By Proposition~\ref{prop:cone-strainers}, we have $X_{k,0}=\bigcap_{m=1}^{\infty}X_{k,1/m}$.
Consequently,
\[
X\setminus X_{k,0}
=
\bigcup_{m=1}^{\infty}(X\setminus X_{k,1/m}).
\]
The assertion follows from Proposition~\ref{prop:rectifiability-delta}.
\end{proof}

\subsection{Dimensions}\label{subsec:dimensions}

In this subsection, we prove Theorems~\ref{thm:dimension} and~\ref{thm:local-dimension}.
The proof of Theorem~\ref{thm:dimension} follows the approach of Lytchak--Nagano \cite[Section~11.1]{LN-G}, combining rectifiability with the existence of local bi-Lipschitz charts.
To prove Theorem~\ref{thm:local-dimension}, we adapt their arguments concerning dimension and convergence \cite[Section~11.3]{LN-G}, working directly with tangent cones rather than spaces of directions.

We begin by proving Theorem~\ref{thm:dimension}.

\begin{proof}[Proof of Theorem~\ref{thm:dimension}]
For a metric space $Y$, let $\dim_{\mathrm{bilip}}Y$ and $\dim_{\mathrm{homeo}}Y$ denote the supremal dimensions of open subsets of $Y$ that are bi-Lipschitz homeomorphic and homeomorphic to Euclidean balls, respectively.
Let $\dim_{\mathrm{top}}Y$ and $\dim_{\mathrm H}Y$ denote the topological and Hausdorff dimensions, respectively.
We have
\[
\dim_{\mathrm{bilip}}Y
\le \dim_{\mathrm{homeo}}Y
\le \dim_{\mathrm{top}}Y
\le \dim_{\mathrm H}Y.
\]
The first two inequalities are immediate, and the last is a standard fact for metric spaces.

Let $B$ be a tiny ball, and let $n$ be the largest integer $k$ such that $B$ contains a $(k,0)$-strained point.
By Proposition~\ref{prop:tiny-properties} and Corollary~\ref{cor:strainer-map-properties}, $n$ is finite.
It remains to prove
\[
n\le\dim_{\mathrm{bilip}}B,
\qquad
\dim_{\mathrm H}B\le n.
\]
The second inequality follows from Theorem~\ref{thm:rectifiability}, since $B\subset X\setminus X_{n+1,0}$.
By this inequality and Corollary~\ref{cor:strainer-map-properties}, $B$ contains no $(n+1,\delta)$-strained points for sufficiently small $\delta>0$.
Thus Theorem~\ref{thm:bilipschitz-chart} provides an $n$-dimensional open bi-Lipschitz chart in $B$, proving the first inequality.

Finally, since $X$ admits a countable cover by tiny balls, the equalities for $B$ imply the corresponding equalities for $X$.
\end{proof}

The proof of Theorem~\ref{thm:dimension} also yields the following characterization of dimension in terms of strainers, which we record for later use.

\begin{cor}\label{cor:dimension-strainers}
Let $X$ be a GNPC space.
Then, for every integer $k\ge0$ and every sufficiently small $\delta>0$ depending only on $k$,
\[
\dim X\ge k
\quad\Longleftrightarrow\quad
X_{k,0}\ne\varnothing
\quad\Longleftrightarrow\quad
X_{k,\delta}\ne\varnothing.
\]
\end{cor}

\begin{proof}
The first equivalence follows from the proof of Theorem~\ref{thm:dimension}.
For the second equivalence, the forward implication is immediate from the definition, while the backward implication follows from Corollary~\ref{cor:strainer-map-properties} and the first equivalence.
\end{proof}

Next we establish several standard lemmas concerning tangent cones and cone-type spaces, needed for the proof of Theorem~\ref{thm:local-dimension}.

The following construction is a cone-type analogue of the spherical logarithmic map for CAT($1$) spaces used by Lytchak--Nagano \cite[Proposition~11.3]{LN-G}.

\begin{lem}\label{lem:cone-log-map}
Let $T$ be a globally GNPC space of cone type with vertex $o$.
Then, for every $q\in T$, there exists a surjective $1$-Lipschitz map
\[
P:T\longrightarrow T_qT
\]
which maps $o$ to the vertex of $T_qT$ and preserves distances from the vertices.
\end{lem}

\begin{proof}
Let $\log_q:T\to T_qT$ be the logarithmic map defined in \eqref{eq:log-map}.
Since $T$ is globally GNPC, this map is surjective and $1$-Lipschitz.

For $R>0$, define $P_R:T\to T_qT$ by
\[
P_R(x)=\frac1R\log_q(Rx),
\]
where $Rx$ denotes the point on the radial ray through $x$ at distance $Rd(o,x)$ from $o$ (see Figure~\ref{fig:cone-log-map}).
Each $P_R$ is surjective and $1$-Lipschitz.
Moreover, dividing the triangle inequality $|d(q,Rx)-d(o,Rx)|\le d(o,q)$ by $R$, we obtain
\begin{equation}\label{eq:cone-log-map-estimate}
\left|d(o_q,P_R(x))-d(o,x)\right|
\le \frac{d(o,q)}R,
\end{equation}
where $o_q$ is the vertex of $T_qT$.

\begin{figure}[ht]
\centering
\begin{tikzpicture}[line cap=round,line join=round,every node/.style={font=\small},>=stealth]
  \coordinate (o) at (1,0);
  \coordinate (q) at (2.4,0);
  \coordinate (x) at (1.8,1.15);
  \def\Rfactor{3.5}
  \coordinate (Rx) at ($(o)!\Rfactor!(x)$);
  \coordinate (z) at ($(q)!{1/\Rfactor}!(Rx)$);
  \draw (o)--(q);
  \draw (o)--(Rx);
  \draw[densely dashed] (z)--(Rx);
  \draw[->,semithick] (q)--(z);
  \node[right=7pt] at ($(q)!.52!(z)$) {$P_R(x)$};
  \foreach \p in {o,q,x,Rx} \fill (\p) circle (1.5pt);
  \node[below left] at (o) {$o$};
  \node[below] at (q) {$q$};
  \node[above left=2pt] at (x) {$x$};
  \node[right] at (Rx) {$Rx$};
\end{tikzpicture}
\caption{}
\label{fig:cone-log-map}
\end{figure}

By properness, as $R\to\infty$, a subsequence of $P_R$ converges to a $1$-Lipschitz map $P:T\to T_qT$.
Passing to the limit in the estimate \eqref{eq:cone-log-map-estimate}, we see that $P$ preserves distances from the vertices.
The same estimate also shows that preimages under $P_R$ of any fixed point remain uniformly bounded.
Hence $P$ is surjective.
\end{proof}

In the CAT($1$) setting, Lytchak--Nagano used the spherical logarithmic map to obtain a surjective $1$-Lipschitz map onto a standard sphere \cite[Proposition~11.3]{LN-G}.
In our setting, by Lemma~\ref{lem:cone-log-map}, we similarly obtain a surjective $1$-Lipschitz map from a globally GNPC space of cone type onto a finite-dimensional normed space.
Since the norm of the target space may vary, we additionally use John's ellipsoid theorem \cite{John1948} to obtain a uniform comparison with the Euclidean norm, following the same idea as in \cite[Lemma~5.3]{FT}.

\begin{lem}\label{lem:cone-euclidean-map}
Let $T$ be a $k$-dimensional globally GNPC space of cone type with vertex $o$, where $k\ge1$.
Then there exists a surjective $1$-Lipschitz map
\[
F:T\longrightarrow\mathbb R^k
\]
such that $F(o)=0$ and
\begin{equation}\label{eq:cone-euclidean-map-estimate}
\frac1k d(o,x)\le |F(x)|\le d(o,x)
\end{equation}
for every $x\in T$.
\end{lem}

\begin{proof}
By Corollary~\ref{cor:dimension-strainers}, choose a $(k,0)$-strained point $q\in T$.
Lemma~\ref{lem:cone-log-map} provides a surjective $1$-Lipschitz map
\[
P:T\longrightarrow T_qT
\]
preserving distances from the vertices.
In particular, $\dim T_qT\le k$.

On the other hand, Proposition~\ref{prop:cone-strainers} and the splitting theorem (Theorem~\ref{thm:splitting-detailed}) imply that $T_qT$ has a strictly convex normed factor of dimension at least $k$.
By the dimension bound, the remaining factor must be trivial.
Thus $T_qT$ is a $k$-dimensional strictly convex normed space $V$.

By John's ellipsoid theorem \cite{John1948}, there exists a linear isomorphism $A:V\to\mathbb R^k$ such that
\[
\|v\|\le |A(v)|\le k\|v\|
\]
for every $v\in V$.
Then $F=k^{-1}A\circ P$ has the required properties.
\end{proof}

Finally, we establish a comparison between tangent cones at nearby points, adapting Lytchak--Nagano's argument for spaces of directions of GCBA spaces \cite[Lemma~5.13]{LN-G}.
Roughly speaking, the tangent cone at the limit point is at least as large as the limit of the tangent cones at nearby points.
This follows from the same argument as for the upper semicontinuity of angles in Lemma~\ref{lem:angle-semicontinuity}.

\begin{lem}\label{lem:tangent-cone-comparison}
Let $X$ be a GNPC space and $p_i\to p$ in $X$.
Suppose that the tangent cones $(T_{p_i}X,o_i)$ converge to a pointed metric space $(Z,z)$ in the pointed Gromov--Hausdorff topology.
Then there exists a surjective $1$-Lipschitz map
\[
Q:T_pX\longrightarrow Z
\]
which maps the vertex $o$ to $z$ and preserves distances from the vertices.
\end{lem}

\begin{proof}
We construct $Q$ as follows.
Choose $\rho>0$ so that geodesics from points near $p$ extend to length $\rho$.
For $v=[(\gamma,a)]\in T_pX$, let $\gamma_i$ be the unit-speed geodesic from $p_i$ to $\gamma(\rho)$, and put
\[
v_i=[(\gamma_i,a)]\in T_{p_i}X.
\]
Fix a countable dense subset $D\subset T_pX$.
By a diagonal argument, passing to a subsequence, we may assume that $v_i$ converges for every $v\in D$.
This defines a map $Q:D\to Z$ by
\[Q(v)=\lim_{i\to\infty}v_i.\]
For $v=[(\gamma,a)]$ and $w=[(\eta,b)]$ in $D$, Busemann convexity gives
\[
d_{T_{p_i}X}(v_i,w_i)
\le
\frac{d(\gamma_i(at),\eta_i(bt))}{t}
\]
for every sufficiently small $t>0$.
Letting $i\to\infty$ and then $t\to0$, we see that $Q$ is $1$-Lipschitz on $D$ and hence extends to all of $T_pX$.

By construction, $Q$ sends $o$ to $z$ and preserves distances from the vertices.
Surjectivity follows from uniform geodesic extendability and compactness: every point of $Z$ is a limit of tangent vectors represented by geodesics extending to a common length, whose endpoints admit a convergent subsequence in $X$.
This completes the proof.
\end{proof}

We combine the preceding lemmas to establish the upper semicontinuity of the infinitesimal dimension.
Although this property follows from Theorem~\ref{thm:local-dimension} and the upper semicontinuity of local dimension, we prove it independently here, since we will use it to prove that theorem.

\begin{prop}\label{prop:tangent-dimension-semicontinuity}
Let $X$ be a GNPC space and $p_i\to p$ in $X$.
Then
\[
\limsup_{i\to\infty}\dim T_{p_i}X
\le \dim T_pX.
\]
\end{prop}

\begin{proof}
By Remark~\ref{rem:tangent-doubling}, the tangent cones $T_{p_i}X$ are uniformly doubling.
Thus their dimensions are uniformly bounded, and the sequence is precompact in the pointed Gromov--Hausdorff topology.
Passing to a subsequence, we may assume that $\dim T_{p_i}X=k\ge1$ is constant and
\[
(T_{p_i}X,o_i)\longrightarrow(Z,z).
\]

By Lemma~\ref{lem:cone-euclidean-map}, there exist surjective $1$-Lipschitz maps $F_i:T_{p_i}X\longrightarrow\mathbb R^k$
satisfying the uniform estimates \eqref{eq:cone-euclidean-map-estimate} on distances from the vertices.
These estimates allow us to pass to a subsequence and obtain a surjective $1$-Lipschitz map $F:Z\to\mathbb R^k$.
On the other hand, Lemma~\ref{lem:tangent-cone-comparison} provides a surjective $1$-Lipschitz map $Q:T_pX\to Z$.
Combining these maps, we obtain
\[
k\le \dim_{\mathrm H} Z\le\dim T_pX,
\]
which proves the assertion.
\end{proof}

We are now in a position to prove Theorem~\ref{thm:local-dimension}.

\begin{proof}[Proof of Theorem~\ref{thm:local-dimension}]
Fix $p\in X$ and put $k=\dim_p X$, which is finite by Proposition~\ref{prop:tiny-properties}.
By the surjectivity and $1$-Lipschitz property of the logarithmic map \eqref{eq:log-map}, we have
\[
\dim T_pX\le k.
\]
For the reverse inequality, by Corollary~\ref{cor:dimension-strainers}, we may choose $p_i\in X_{k,0}$ converging to $p$.
By Proposition~\ref{prop:cone-strainers}, we have $\dim T_{p_i}X\ge k$.
Thus Proposition~\ref{prop:tangent-dimension-semicontinuity} yields
\[
\dim T_pX\ge k.
\]
This completes the proof.
\end{proof}

We conclude this subsection by extending the preceding semicontinuity result to convergent sequences of GNPC spaces and establishing a stability property for the dimensions of small balls of fixed radius.
This is an analogue of Lytchak--Nagano \cite[Lemma~11.5]{LN-G}, whose proof uses Kleiner's geometric dimension \cite{Kleiner1999} and its lower semicontinuity under convergence \cite[Lemma~11.1]{Lytchak2005Rigidity}.
Instead, we use our rectifiability theorem and the liftability of strainers, together with the comparison of tangent cones.

\begin{prop}\label{prop:dimension-stability}
Let $X_i$ and $X$ be GNPC spaces, and let $B_i\subset X_i$ and $B\subset X$ be tiny balls of the same radius satisfying the convergence assumptions in \eqref{eq:tiny-ball-convergence}.
Suppose that $p_i\in B_i$ converge to $p\in B$, and put $n=\dim T_pX$.
Then
\[
\limsup_{i\to\infty}\dim T_{p_i}X_i\le n.
\]
Moreover, there exists $r_0>0$ such that, for every fixed $0<r<r_0$,
\[
\dim B_{X_i}(p_i,r)=n
\]
for all sufficiently large $i$ depending on $r$.
\end{prop}

\begin{proof}
We first prove the upper semicontinuity of infinitesimal dimension.
By Remark~\ref{rem:uniform-doubling}, the tiny balls $B_i$ have uniformly bounded doubling constants.
Hence the same holds for the tangent cones $T_{p_i}X_i$, as in Remark~\ref{rem:tangent-doubling}.

Moreover, Lemma~\ref{lem:tangent-cone-comparison} extends to the present setting.
Indeed, in its proof, we replace the fixed endpoints of geodesics in $X$ by approximating endpoints in $X_i$.
The same argument, using uniform geodesic extendability and compactness, gives a surjective $1$-Lipschitz map
\[
Q:T_pX\longrightarrow Z
\]
preserving distances from the vertices, whenever a subsequence of $T_{p_i}X_i$ converges to $Z$.
The proof of Proposition~\ref{prop:tangent-dimension-semicontinuity} now applies without further changes and yields
\[
\limsup_{i\to\infty}\dim T_{p_i}X_i\le n.
\]

We next prove the stability of the dimensions of small balls of fixed radius.
The preceding semicontinuity, applied to arbitrary sequences of points converging to $p$, shows that there exist $r_0>0$ and $i_0$ such that
\[
\dim T_qX_i\le n
\]
for every $q\in B_{X_i}(p_i,r_0)$ and $i\ge i_0$.
By Theorem~\ref{thm:local-dimension} and the locality of dimension, we have
\[
\dim B_{X_i}(p_i,r)\le n
\]
for every $0<r<r_0$ and $i\ge i_0$.

For the reverse inequality, fix $0<r<r_0$ and $\delta>0$ sufficiently small.
By Theorem~\ref{thm:local-dimension} and Corollary~\ref{cor:dimension-strainers}, there exists an $(n,\delta)$-strained point $q\in B_X(p,r)$.
By Lemma~\ref{lem:strainer-liftability}, this point lifts to an $(n,\delta)$-strained point $q_i\in B_{X_i}(p_i,r)$ for all sufficiently large $i$.
Corollary~\ref{cor:dimension-strainers} then gives
\[
\dim B_{X_i}(p_i,r)\ge n.
\]
Together with the upper bound, this completes the proof.
\end{proof}

\subsection{Regular parts}\label{subsec:regular-parts}

In this subsection, we prove Theorem~\ref{thm:regular-part}.
The construction of the Lipschitz manifold parts $M^k$ follows that of Lytchak--Nagano \cite[Corollary~11.8]{LN-G}.
For the estimates on the singular sets, we use our rectifiability theorem together with the nonbranching structure of tangent cones.

We first recall some notation.
For $k\ge0$, let
\[
\begin{aligned}
X^k&:=\{p\in X:\dim T_pX=k\}=\{p\in X:\dim_p X=k\},\\
\mathcal R_k&:=\{p\in X:\text{$T_pX$ is a $k$-dimensional strictly convex normed space}\}.
\end{aligned}
\]
Here the equality in the definition of $X^k$ follows from Theorem~\ref{thm:local-dimension}.
For $k\ge0$ and $\delta\ge0$, let
\[
X_{k,\delta}:=\{p\in X:\text{$p$ is $(k,\delta)$-strained}\}.
\]
In particular, by Proposition~\ref{prop:cone-strainers}, $p\in X_{k,0}$ if and only if the maximal nonbranching subspace of $T_pX$ has dimension at least $k$.
Together with Theorem~\ref{thm:splitting-detailed}, this gives
\begin{equation}\label{eq:regular-strained}
\mathcal R_k=X^k\cap X_{k,0}.
\end{equation}

Now we prove Theorem~\ref{thm:regular-part}.

\begin{proof}[Proof of Theorem~\ref{thm:regular-part}]
We divide the proof into three steps.
We first construct a Lipschitz $k$-manifold $M^k$ with the required properties.
We then establish the codimension-one estimate for $\bar X^k\setminus M^k$.
Finally, we prove the codimension-two estimate for $M^k\setminus\mathcal R_k$.

The case $k=0$ is immediate by taking $M^0=X^0=\mathcal R_0$.
We therefore assume $k\ge1$.

\step{Step~1}
We first construct a Lipschitz $k$-manifold $M^k$ that is open in $X$ and dense in $X^k$.
Here we use the description of $X^k$ in terms of local dimension.

Fix $\delta>0$ sufficiently small depending only on $k$, and put
\[
M^k:=X^k\cap X_{k,\delta}.
\]
By \eqref{eq:regular-strained}, we have $\mathcal R_k\subset M^k\subset X^k$.

We first show that $M^k$ is open in $X$.
Let $x\in M^k$, and choose a sufficiently small ball $B$ around $x$ with $\dim B=k$.
By Lemma~\ref{lem:strainer-openness}, every point $y$ sufficiently close to $x$ is $(k,\delta)$-strained.
By Corollary~\ref{cor:dimension-strainers}, we have $\dim_y X\ge k$, while $\dim_y X\le\dim B=k$.
Thus $y\in M^k$, proving that $M^k$ is open.

Moreover, since $\dim B=k$, Corollary~\ref{cor:dimension-strainers} implies that $B$ contains no $(k+1,\delta)$-strained points.
Hence Theorem~\ref{thm:bilipschitz-chart} provides a local bi-Lipschitz chart around $x$.
Therefore $M^k$ is a Lipschitz $k$-manifold.

Finally, we show that $M^k$ is dense in $X^k$.
In fact, for use in the next step, we show that $\mathcal R_k$ is dense in $X^k$.
Let $x\in X^k$, and let $B$ be any sufficiently small ball centered at $x$, so that $\dim B=k$.
By Corollary~\ref{cor:dimension-strainers}, there exists a point $y\in B\cap X_{k,0}$.
As above, we have $\dim_y X=k$.
Thus $y\in X^k$, and hence $y\in\mathcal R_k$ by \eqref{eq:regular-strained}.
Consequently, $\mathcal R_k$, and hence $M^k$, is dense in $X^k$.

\step{Step~2}
We next establish the codimension-one estimate for $\bar X^k\setminus M^k$.

The corresponding argument of Lytchak--Nagano \cite[Lemma~11.7]{LN-G} relies on uniform control of strainer maps, which is not available in the general GNPC setting; see \cite[Remark~5.32]{FG} and \cite[discussion following Lemma~6.6]{FG-Finsler} for related difficulties.
Instead, we use the nonbranching structure of tangent cones and Lemma~\ref{lem:tangent-cone-comparison} to prove the following claim.

\begin{clm}
We have
\[
\bar X^k\cap X_{k,0}\subset\mathcal R_k.
\]
\end{clm}

\begin{proof}[Proof of the claim]
Let $p\in\bar X^k\cap X_{k,0}$.
By Step~1, there exists a sequence $p_i\in\mathcal R_k$ converging to $p$.
Since each $T_{p_i}X$ is a $k$-dimensional normed space, John's ellipsoid theorem \cite{John1948} and compactness imply that, after passing to a subsequence, the tangent cones $T_{p_i}X$ converge to a $k$-dimensional normed space $W$; see \cite[Lemma~5.3]{FT}.

Put $T=T_pX$, and denote its vertex by $o$.
By Lemma~\ref{lem:tangent-cone-comparison}, there exists a surjective $1$-Lipschitz map
\[
Q:T\longrightarrow W
\]
such that $Q(o)=0$ and $\|Q(x)\|=d(o,x)$ for every $x\in T$.
On the other hand, Proposition~\ref{prop:cone-strainers} and Theorem~\ref{thm:splitting-detailed} imply that $T$ contains a $k$-dimensional normed subspace $V$ through $o$, every line of which is nonbranching in $T$.

We show that for every $v\in V$,
\[Q^{-1}(Q(v))=\{v\}.\]
The assertion is immediate for $v=o$.
Let $v\ne o$, and choose $y\in T$ with $Q(y)=-Q(v)$.
By Remark~\ref{rem:geodesic-lifting}, for any $x\in Q^{-1}(Q(v))$, both $ov$ and $ox$ are opposite to $oy$.
Since $ov$ is contained in a nonbranching line in $T$, and since $d(o,x)=d(o,v)$, we obtain $x=v$.

Consequently, $Q|_V:V\to W$ is injective.
By invariance of domain, $Q(V)$ is open in $W$.
Moreover, $Q(V)$ is closed, since $V$ is proper and $Q$ preserves distances from the vertices.
Hence $Q(V)=W$.
As every fiber over $Q(V)$ is a singleton contained in $V$, we conclude that $T=V$.
Therefore $p\in\mathcal R_k$, proving the claim.
\end{proof}

Since $\mathcal R_k\subset M^k$, the claim implies
\[
\bar X^k\setminus M^k
\subset X\setminus X_{k,0}.
\]
Theorem~\ref{thm:rectifiability} now yields
\[
\dim_{\mathrm H}(\bar X^k\setminus M^k)\le k-1.
\]

\step{Step~3}
Finally, we prove the codimension-two estimate for $M^k\setminus\mathcal R_k$.

Following the argument of Lytchak--Nagano \cite[Section~14.2]{LN-G} with the aid of our splitting theorem, we prove the following claim.

\begin{clm}
We have
\[
M^k\cap X_{k-1,0}\subset\mathcal R_k.
\]
\end{clm}

\begin{proof}[Proof of the claim]
Let $p\in M^k\cap X_{k-1,0}$, and put $T=T_pX$.
Since $p\in M^k$, taking blow-ups of a local bi-Lipschitz chart shows that $T$ is bi-Lipschitz homeomorphic to $\R^k$.

Let $V$ be the maximal nonbranching subspace of $T$.
By Proposition~\ref{prop:cone-strainers}, we have $\dim V\ge k-1$.
If $\dim V=k$, Theorem~\ref{thm:splitting-detailed} implies that $T=V$, so $p\in\mathcal R_k$.

Suppose that $\dim V=k-1$.
By Theorem~\ref{thm:splitting-detailed}, there is a bi-Lipschitz decomposition
\[
T\cong V\times Y,\qquad Y:=T/V,
\]
where $Y$ is a one-dimensional globally GNPC space of cone type whose maximal nonbranching subspace is trivial.
By Lemma~\ref{lem:halfplane}, any two distinct rays from the vertex of $Y$ must be opposite, since otherwise they would span a normed half-plane.
Thus $Y$ is a finite union of rays emanating from its vertex, by properness.
Since $T$ is bi-Lipschitz homeomorphic to $\R^k$, a comparison of local homology shows that $Y$ must consist of exactly two rays.
Hence $Y$ is isometric to $\R$, contradicting the triviality of its maximal nonbranching subspace.

Therefore $\dim V=k$, and hence $p\in\mathcal R_k$, proving the inclusion.
\end{proof}

Consequently,
\[
M^k\setminus\mathcal R_k
\subset X\setminus X_{k-1,0}.
\]
For $k\ge 2$, by Theorem~\ref{thm:rectifiability}, we obtain
\[
\dim_{\mathrm H}(M^k\setminus\mathcal R_k)\le k-2.
\]
For $k=1$, the above inclusion gives $M^1=\mathcal R_1$, since $X_{0,0}=X$.
This completes the proof.
\end{proof}

\section{Topological regularity}\label{sec:topological-regularity}

In this section, we prove Theorems~\ref{thm:cone-no-tripod} and \ref{thm:no-tripod}.
In Section~\ref{subsec:pure-dimensionality}, we establish a characterization of pure-dimensionality and a criterion for recognizing topological manifolds.
In Section~\ref{subsec:cone-topological-regularity}, we prove Theorem~\ref{thm:cone-no-tripod} for spaces of cone type.
Finally, in Section~\ref{subsec:gnpc-topological-regularity}, we deduce Theorem~\ref{thm:no-tripod} for general GNPC spaces.

\subsection{Pure-dimensionality}\label{subsec:pure-dimensionality}

We first extend Lytchak--Nagano's characterization of pure-dimensionality \cite[Proposition~8.1]{LN-T} to GNPC spaces.

Following \cite[Section~8.1]{LN-T}, a GNPC space $X$ is called \emph{purely $n$-dimensional} if every nonempty open subset of $X$ has dimension $n$.
By Theorem~\ref{thm:local-dimension} and the locality of dimension, $X$ is purely $n$-dimensional if and only if
\[
\dim_pX=\dim T_pX=n
\qquad\text{for every }p\in X.
\]
We call $X$ \emph{pure-dimensional} if it is purely $n$-dimensional for some $n$.

\begin{prop}\label{prop:pure-dimensionality}
Let $X$ be a connected GNPC space.
Then $X$ is pure-dimensional if and only if $T_pX$ is pure-dimensional for every $p\in X$.
\end{prop}

\begin{proof}
We follow the proof of \cite[Proposition~8.1]{LN-T}, using Proposition~\ref{prop:dimension-stability} in place of their dimension stability result.

Suppose first that $X$ is purely $n$-dimensional.
Fix $p\in X$ and put $T=T_pX$.
For any $v\in T$, consider the convergence
\[
(r_i^{-1}X,p)\longrightarrow(T,o)
\]
and choose points $v_i\in r_i^{-1}X$ converging to $v$.
Since every nonempty open ball in the approximating spaces has dimension $n$, the second assertion of Proposition~\ref{prop:dimension-stability} implies that $\dim T_vT=n$.
Thus $T$ is purely $n$-dimensional.

Conversely, suppose that every tangent cone of $X$ is pure-dimensional.
By connectedness, it suffices to show that every point has a pure-dimensional neighborhood.
Fix $p\in X$, and choose a sufficiently small tiny ball $B$ around $p$ with $n:=\dim B=\dim_pX$.
Put
\[
A:=B\cap X^n.
\]
Then $p\in A$, and $A$ is closed in $B$ by the upper semicontinuity of local dimension.

Suppose that $A\ne B$.
Choose $y\in B\setminus A$ sufficiently close to $A$, and let $x\in A$ be a nearest point to $y$.
Let $\gamma$ be the unit-speed geodesic from $x$ to $y$.
Then, for all sufficiently small $t>0$,
\[
B(\gamma(t),t)\subset B\setminus A.
\]
Hence these balls have dimension less than $n$.
See Figure~\ref{fig:pure-dimensionality}.

\begin{figure}[ht]
\centering
\begin{tikzpicture}[line cap=round,line join=round,font=\small]
  \coordinate (x) at (0,0);
  \coordinate (g) at (0,1.12);
  \coordinate (y) at (0,3.12);

  \fill[gray!15] (-3.04,-1.10) rectangle (3.04,0);
  \draw (-3.04,0)--(3.04,0);
  \draw[dashed] (g) circle (1.12);
  \draw (x)--(y);

  \foreach \p in {x,g,y} \fill (\p) circle (1.5pt);
  \node[below left] at (x) {$x$};
  \node[above right] at (g) {$\gamma(t)$};
  \node[right] at (y) {$y$};
  \node[left] at (0,0.56) {$t$};
  \node[font=\normalsize] at (-2.08,-0.60) {$A$};
\end{tikzpicture}
\caption{}
\label{fig:pure-dimensionality}
\end{figure}

On the other hand, as $t_i\to0$, the rescaled spaces $(t_i^{-1}X,x)$ converge to $T_xX$, and $\gamma(t_i)$ converges to a unit vector $v\in T_xX$.
Since $T_xX$ is purely $n$-dimensional, the second assertion of Proposition~\ref{prop:dimension-stability} implies that, for any sufficiently small fixed $s>0$,
\[
\dim B_X(\gamma(t_i),st_i)=n
\]
for all sufficiently large $i$.
This is a contradiction.
Therefore $A=B$, as desired.
\end{proof}

By Proposition~\ref{prop:pure-dimensionality}, we obtain the following variant of the manifold criterion from our previous work \cite[Theorem~1.1]{FG}, without fixing the dimension in advance.

Recall that for $p\in X$, we write
\[
\Sigma_pX=\partial B_{T_pX}(o_p,1),
\]
where $o_p$ denotes the vertex of $T_pX$.

\begin{cor}\label{cor:manifold-recognition}
Let $X$ be a connected GNPC space.
Suppose that, for every $p\in X$, $\Sigma_pX$ is homeomorphic to a sphere, possibly of varying dimension.
Then $X$ is a topological manifold.
\end{cor}

\begin{proof}
Since $T_pX$ is homeomorphic to the cone over $\Sigma_pX$, every tangent cone is homeomorphic to a Euclidean space and hence pure-dimensional.
By Proposition~\ref{prop:pure-dimensionality}, $X$ is purely $n$-dimensional for some $n$, and hence $\Sigma_pX\cong S^{n-1}$ for every $p\in X$.
The conclusion follows from the infinitesimal manifold criterion stated after Corollary~\ref{cor:metric-sphere-tangent}.
\end{proof}

\subsection{Cone-type spaces without tripods}\label{subsec:cone-topological-regularity}

In this subsection, we prove Theorem~\ref{thm:cone-no-tripod} by adapting the inductive approach of Lytchak--Nagano \cite[Section~8]{LN-T}.
In their setting, the induction proceeds by passing from a compact CAT($1$) space to its spaces of directions, which have strictly smaller dimension.
Since we work with cone-type spaces rather than spaces of directions, we achieve the corresponding reduction in dimension by splitting off the radial direction from the tangent cone at a point away from the vertex.

We begin with a preliminary lemma on geodesic tripods.

\begin{lem}\label{lem:tripod-propagation}
The following hold.
\begin{enumerate}
\item Let $X$ be a GNPC space and $p\in X$.
Then $X$ contains no geodesic tripod centered at $p$ if and only if $T_pX$ contains no geodesic tripod centered at its vertex.
\item Let $T$ be a globally GNPC space of cone type with vertex $o$.
If $T$ contains no geodesic tripod centered at $o$, then $T_xT$ contains no geodesic tripod centered at its vertex for every $x\in T$.
\end{enumerate}
\end{lem}

\begin{proof}
We first make a simple observation based on Remark~\ref{rem:geodesic-lifting}: if $F:(Z,z)\to(W,w)$ is a surjective $1$-Lipschitz map between pointed geodesic spaces preserving distances from the base points, then geodesic tripods centered at $w$ lift to those centered at $z$.

(1) The logarithmic map $\log_p$, restricted to sufficiently small balls, has these properties.
Hence a geodesic tripod centered at the vertex of $T_pX$ lifts to one centered at $p$.
Conversely, a geodesic tripod centered at $p$ induces one centered at the vertex of $T_pX$ by the definition of the tangent metric.

(2) The assertion follows by applying the same observation to the map $P:T\to T_xT$ given by Lemma~\ref{lem:cone-log-map}.
\end{proof}

\begin{rem}
Combining (1) and (2), we see that if a globally GNPC space $T$ of cone type contains no geodesic tripod centered at its vertex $o$, then $T$ contains no geodesic tripod.
This can also be proved directly: if $T$ contains a geodesic tripod centered at some $x\ne o$, we can extend its three branches to rays in $T$ and apply the radial rescaling construction about $o$, as in the proof of Proposition~\ref{prop:one-dimensional} (cf.~Lemma~\ref{lem:halfplane}), to obtain, in the limit, a geodesic tripod centered at $o$.
\end{rem}

Now we prove Theorem~\ref{thm:cone-no-tripod}.

\begin{proof}[Proof of Theorem~\ref{thm:cone-no-tripod}]
We proceed by induction on $n=\dim T$.
We divide the proof into four steps.
We first show that $T\setminus\{o\}$ is a topological manifold.
Next, we determine the homotopy type of small links in the unit sphere $S=\partial B(o,1)$.
We then prove that $S$ is a topological manifold.
Finally, we show that $S$ is homeomorphic to a sphere, and hence $T$ is homeomorphic to a Euclidean space.

If $n=1$, Lemma~\ref{lem:halfplane} implies that any two distinct rays from $o$ are opposite.
Since $T$ contains no geodesic tripod centered at $o$, there are at most two such rays.
By geodesic completeness, $T$ is isometric to $\R$, and hence $S\cong S^0$.

We now assume that $n\ge2$ and that the theorem holds in all smaller dimensions.

\step{Step~1}
We show that $T\setminus\{o\}$ is a topological manifold.

We first observe that $T\setminus\{o\}$ is connected.
Since $n\ge2$, Lemma~\ref{lem:halfplane} yields a normed half-plane $H\subset T$ with $o$ on its boundary.
By the absence of geodesic tripods centered at $o$, every point of $T\setminus\{o\}$ can be joined to $H\setminus\{o\}$ by a geodesic segment avoiding $o$.
This proves the assertion.

Fix $x\in T\setminus\{o\}$.
The radial direction of $T$ at $x$ gives a nonbranching line $a$ through the vertex $o_x$ of $T_xT$.
By Proposition~\ref{prop:one-dimensional}, there is a bi-Lipschitz homeomorphism
\[
\Phi:T_xT\longrightarrow Y_a\times\R,
\]
where $Y_a$ is a globally GNPC space of cone type with vertex $a$.
By Theorem~\ref{thm:local-dimension}, we have $\dim T_xT=\dim_xT\le n$, and hence
\[\dim Y_a\le n-1.\]
Furthermore, since $n\ge2$ and $T$ contains no geodesic tripod at $o$, we see that $\dim Y_a\ge 1$.

We first show that the unit sphere of $Y_a$ is homeomorphic to a sphere.
Since $Y_a$ is of cone type with vertex $a$, we denote its unit sphere by $\Sigma_aY_a$.
By Lemma~\ref{lem:tripod-propagation}(2), $T_xT$ contains no geodesic tripod centered at $o_x$.
Since the quotient projection $\pi_a:T_xT\to Y_a$ is a submetry, any geodesic tripod centered at the vertex of $Y_a$ would lift to one centered at $o_x$.
Thus $Y_a$ contains no geodesic tripod centered at its vertex.
By the inductive hypothesis, $\Sigma_aY_a$ is homeomorphic to a sphere.

We now show that the unit sphere $\Sigma_xT$ of $T_xT$ is homeomorphic to a sphere.
We use the splitting map
\[
\Phi=(\pi_a,h)
\]
constructed in Step~4 of the proof of Proposition~\ref{prop:one-dimensional}, where $\pi_a$ is the projection onto $Y_a$, and $h=-b_a$ is the negative of the Busemann function associated with $a$.
The projection $\pi_a$ commutes with radial homotheties, and $h$ is positively homogeneous.
Thus $\Phi$ is compatible with radial homotheties and, after radial normalization, induces a homeomorphism
\[
\Sigma_xT\cong\Sigma_{(a,0)}(Y_a\times\R)
\]
between the unit spheres of $T_xT$ and $Y_a\times\R$.
The latter is homeomorphic to the suspension of $\Sigma_aY_a$, and hence to a sphere.
Therefore, $\Sigma_xT$ is homeomorphic to a sphere.

Applying Corollary~\ref{cor:manifold-recognition}, we conclude that $T\setminus\{o\}$ is a topological manifold.

\step{Step~2}
We determine the homotopy type of small links in the unit sphere $S=\partial B(o,1)$.

Fix $x\in S$, and put
\[
K_r=S\cap\partial B(x,r).
\]
Let $a$ be the radial nonbranching line in $T_xT$, oriented toward $o$, and let $Y_a$ be the corresponding quotient space as in Step~1.
As $r\to0$, the rescaled spaces $(r^{-1}T,x)$ converge to $(T_xT,o_x)$, and by Lemma~\ref{lem:distance-blowup}, the normalized distance functions $(d_o-1)/r$
converge to the Busemann function $b_a$.
Thus the limiting fiber corresponding to $K_r$ is
\[
K=b_a^{-1}(0)\cap\Sigma_xT.
\]
See Figure~\ref{fig:step2-link}.

\begin{figure}[ht]
\centering
\begin{tikzpicture}[line cap=round,line join=round,font=\small]

\coordinate (x) at (0,0.83);
\coordinate (o) at (0,-1.14);
\coordinate (ox) at (6.8,0.83);

\draw[thin] (o) -- (0,3.00);
\fill (o) circle (1.45pt);
\node[below left=2pt] at (o) {$o$};

\begin{scope}[shift={(x)}]
  \fill[white]
    (0,0)
    .. controls (-0.63,0) and (-1.55,-0.51) .. (-1.90,-0.95)
    arc[start angle=180,end angle=360,x radius=1.90,y radius=0.43]
    .. controls (1.55,-0.51) and (0.63,0) .. (0,0);

  \draw[dashed] (-1.90,-0.95)
    arc[start angle=180,end angle=0,x radius=1.90,y radius=0.43];
  \draw[thick] (0,0)
    .. controls (-0.63,0) and (-1.55,-0.51) .. (-1.90,-0.95);
  \draw[thick] (0,0)
    .. controls (0.63,0) and (1.55,-0.51) .. (1.90,-0.95);
  \draw[thin] (-1.90,-0.95)
    arc[start angle=180,end angle=360,x radius=1.90,y radius=0.43];

  \draw[dashed] (-0.91,-0.26)
    arc[start angle=180,end angle=0,x radius=0.91,y radius=0.15];
  \draw[very thick] (0.91,-0.26)
    arc[start angle=0,end angle=-180,x radius=0.91,y radius=0.15];

  \fill (0,0) circle (1.45pt);
  \node[above right=1pt] at (0,0) {$x$};
  \node[right] at (1.95,-0.88) {$S$};
  \node[above right] at (0.96,-0.23) {$K_r$};
\end{scope}

\draw[->,thick] (2.85,0.83) -- (3.95,0.83);

\begin{scope}[shift={(ox)}]
  \draw[thick] (0,0) circle (1.73);
  \draw[thin] (0,-2.16) -- (0,2.22);
  \node[right] at (0.08,1.92) {$a$};

  \draw[dashed] (-1.73,0)
    arc[start angle=180,end angle=0,x radius=1.73,y radius=0.39];
  \draw[very thick] (1.73,0)
    arc[start angle=0,end angle=-180,x radius=1.73,y radius=0.39];

  \fill (0,0) circle (1.45pt);
  \node[left] at (0,0) {$o_x$};
  \node[right] at (1.43,1.17) {$\Sigma_xT$};
  \node[right] at (1.78,-0.40) {$K$};
\end{scope}

\end{tikzpicture}
\caption{}
\label{fig:step2-link}
\end{figure}

Since the splitting map $\Phi$ in Step~1 has second coordinate $h=-b_a$, the homeomorphism between the unit spheres of $T_xT$ and $Y_a\times\R$ constructed there restricts to
\[
K\cong\Sigma_aY_a.
\]
Since $\Sigma_aY_a$ is homeomorphic to a sphere by Step~1, so is $K$.

We now show that $K_r$ is homotopy equivalent to $K$ for all sufficiently small $r>0$.
On the rescaled spaces and their limit, consider the maps
\[
F_r=\left(\frac{d_o-1}{r},\frac{d_x}{r}\right),
\qquad
F=(b_a,d_{o_x}).
\]
The convergence established above gives $F_r\to F$, with
\[
K_r=F_r^{-1}(0,1),
\qquad
K=F^{-1}(0,1).
\]
Since $d_o$ is a $(1,0)$-strainer map and is constant on $S$, Proposition~\ref{prop:strainer-extension} shows that $F_r$ is a $(2,\delta)$-strainer map along $K_r$ for any $\delta>0$ and all sufficiently small $r$ (to be precise, up to a translation in the target).

We would like to apply Theorem~\ref{thm:strainer-fiber-stability} to the fibers $K_r$ and $K$.
However, the theorem requires the limiting map to be a distance map, whereas $F$ involves a Busemann function.
Its proof, on the other hand, relies on the $\varepsilon$-openness of the maps and the local uniform contractibility of their fibers on a uniform scale, rather than the particular form of the limiting map.
These uniform properties are available in the present setting, and thus the proof of Theorem~\ref{thm:strainer-fiber-stability} applies and yields
\[
K_r\simeq K
\]
for all sufficiently small $r>0$.
Since $K$ is homeomorphic to a sphere, we see that $K_r$ is homotopy equivalent to a sphere.

\step{Step~3}
We show that $S$ is a topological manifold.

By the cone-type structure, we have
\[
T\setminus\{o\}\cong S\times(0,\infty),
\]
where $T\setminus\{o\}$ is a topological manifold by Step~1.
Thus $S$ is an ANR homology manifold (see \cite[Section~2.6]{FG} for the definitions).
Since $d_o$ is a $(1,0)$-strainer map near $S$, our previous result \cite[Theorem~7.1]{FG} implies that $S$ is a topological manifold except at finitely many points.
Moreover, there are no exceptional points in dimensions at most three.

Let $x\in S$ be an exceptional point.
By \cite[Corollary~5.27]{FG}, for sufficiently small $r>0$, the restriction of $d_x$ to
\[
(S\cap B(x,r))\setminus\{x\}
\]
is a Hurewicz fibration over $(0,r)$.
Hence this punctured neighborhood is homotopy equivalent to $K_s$ for every sufficiently small $s>0$.
By Step~2, $K_s$ is homotopy equivalent to a sphere.
Since the local dimension of $S$ at $x$ is at least four, these punctured neighborhoods are simply connected.
Therefore, \cite[Theorem~6.2]{LN-T} implies that $S$ is a topological manifold.

\step{Step~4}
We prove that $S$ is homeomorphic to a sphere.

By Step~3, $S$ is a closed topological manifold.
Thus, by \cite[Lemma~8.2]{LN-T}, it suffices to cover $S$ by two contractible open subsets.

By geodesic completeness, choose $a,b\in S$ with $d(a,b)=2$.
Put
\[
U_a=\{z\in S:d(a,z)<2\},\qquad
U_b=\{z\in S:d(b,z)<2\}.
\]
If $z\notin U_a\cup U_b$, then $a,b,z$ are pairwise at distance $2$, giving a geodesic tripod centered at $o$, a contradiction.
Thus $S=U_a\cup U_b$.

We show that $U_a$ is contractible; the same argument applies to $U_b$.
Let $\rho:T\setminus\{o\}\to S$ be the radial projection defined by
\[
\rho(y)=h_{1/d(o,y)}(y).
\]
For each $z\in U_a$, the geodesic segment $az$ does not pass through $o$, since $d(a,z)<2$.
Its radial projection gives a continuous deformation in $S$ from $z$ to $a$ (see Figure~\ref{fig:radial-projection}).
Moreover, this deformation stays in $U_a$.
Indeed, if $d(a,\rho(y))=2$ for some $y\in az$, then $a,o,y$ lie in this order on a geodesic.
By uniqueness of geodesics, $az$ must pass through $o$, a contradiction.
Hence $U_a$ is contractible, and so is $U_b$.

\begin{figure}[ht]
\centering
\begin{tikzpicture}[scale=1.0,line cap=round,line join=round,font=\small]
  \path[use as bounding box] (-3.25,-2.65) rectangle (3.25,2.65);

  \def\R{2.15}
  \def\angZ{-32}
  \def\fracY{0.59}
  \pgfmathsetmacro{\zy}{\R*sin(\angZ)}
  \pgfmathsetmacro{\zx}{\R*cos(\angZ)}
  \pgfmathsetmacro{\yx}{\fracY*\zx}
  \pgfmathsetmacro{\yy}{(1-\fracY)*\R + \fracY*\zy}
  \pgfmathsetmacro{\angY}{atan2(\yy,\yx)}

  \coordinate (o) at (0,0);
  \coordinate (a) at (0,\R);
  \coordinate (b) at (0,-\R);
  \coordinate (z) at (\angZ:\R);
  \coordinate (y) at (\yx,\yy);
  \coordinate (rhoy) at (\angY:\R);

  \draw[thick] (o) circle (\R);
  \draw[dashed,thin] (a)--(b);
  \draw[thick] (a)--(z);
  \draw[thin] (o)--(rhoy);

  \fill (o) circle (1.3pt);
  \fill (a) circle (1.3pt);
  \fill (b) circle (1.3pt);
  \fill (z) circle (1.3pt);
  \fill (y) circle (1.3pt);
  \fill (rhoy) circle (1.3pt);

  \node[left=4pt] at (o) {$o$};
  \node[above=3pt] at (a) {$a$};
  \node[below=3pt] at (b) {$b$};
  \node[right=4pt] at (z) {$z$};
  \node[above right] at (y) {$y$};
  \node[right=4pt] at (rhoy) {$\rho(y)$};
  \node[above right] at (51:2.40) {$S$};
\end{tikzpicture}
\caption{}
\label{fig:radial-projection}
\end{figure}

It follows that $S$ is homeomorphic to a sphere.
The cone-type structure then gives that $T$ is homeomorphic to a Euclidean space, and every metric sphere centered at $o$ is homeomorphic to $S$.
This completes the proof.
\end{proof}

\subsection{GNPC spaces without tripods}\label{subsec:gnpc-topological-regularity}

As in Lytchak--Nagano \cite[Section~8]{LN-T}, we now deduce Theorem~\ref{thm:no-tripod} from Theorem~\ref{thm:cone-no-tripod}.

\begin{proof}[Proof of Theorem~\ref{thm:no-tripod}]
Let $X$ be a connected GNPC space containing no geodesic tripod.
By Lemma~\ref{lem:tripod-propagation}(1), for every $p\in X$, the tangent cone $T_pX$ contains no geodesic tripod centered at its vertex.
Since $T_pX$ is a globally GNPC space of cone type by Theorem~\ref{thm:tangent-cone}, Theorem~\ref{thm:cone-no-tripod} implies that $\Sigma_pX$ is homeomorphic to a sphere.
Hence $X$ is a topological manifold by Corollary~\ref{cor:manifold-recognition}.
\end{proof}

\end{document}